\PassOptionsToPackage{sort}{natbib}
\RequirePackage{fix-cm}
\documentclass[smallextended,envcountsect,envcountsame,nospthms]{svjour3}
\usepackage[square,numbers]{natbib}

\usepackage{amsmath,amssymb,amsthm,bm}
\numberwithin{equation}{section}
\usepackage{graphicx,booktabs}
\usepackage{placeins,needspace,float}
\newcommand{\Hc}[1]{{\mathcal H_{#1}^{\mathrm{cl}}}}
\usepackage{color}
\usepackage[hidelinks]{hyperref}
\DeclareUrlCommand\path{\urlstyle{same}}
\hypersetup{pdfauthor={Haijin Li and Weilong Wang}}
\newtheorem{theorem}{Theorem}[section]
\newtheorem{lemma}[theorem]{Lemma}
\newcommand{\bfu}{\bm u}
\newcommand{\bfB}{\bm B}
\newcommand{\bff}{\bm f}
\newcommand{\bfg}{\bm g}
\newcommand{\curl}{\nabla\times}
\newcommand{\mhdcondition}[1]{\rlap{\(\displaystyle\qquad #1\)}}
\newcommand{\figurelabelstyle}{\normalfont\fontsize{9pt}{11pt}\selectfont}
\newcommand{\paneltime}[4]{\makebox[#1][l]{\hspace{#2}\makebox[0pt][c]{{\normalfont\footnotesize\mdseries\unboldmath (#3)\ $t=#4$}}}}
\newcommand{\exactpanelcaption}[1]{\makebox[.495\linewidth][l]{\hspace{0.2767380065\linewidth}\makebox[0pt][c]{{\figurelabelstyle#1}}}}
\newcommand{\exactplot}[3]{%
\begingroup
\setlength{\unitlength}{.495\linewidth}%
\begin{picture}(1,0.7390134304)%
\put(0,0){\includegraphics[width=.495\linewidth,viewport={#3},clip]{#1}}%
\put(0.0224215247,0.4165919170){\makebox(0,0){\rotatebox{90}{{\figurelabelstyle $L^2$-error}}}}%
\put(0.5590666798,0.0358744395){\makebox(0,0){{\figurelabelstyle #2}}}%
\end{picture}%
\endgroup}
\newcommand{\declarationheading}[1]{\par\addvspace{3pt}\noindent\textbf{#1}\enspace\ignorespaces}
\journalname{}
\def\makeheadbox{\relax}
\newcounter{mhdalgorithm}
\newcounter{mhdremark}[section]
\renewcommand{\themhdremark}{\thesection.\arabic{mhdremark}}
\newenvironment{mhdalgorithm}[1]{\par\Needspace{5\baselineskip}\addvspace{\bigskipamount}\refstepcounter{mhdalgorithm}\noindent\textbf{Scheme~\themhdalgorithm}\ \textit{(#1).}\enspace\setlength{\abovedisplayskip}{7pt plus 2pt minus 2pt}\setlength{\belowdisplayskip}{7pt plus 2pt minus 2pt}\setlength{\abovedisplayshortskip}{4pt plus 1pt}\setlength{\belowdisplayshortskip}{5pt plus 1pt}\ignorespaces}{\par\addvspace{\bigskipamount}}
\newcommand{\mhdstep}[2]{\par\smallskip\noindent\textbf{Step~\themhdalgorithm.#1.}\enspace #2\enspace\ignorespaces}
\newenvironment{mhdremark}[1]{\par\smallskip\refstepcounter{mhdremark}\noindent\textbf{Remark~\themhdremark.}\ \textit{#1.}\enspace\ignorespaces}{\par\smallskip}

\newcommand{\comparisonpanelcaption}[1]{\makebox[.331\linewidth][l]{\hspace*{.1784\linewidth}\makebox[0pt][c]{{\figurelabelstyle #1}}}}

\newcommand{\rapidpanel}[2]{%
\begin{minipage}{.331\linewidth}
\centering
\begin{tabular}{@{}c@{\hspace{1pt}}c@{}}
\raisebox{0pt}[0pt][0pt]{\makebox[.075\linewidth][c]{{\fontsize{7pt}{8pt}\selectfont$#2$}}}&
\raisebox{-.5\height}{\includegraphics[width=.91\linewidth]{#1}}\\[-1pt]
&{\fontsize{8pt}{9pt}\selectfont$t$}
\end{tabular}
\end{minipage}}

\begin{document}
\title{High-order BDF$k$--GSAV schemes and their time-filtered extensions for incompressible magnetohydrodynamics}
\titlerunning{High-order BDF$k$--GSAV and time-filtered schemes for MHD}
\author{Haijin Li \and Weilong Wang}
\authorrunning{Haijin Li and Weilong Wang}
\institute{Haijin Li, Weilong Wang (corresponding author) \at
School of Mathematics, Southwestern University of Finance and Economics, Chengdu, 611130, China\\
\email{wangwl@swufe.edu.cn}}
\date{}
\maketitle
\begin{abstract}
We construct high-order generalized scalar auxiliary variable (GSAV) schemes and their time-filtered variants (GSAV-TF) for incompressible magnetohydrodynamics (MHD), using a divergence-free spectral method for the spatial discretization of velocity and magnetic field. In time, both classes are based on the $k$-step backward differentiation formula (BDF$k$). The GSAV schemes combine BDF prediction with the scalar auxiliary variable (SAV) method and are first- to fourth-order accurate, while the GSAV-TF schemes further incorporate time filtering (TF) and retain second- to fourth-order accuracy. We prove unconditional stability and uniform boundedness of the numerical solution for the constant-step schemes and develop adaptive time-stepping schemes for both families. Numerical experiments in two and three dimensions confirm the expected temporal convergence orders of the proposed schemes for both time-stepping strategies, and comparisons across orders show that higher-order schemes resolve complex flow structures more clearly. The results for the physical test cases further show that the proposed approach exhibits good numerical performance.
\end{abstract}

\section{Introduction}\label{sec:introduction}
The incompressible magnetohydrodynamic (MHD) equations describe the interaction between an electrically conducting fluid and a magnetic field. Spatially, the discretization scheme must strictly preserve the divergence constraints on both velocity and magnetic field. Temporally, the Lorentz force and magnetic induction terms couple the evolution of the two fields nonlinearly~\cite{HuMaXu2017,LiWangXu2020}. Consequently, a fully implicit time discretization generally requires solving a coupled nonlinear system at each time step. To reduce the computational cost of long-time simulations, decoupling the velocity and magnetic fields is highly desirable. However, since the coupling terms cancel each other in the continuous total energy balance, their discrete treatment directly affects the stability of the decoupled scheme. Moreover, accurately capturing rapid transitions requires sufficient temporal accuracy and an appropriate adaptive time-stepping strategy.

To preserve both divergence constraints, various finite element methods have been developed. For instance, Hiptmair et al.~\cite{HiptmairLiMaoZheng2018} developed a finite element formulation with a divergence-conforming velocity space and a magnetic vector potential. In addition, constrained transport and weak Galerkin methods provide alternative exactly divergence-free approximations for both fields~\cite{LiZhangZheng2021,ZhangZhangXie2024}. Turning to spectral discretizations, Qin, Li, and Yang~\cite{QinLiYang2023} incorporated the constraints into the velocity and magnetic bases, respectively, so that both discrete fields are divergence-free pointwise. They established unconditional energy stability for first- and second-order backward differentiation formula (BDF) schemes and examined higher-order schemes numerically.

The cost of coupled time advancement has also motivated linearization and decoupling strategies for the time discretization. Semi-implicit and penalty-projection methods simplify the treatment of the coupling terms~\cite{ShenHuangDong2023,DuSuFeng2024}, while fully decoupled formulations advance velocity and magnetic field through separate subproblems~\cite{HuangHuangTangYin2025,GuoMeiJiang2024}. Explicit extrapolation decouples the field equations by evaluating the nonlinear terms from known solutions; however, it generally prevents exact cancellation of the extrapolated Lorentz and induction terms in the discrete energy balance. Scalar auxiliary variable (SAV) methods combine linear equations for the fields with a scalar energy equation, providing a framework for stable time discretization~\cite{ShenXuYang2018,HuangShenYang2020}. For general dissipative systems, Huang and Shen~\cite{HuangShen2022} introduced a polynomial correction and established uniform bounds for high-order BDF--SAV solutions in the norm associated with the principal linear operator in the energy. High-order auxiliary-variable schemes have also been developed for the incompressible Navier--Stokes equations~\cite{WuHuangShen2022JCP}. For MHD, Li et al.~\cite{LiWangShen2022} analyzed first- and second-order implicit--explicit SAV schemes, and Ma and Huang~\cite{MaHuang2026} combined the generalized scalar auxiliary variable (GSAV) approach with penalty projection at these orders. More recently, Ding, Mao, and Xi~\cite{DingMaoXi2026} employed GSAV in a consistent splitting scheme and proved local-in-time optimal second-order error estimates for velocity, magnetic field, and pressure in three dimensions.

Further improvements in temporal accuracy can be obtained through time filtering (TF), which combines the current numerical solution with stored history values without additional prediction solves. Guzel and Layton~\cite{GuzelLayton2018} increased the order of backward Euler from one to two, and DeCaria et al.~\cite{DeCariaGuzelLaytonLi2021} constructed embedded formulas of orders two, three, and four from a single BDF3 solve. Applications to variable-density Navier--Stokes equations and natural convection have demonstrated the potential of filtering for fluid computations~\cite{LiWuFeng2023,WuLiFeng2023}. For MHD systems, Cibik et al.~\cite{CibikErogluKaya2020} applied TF to backward Euler methods, and Wang et al.~\cite{WangWuLi2025} integrated filtering with pressure-correction strategies. On nonuniform time grids, the filter weights depend on the local time nodes, as in the variable-step geothermal method of Qin et al.~\cite{QinWangLi2022}, and variable-step BDF methods have likewise been analyzed for Navier--Stokes and MHD equations~\cite{DiMaShenZhang2023,DingLuoMao2026,ZhangChen2026}. To further enhance stability, the combination of auxiliary variables and filtering has been explored. Jiang et al.~\cite{Jiang2025} investigated this for second-order natural convection calculations. For incompressible MHD, Wei et al.~\cite{WeiMaMei2026} combined a constant SAV with a filtered backward Euler step to obtain a second-order decoupled scheme and its adaptive extension.

The second-order studies above demonstrate that combining auxiliary variables with TF yields stable schemes with decoupled field equations. Extending this approach to third- and fourth-order MHD discretizations requires choosing the nonlinear extrapolation, GSAV correction, and numerical startup with compatible temporal accuracy, while simultaneously establishing stability for the final filtered solution. To this end, we develop high-order BDF$k$--GSAV and BDF$k$--GSAV--TF schemes based on exactly divergence-free spectral spaces. The main contributions are summarized as follows.

\begin{enumerate}
\renewcommand{\labelenumi}{(\roman{enumi})}
\item \textbf{Temporal discretization:} We construct BDF$k$--GSAV schemes of temporal order $k$ ($1\le k\le4$) and BDF$k$--GSAV--TF schemes of temporal order $k+1$ ($1\le k\le3$).
\item \textbf{Stability analysis:} For a fixed spatial discretization with homogeneous boundary conditions and zero forcing, we prove unique solvability for both families of constant-step schemes, together with unconditional stability and uniform boundedness of the numerical solution.
\item \textbf{Adaptive time-stepping:} We extend the constant-step schemes to nonuniform time grids and develop adaptive time-stepping schemes for BDF$k$--GSAV and BDF$k$--GSAV--TF.
\end{enumerate}

The remainder of the paper is organized as follows. Section~\ref{sec:preliminaries} presents the MHD model and divergence-free spectral discretization. Section~\ref{sec:time} constructs the constant-step BDF$k$--GSAV and BDF$k$--GSAV--TF schemes. Section~\ref{sec:stability} establishes unique solvability and unconditional stability of these schemes, together with uniform boundedness of the numerical solution. Section~\ref{sec:variable-step} develops the corresponding schemes on nonuniform time grids with adaptive step-size control. Section~\ref{sec:numerics} presents accuracy tests for temporal convergence, comparisons of constant and adaptive time stepping, and simulations of representative MHD problems. Section~\ref{sec:conclusions} concludes the paper.

\section{Governing equations and preliminaries}\label{sec:preliminaries}
\subsection{MHD model and energy balance}\label{sec:model}
We consider the incompressible MHD equations describing the interaction of an electrically conducting fluid with a magnetic field~\cite{ZhangHeYang2022,DuSuFeng2024}. Let $\Omega\subset\mathbb R^d$, $d=2,3$, be a bounded connected domain with boundary $\Gamma=\partial\Omega$ and outward unit normal $\bm n$. For $0<t\le T$, the velocity $\bfu$, magnetic field $\bfB$, and hydrodynamic pressure $p$ satisfy the nondimensional equations below on $\Omega$, with homogeneous boundary conditions for the analysis.
\begin{equation}\label{eq:intro-mhd-system}
\left\{\begin{aligned}
&\partial_t\bfu-\nu\Delta\bfu+(\bfu\cdot\nabla)\bfu+\nabla p
 +\mathrm{Sc}\,\bfB\times(\curl\bfB)=\bff,\\
&\partial_t\bfB+\mu\curl\curl\bfB-\curl(\bfu\times\bfB)=\bfg,\\
&\nabla\cdot\bfu=0,\qquad \nabla\cdot\bfB=0,\\
&\bfu=\bm0,\qquad \bfB\cdot\bm n=0,\qquad \bm n\times\curl\bfB=\bm0\mhdcondition{\text{on }\partial\Omega.}
\end{aligned}\right.
\end{equation}
Here $\bff$ is the external force in the momentum equation and $\bfg$ is the source term in the magnetic induction equation. The kinematic viscosity and magnetic diffusivity are $\nu=\mathrm{Re}^{-1}>0$ and $\mu=\mathrm{Rm}^{-1}>0$, where $\mathrm{Re}$ and $\mathrm{Rm}$ are the fluid and magnetic Reynolds numbers; $\mathrm{Sc}>0$ is the coupling coefficient. The initial fields $\bfu(\cdot,0)=\bfu_0$ and $\bfB(\cdot,0)=\bfB_0$ are divergence-free and compatible with the boundary conditions, and the magnetic source $\bfg$ satisfies $\nabla\cdot\bfg=0$. The condition $(p,1)=0$ fixes the pressure constant.
Throughout, $(\cdot,\cdot)$ and $\|\cdot\|$ denote the $L^2(\Omega)$ inner product and norm. The total energy $E$, dissipation rate $D$, and power input $P_f$ are defined by
\begin{align}
E(\bfu,\bfB)&=\tfrac12\|\bfu\|^2+\tfrac{\mathrm{Sc}}2\|\bfB\|^2,\label{eq:total-energy}\\[2pt]
D(\bfu,\bfB)&=\nu\|\nabla\bfu\|^2+\mathrm{Sc}\,\mu\|\curl\bfB\|^2,\label{eq:dissipation-rate}\\[2pt]
P_f(t;\bfu,\bfB)&=(\bff(t),\bfu)+\mathrm{Sc}(\bfg(t),\bfB).\label{eq:source-power}
\end{align}
Testing the momentum and magnetic induction equations with $\bfu$ and $\mathrm{Sc}\,\bfB$, respectively, and integrating by parts eliminates the convection and pressure contributions by the divergence constraints and boundary conditions in~\eqref{eq:intro-mhd-system}. The identity $(\bfB\times\curl\bfB,\bfu)=(\bfu\times\bfB,\curl\bfB)$ cancels the coupling terms, yielding the energy balance
\begin{equation}\label{eq:continuous-energy}
\frac{\mathrm dE}{\mathrm dt}=-D+P_f.
\end{equation}

\subsection{Exactly divergence-free spectral spaces}\label{sec:spatial-framework}
The velocity and magnetic spectral spaces on $\Omega=(-1,1)^d$ are constructed from a common normalized one-dimensional clamped Legendre family using tensor products and differentiation. These spaces satisfy both divergence constraints exactly and the essential boundary conditions in~\eqref{eq:intro-mhd-system}.

\subsubsection{One-dimensional factors}\label{sec:main-1d-factors}
Let $L_j$ denote the $j$th Legendre polynomial, and let $M,N\ge4$ be the polynomial degrees of the velocity and magnetic fields, respectively. The normalized clamped factors are defined by
\begin{equation}\label{eq:main-clamped-core}
\Hc{i}(s)=\frac{L_i(s)-\dfrac{2(2i+5)}{2i+7}L_{i+2}(s)
 +\dfrac{2i+3}{2i+7}L_{i+4}(s)}{(2i+3)\sqrt{2(2i+5)}}.
\end{equation}
Here $i\ge0$. Equation~\eqref{eq:main-clamped-core} gives $\Hc{i}(\pm1)=(\Hc{i})'(\pm1)=0$. Define the low-degree completion modes and derivative factors by
\begin{equation*}
\psi_0(s)=\frac{s^2-1}{2\sqrt2},\quad
\psi_1(s)=\frac{s^3-s}{2\sqrt6},\quad
\psi_{i+2}=\Hc{i},\quad
\varphi_j=\psi_j',\quad
\theta_\ell=-\varphi_{\ell+2},
\end{equation*}
where $i,j\ge0$ and $0\le\ell\le M-4$.
Choose two $L^2(-1,1)$-orthonormal completion modes $\Theta_1,\Theta_2$ that are orthogonal to the preceding $\theta_\ell$ and have mutually orthogonal derivatives.
Let $\mathbb P_m$ denote the space of polynomials of degree at most $m$ on $(-1,1)$. The one-dimensional polynomial spaces used to construct the velocity and magnetic component spaces are defined by
\begin{equation*}
\hspace{4em}
\begin{aligned}
&X_0^M=\{v\in \mathbb P_M:v(\pm1)=0\}
 =\operatorname{span}\{\theta_0,\ldots,\theta_{M-4},\Theta_1,\Theta_2\},\\
&X_0^N=\{v\in \mathbb P_N:v(\pm1)=0\}
 =\operatorname{span}\{\Hc{0},\ldots,\Hc{N-4},\psi_0,\psi_1\},\\
&X_C^M=\{v\in \mathbb P_M:v(\pm1)=v'(\pm1)=0\}
 =\operatorname{span}\{\Hc{0},\ldots,\Hc{M-4}\}.
\end{aligned}
\end{equation*}

\subsubsection{Two- and three-dimensional spaces and bases}\label{sec:main-multid-spaces}
In two dimensions, the velocity and magnetic components belong to
\begin{equation*}
\begin{aligned}
&u_1\in X_C^M\otimes X_0^M,\\
&u_2\in X_0^M\otimes X_C^M,
\end{aligned}
\qquad
\begin{aligned}
&B_1\in X_0^N\otimes\mathbb P_{N-1},\\
&B_2\in\mathbb P_{N-1}\otimes X_0^N.
\end{aligned}
\end{equation*}
In three dimensions, with tensor factors ordered as $x,y,z$, the component spaces are
\begin{equation*}
\begin{aligned}
&u_1\in X_C^M\otimes X_0^M\otimes X_0^M,\\
&u_2\in X_0^M\otimes X_C^M\otimes X_0^M,\\
&u_3\in X_0^M\otimes X_0^M\otimes X_C^M,
\end{aligned}
\qquad
\begin{aligned}
&B_1\in X_0^N\otimes\mathbb P_{N-1}\otimes\mathbb P_{N-1},\\
&B_2\in\mathbb P_{N-1}\otimes X_0^N\otimes\mathbb P_{N-1},\\
&B_3\in\mathbb P_{N-1}\otimes\mathbb P_{N-1}\otimes X_0^N.
\end{aligned}
\end{equation*}
Imposing the pointwise divergence-free constraints on the above component spaces yields the velocity space $V_h^u$ and the magnetic space $V_h^B$, whose respective two-dimensional bases are given by
\begin{align}
&\bm V_{ij}=\bigl(\psi_{i+2}(x)\varphi_{j+2}(y),-\varphi_{i+2}(x)\psi_{j+2}(y)\bigr)^{\mathrm T},\label{eq:main-2d-velocity-basis}\\[2pt]
&\bm W_{mn}=\bigl(\psi_{m-1}(x)\varphi_{n-1}(y),-\varphi_{m-1}(x)\psi_{n-1}(y)\bigr)^{\mathrm T}.\label{eq:main-2d-magnetic-basis}
\end{align}
Here $0\le i,j\le M-4$ and $1\le m,n\le N-1$. The relation $\varphi_j=\psi_j'$ gives
\begin{equation*}
\begin{aligned}
&\nabla\cdot\bm V_{ij}
=\varphi_{i+2}(x)\varphi_{j+2}(y)-\varphi_{i+2}(x)\varphi_{j+2}(y)=0,\\
&\nabla\cdot\bm W_{mn}
=\varphi_{m-1}(x)\varphi_{n-1}(y)-\varphi_{m-1}(x)\varphi_{n-1}(y)=0.
\end{aligned}
\end{equation*}
The three-dimensional velocity basis comprises the following three families:
\begin{equation}\label{eq:main-3d-velocity-bases}
\begin{aligned}
&\bm V^{xz}_{ik}[v]=\bigl(\psi_{i+2}v\varphi_{k+2},\ 0,\ -\varphi_{i+2}v\psi_{k+2}\bigr)^{\mathrm T},\\
&\bm V^{yz}_{jk}[v]=\bigl(0,\ v\psi_{j+2}\varphi_{k+2},\ -v\varphi_{j+2}\psi_{k+2}\bigr)^{\mathrm T},\\
&\bm V^{xy}_{ija}=\bigl(\psi_{i+2}\varphi_{j+2}\Theta_a,\ -\varphi_{i+2}\psi_{j+2}\Theta_a,\ 0\bigr)^{\mathrm T}.
\end{aligned}
\end{equation}
\begingroup
\emergencystretch=4em
\raggedright
Here $i,j,k=0,\ldots,M-4$, $a=1,2$, and $v$ ranges over the listed basis of $X_0^M$.\par
\endgroup
The three-dimensional magnetic basis consists of the following five families:
\begin{equation}\label{eq:main-3d-magnetic-bases}
\begin{aligned}
&\bm W^1_{mnl}=\bigl(\psi_{m-1}\varphi_{n-1}\varphi_{l-1},\ -\varphi_{m-1}\psi_{n-1}\varphi_{l-1},\ 0\bigr)^{\mathrm T},\\
&\bm W^2_{mnl}=\bigl(\psi_{m-1}\varphi_{n-1}\varphi_{l-1},\ 0,\ -\varphi_{m-1}\varphi_{n-1}\psi_{l-1}\bigr)^{\mathrm T},\\
&\bm W^x_{nl}=\bigl(0,\ \psi_{n-1}(y)\varphi_{l-1}(z),\ -\varphi_{n-1}(y)\psi_{l-1}(z)\bigr)^{\mathrm T},\\
&\bm W^y_{ml}=\bigl(\psi_{m-1}(x)\varphi_{l-1}(z),\ 0,\ -\varphi_{m-1}(x)\psi_{l-1}(z)\bigr)^{\mathrm T},\\
&\bm W^z_{mn}=\bigl(\psi_{m-1}(x)\varphi_{n-1}(y),\ -\varphi_{m-1}(x)\psi_{n-1}(y),\ 0\bigr)^{\mathrm T}.
\end{aligned}
\end{equation}
Here the indices $m,n,l$ range from $1$ to $N-1$. Using $\varphi_j=\psi_j'$, the divergences of the $xz$ velocity family and the first magnetic family are
\begin{equation*}
\begin{aligned}
&\nabla\cdot\bm V^{xz}_{ik}[v]
=v(y)\bigl[\psi_{i+2}'(x)\varphi_{k+2}(z)-\varphi_{i+2}(x)\psi_{k+2}'(z)\bigr]=0,\\
&\nabla\cdot\bm W^1_{mnl}
=\varphi_{l-1}(z)\bigl[\psi_{m-1}'(x)\varphi_{n-1}(y)-\varphi_{m-1}(x)\psi_{n-1}'(y)\bigr]=0.
\end{aligned}
\end{equation*}
The other three-dimensional families satisfy the same cancellation. Hence the two- and three-dimensional velocity and magnetic spaces spanned by the bases in~\eqref{eq:main-2d-velocity-basis}--\eqref{eq:main-3d-magnetic-bases} are pointwise divergence-free.
The pressure space $Q_h$ is constructed using the hierarchical Legendre basis in~\cite{Shen1994,BeriotPrinnGabard2016}.

\section{Numerical schemes}\label{sec:time}
In this section, we construct constant-step GSAV schemes for the incompressible MHD equations~\eqref{eq:intro-mhd-system} and combine them with TF.
The interval $[0,T]$ is partitioned into $N_T$ uniform time steps, with $0=t^0<t^1<\cdots<t^{N_T}=T$, $t^n=n\Delta t$, and $\Delta t=T/N_T$. For a sequence of discrete field values $\{\phi^j\}$, the BDF coefficient $\alpha_k$, history term $\mathcal{A}_k$, and extrapolation operator $\mathcal{B}_m$, following the notation in~\cite{HuangShen2022}, are summarized in Table~\ref{tab:bdf-coefficients}.

\begingroup
\setlength{\intextsep}{5pt plus 1pt minus 1pt}
\begin{table}[H]
\renewcommand{\arraystretch}{1.25}
\caption{Constant-step BDF coefficients and explicit extrapolation.}\label{tab:bdf-coefficients}
\centering
\setlength{\tabcolsep}{5pt}
\begin{tabular}{@{\hspace{6pt}}cclcl@{\hspace{6pt}}}
\toprule
$k$&$\alpha_k$&$\mathcal{A}_k(\phi^n)$&$m$&$\mathcal{B}_m(\phi^n)$\\
\midrule
1&$1$&$\phi^n$&1&$\phi^n$\\
\addlinespace
2&$\dfrac{3}{2}$&$2\phi^n-\dfrac{1}{2}\phi^{n-1}$&2&$2\phi^n-\phi^{n-1}$\\
\addlinespace
3&$\dfrac{11}{6}$&$3\phi^n-\dfrac{3}{2}\phi^{n-1}+\dfrac{1}{3}\phi^{n-2}$&3&$3\phi^n-3\phi^{n-1}+\phi^{n-2}$\\
\addlinespace
4&$\dfrac{25}{12}$&$4\phi^n-3\phi^{n-1}+\dfrac{4}{3}\phi^{n-2}-\dfrac{1}{4}\phi^{n-3}$&4&$4\phi^n-6\phi^{n-1}+4\phi^{n-2}-\phi^{n-3}$\\
\bottomrule
\end{tabular}
\end{table}
\endgroup
\FloatBarrier

\Needspace{8\baselineskip}
In the constant-step BDF$k$--GSAV scheme, the predicted and GSAV-corrected values of the velocity and magnetic fields are denoted by $\bar{\bm a}$ and $\widehat{\bm a}$, respectively.  In the time discretizations below, $\bm v\in V_h^u$, $\bm C\in V_h^B$, and $q\in Q_h$ denote arbitrary test functions.

\begin{mhdalgorithm}{Constant-step BDF$k$--GSAV}\label{alg:constant-bdf}
Given the numerical history $\{(\bfu^j,\bfB^j,p^j)\}_{j=n-k+1}^{n}$, $R^n$, and the step size $\Delta t$, the update for $n=k-1,\ldots,N_T-1$ consists of the following five steps, with $\phi^*=\mathcal{B}_k(\phi^n)$ for $\phi\in\{\bfu,\bfB\}$.

\mhdstep{1}{Find $\bar\bfu^{\,n+1}\in V_h^u$ as the solution of}
\begin{equation}\label{eq:bdf-velocity-prediction}
\begin{split}
&\left(\frac{\alpha_k\bar\bfu^{\,n+1}-\mathcal{A}_k(\bfu^n)}{\Delta t},\bm v\right)
 +\mathrm{Re}^{-1}(\nabla\bar\bfu^{\,n+1},\nabla\bm v)\\[2pt]
&=(\bff^{n+1},\bm v)-((\bfu^*\cdot\nabla)\bfu^*,\bm v)
 -\mathrm{Sc}(\bfB^*\times\curl\bfB^*,\bm v).
\end{split}
\end{equation}
\mhdstep{2}{Find $\bar\bfB^{\,n+1}\in V_h^B$ as the solution of}
\begin{equation}\label{eq:bdf-prediction}
\begin{split}
&\left(\frac{\alpha_k\bar\bfB^{\,n+1}-\mathcal{A}_k(\bfB^n)}{\Delta t},\bm C\right)
 +\mathrm{Rm}^{-1}(\curl\bar\bfB^{\,n+1},\curl\bm C)\\[2pt]
&=(\bfg^{n+1},\bm C)+(\bfu^*\times\bfB^*,\curl\bm C).
\end{split}
\end{equation}
\mhdstep{3}{Find $(R^{n+1},\xi^{n+1})$ as the solution of}
\begin{gather}
\frac{R^{n+1}-R^n}{\Delta t}
 =-\xi^{n+1}\overline D^{n+1}+\overline P_f^{n+1},\label{eq:gsav-discrete-balance}\\[2pt]
\xi^{n+1}=\frac{R^{n+1}}{\overline E^{n+1}+c_0}.\label{eq:gsav-energy-ratio}
\end{gather}
\mhdstep{4}{Compute the GSAV correction by}
\begin{align}
\bfu^{n+1}&=\eta_{\mathrm{sav},k}^{n+1}\bar\bfu^{\,n+1},\label{eq:gsav-correction-fields}\\[2pt]
\bfB^{n+1}&=\eta_{\mathrm{sav},k}^{n+1}\bar\bfB^{\,n+1},\label{eq:gsav-correction-fields-magnetic}
\end{align}
where $\eta_{\mathrm{sav},k}^{n+1}=1-(1-\xi^{n+1})^{k+1}$.
\mhdstep{5}{Find $p^{n+1}\in Q_h$ as the solution of}
\begin{equation}\label{eq:pressure-projection}
\begin{split}
(\nabla p^{n+1},\nabla q)
 &=(\bff^{n+1}-(\bfu^{n+1}\cdot\nabla)\bfu^{n+1}
 -\mathrm{Sc}\,\bfB^{n+1}\times\curl\bfB^{n+1},\nabla q)\\[2pt]
&\quad-\mathrm{Re}^{-1}(\curl\curl\bfu^{n+1},\nabla q).
\end{split}
\end{equation}
\end{mhdalgorithm}

Combining Scheme~\ref{alg:constant-bdf} with TF, $\mathcal{B}_{k+1}$ extrapolation, and correction exponent $k+2$ gives the following scheme of order $k+1$~\cite{DeCariaGuzelLaytonLi2021}. The filter weights are given by $\omega_k=[(k+1)\alpha_{k+1}]^{-1}$ for $1\le k\le3$, with $(\omega_1,\omega_2,\omega_3)=(1/3,2/11,3/25)$.

\begin{mhdalgorithm}{Constant-step BDF$k$--GSAV--TF}\label{alg:constant-filter}
Given the numerical history $\{(\bfu^j,\bfB^j,p^j)\}_{j=n-k}^{n}$, $R^n$, and the step size $\Delta t$, the update for $n=k,\ldots,N_T-1$ consists of the following six steps, with $\phi^*=\mathcal{B}_{k+1}(\phi^n)$ for $\phi\in\{\bfu,\bfB\}$.

\mhdstep{1}{Find $\bar\bfu^{\,n+1}\in V_h^u$ as the solution of}
\begin{equation}\label{eq:filtered-velocity-prediction}
\begin{split}
&\left(\frac{\alpha_k\bar\bfu^{\,n+1}-\mathcal{A}_k(\bfu^n)}{\Delta t},\bm v\right)
 +\mathrm{Re}^{-1}(\nabla\bar\bfu^{\,n+1},\nabla\bm v)\\[2pt]
&=(\bff^{n+1},\bm v)-((\bfu^*\cdot\nabla)\bfu^*,\bm v)
 -\mathrm{Sc}(\bfB^*\times\curl\bfB^*,\bm v).
\end{split}
\end{equation}
\mhdstep{2}{Find $\bar\bfB^{\,n+1}\in V_h^B$ as the solution of}
\begin{equation}\label{eq:filtered-magnetic-prediction}
\begin{split}
&\left(\frac{\alpha_k\bar\bfB^{\,n+1}-\mathcal{A}_k(\bfB^n)}{\Delta t},\bm C\right)
 +\mathrm{Rm}^{-1}(\curl\bar\bfB^{\,n+1},\curl\bm C)\\[2pt]
&=(\bfg^{n+1},\bm C)+(\bfu^*\times\bfB^*,\curl\bm C).
\end{split}
\end{equation}
\mhdstep{3}{Find $(R^{n+1},\xi^{n+1})$ as the solution of}
\begin{gather}
\frac{R^{n+1}-R^n}{\Delta t}=-\xi^{n+1}\overline D^{n+1}+\overline P_f^{n+1},\label{eq:filtered-scalar-update}\\[2pt]
\xi^{n+1}=\frac{R^{n+1}}{\overline E^{n+1}+c_0}.\label{eq:filtered-energy-ratio}
\end{gather}
\mhdstep{4}{Compute the GSAV correction by}
\begin{align}
\widehat\bfu^{\,n+1}&=\eta_{\mathrm{sav},k}^{\mathrm{TF},n+1}\bar\bfu^{\,n+1},\label{eq:filtered-extrapolation-correction-fields}\\[2pt]
\widehat\bfB^{\,n+1}&=\eta_{\mathrm{sav},k}^{\mathrm{TF},n+1}\bar\bfB^{\,n+1},\label{eq:filtered-extrapolation-correction-fields-magnetic}
\end{align}
where $\eta_{\mathrm{sav},k}^{\mathrm{TF},n+1}=1-(1-\xi^{n+1})^{k+2}$.
\mhdstep{5}{Compute the filtered fields by}
\begin{align}
\bfu^{n+1}&=\widehat\bfu^{\,n+1}
 -\omega_k\bigl[\widehat\bfu^{\,n+1}-\bfu^*\bigr],\label{eq:constant-field-filter}\\[2pt]
\bfB^{n+1}&=\widehat\bfB^{\,n+1}
 -\omega_k\bigl[\widehat\bfB^{\,n+1}-\bfB^*\bigr].\label{eq:constant-field-filter-magnetic}
\end{align}
\mhdstep{6}{Find $p^{n+1}\in Q_h$ as the solution of}
\begin{equation}\label{eq:filtered-pressure-projection}
\begin{split}
(\nabla p^{n+1},\nabla q)
 &=(\bff^{n+1}-(\bfu^{n+1}\cdot\nabla)\bfu^{n+1}
 -\mathrm{Sc}\,\bfB^{n+1}\times\curl\bfB^{n+1},\nabla q)\\[2pt]
&\quad-\mathrm{Re}^{-1}(\curl\curl\bfu^{n+1},\nabla q).
\end{split}
\end{equation}
\end{mhdalgorithm}

Eliminating the corrected fields from~\eqref{eq:constant-field-filter}--\eqref{eq:constant-field-filter-magnetic} gives the following equivalent formulation for the stability analysis.

\begin{mhdalgorithm}{Equivalent constant-step BDF$k$--GSAV--TF}\label{alg:equivalent-filter}
The following two steps replace Steps~\ref{alg:constant-filter}.5--\ref{alg:constant-filter}.6 of Scheme~\ref{alg:constant-filter}.

\mhdstep{1}{Find $(\bfu^{n+1},\bfB^{n+1})\in V_h^u\times V_h^B$ as the solution of}
\begin{align}
\mathcal F_k(\bfu^{n+1})&=\eta_{\mathrm{sav},k}^{\mathrm{TF},n+1}\bar\bfu^{\,n+1},\label{eq:equivalent-final-fields}\\[2pt]
\mathcal F_k(\bfB^{n+1})&=\eta_{\mathrm{sav},k}^{\mathrm{TF},n+1}\bar\bfB^{\,n+1},\label{eq:equivalent-final-fields-magnetic}
\end{align}
where
\begin{align*}
\mathcal F_k(\bfu^{n+1})
 &=\frac{\bfu^{n+1}-\omega_k\bfu^*}{1-\omega_k},\\[2pt]
\mathcal F_k(\bfB^{n+1})
 &=\frac{\bfB^{n+1}-\omega_k\bfB^*}{1-\omega_k}.
\end{align*}
\mhdstep{2}{Find $p^{n+1}\in Q_h$ as the solution of}
\begin{equation}\label{eq:equivalent-pressure-projection}
\begin{split}
(\nabla p^{n+1},\nabla q)
 &=(\bff^{n+1}-(\bfu^{n+1}\cdot\nabla)\bfu^{n+1}
 -\mathrm{Sc}\,\bfB^{n+1}\times\curl\bfB^{n+1},\nabla q)\\[2pt]
&\quad-\mathrm{Re}^{-1}(\curl\curl\bfu^{n+1},\nabla q).
\end{split}
\end{equation}
\end{mhdalgorithm}

\begin{mhdremark}{Numerical startup}\label{rem:numerical-startup}
For temporal orders $r=2,3,4$, BDF1--GSAV and the Ascher--Ruuth--Spiteri (ARS) schemes ARS222 and ARS233~\cite{AscherRuuthSpiteri1997} generate $r-1$ startup levels, respectively, using step size $\Delta t$. Each startup step includes the scalar update, correction $1-(1-\xi)^r$, and pressure solve. In BDF$k$--GSAV--TF, TF begins with the update from $t^k$ to $t^{k+1}$, after the $k$ startup steps.
\end{mhdremark}

\begingroup
\setlength{\abovedisplayskip}{8pt plus 2pt minus 2pt}
\setlength{\belowdisplayskip}{8pt plus 2pt minus 2pt}
\setlength{\abovedisplayshortskip}{4pt plus 1pt}
\setlength{\belowdisplayshortskip}{5pt plus 1pt}
\section{Solvability and stability analysis}\label{sec:stability}
Throughout this section, $\Omega$ is bounded and connected, the homogeneous boundary conditions~\eqref{eq:intro-mhd-system} hold, and $\bff=\bfg=\bm0$. The parameters $\mathrm{Re},\mathrm{Rm},\mathrm{Sc},c_0$ are positive, the spatial discretization is fixed, and the discrete linear systems are solved exactly. The pressure space satisfies $Q_h\subset H^1(\Omega)\cap L_0^2(\Omega)$. The auxiliary variable is initialized by $R^0=E(\bfu^0,\bfB^0)+c_0$. The predicted energy and dissipation rate at each startup or multistep update are
\begin{equation*}
\begin{aligned}
\overline E^{n+1}&=E(\bar\bfu^{\,n+1},\bar\bfB^{\,n+1}),\\
\overline D^{n+1}&=D(\bar\bfu^{\,n+1},\bar\bfB^{\,n+1}).
\end{aligned}
\end{equation*}
The weighted field pairs are
\begin{equation*}
\begin{gathered}
\bm W^n=(\bfu^n,\sqrt{\mathrm{Sc}}\,\bfB^n),\\
\widehat{\bm W}^{\,n}=(\widehat\bfu^{\,n},\sqrt{\mathrm{Sc}}\,\widehat\bfB^{\,n}).
\end{gathered}
\end{equation*}
The energy definition gives
\begin{equation}\label{eq:stability-energy-identity}
\|\bm W^n\|^2=\|\bfu^n\|^2+\mathrm{Sc}\|\bfB^n\|^2=2E(\bfu^n,\bfB^n).
\end{equation}

\begin{lemma}[Unique solvability]\label{lem:stability-solvability}
For any fixed $\Delta t>0$, the numerical startup steps and multistep updates of Schemes~\ref{alg:constant-bdf} and~\ref{alg:constant-filter} are uniquely solvable. The computed velocity and magnetic field lie in $V_h^u\times V_h^B$, and the pressure is uniquely determined in $Q_h$.
\end{lemma}
\begin{proof}
For fixed history data, the prediction equations are linear, with quadratic forms
\begin{equation}\label{eq:stability-coercivity}
\begin{aligned}
a_u(\bm v,\bm v)&=a\|\bm v\|^2+b\nu\|\nabla\bm v\|^2\ge a\|\bm v\|^2,\\
a_B(\bm C,\bm C)&=a\|\bm C\|^2+b\mu\|\curl\bm C\|^2\ge a\|\bm C\|^2,
\end{aligned}
\end{equation}
where $a>0$ and $b\ge0$, as follows from the BDF coefficients in Table~\ref{tab:bdf-coefficients} and the startup coefficients in~\cite{AscherRuuthSpiteri1997}. Thus~\eqref{eq:stability-coercivity} ensures the unique solvability of all prediction and startup systems.
The scalar update is equivalent to
\begin{gather}
(\overline E^{n+1}+c_0+\Delta t\overline D^{n+1})\xi^{n+1}=R^n,\label{eq:stability-scalar-unique}\\[2pt]
R^{n+1}=\xi^{n+1}(\overline E^{n+1}+c_0).\label{eq:stability-scalar-recover}
\end{gather}
Equation~\eqref{eq:stability-scalar-unique} gives
\begin{equation*}
\xi^{n+1}=\frac{R^n}{\overline E^{n+1}+c_0+\Delta t\overline D^{n+1}},\qquad
\overline E^{n+1}+c_0+\Delta t\overline D^{n+1}\ge c_0>0.
\end{equation*}
Together with~\eqref{eq:stability-scalar-recover}, this uniquely determines $\xi^{n+1}$ and $R^{n+1}$. The explicit GSAV correction and TF yield unique final fields in $V_h^u\times V_h^B$. Since
\begin{equation*}
(\nabla q,\nabla q)=\|\nabla q\|^2>0,\qquad q\in Q_h\setminus\{0\},
\end{equation*}
the pressure equation is also uniquely solvable.
\end{proof}

\begin{theorem}[Unconditional stability of BDF$k$--GSAV]\label{thm:stability-unfiltered}
For $1\le k\le4$ and every fixed $\Delta t>0$, Scheme~\ref{alg:constant-bdf} is unconditionally stable in the sense that
\begin{gather}
0<R^{n+1}\le R^n\le R^0,\label{eq:stability-r-monotone}\\[2pt]
R^{N_T}+\Delta t\sum_{n=0}^{N_T-1}\xi^{n+1}\overline D^{n+1}=R^0,\mhdcondition{N_T\ge1.}\label{eq:stability-r-balance}
\end{gather}
With $C_\eta=5(R^0/c_0)^4$ and $F=C_\eta R^0/\sqrt{2c_0}$, the following bounds hold uniformly in $\Delta t$ and $n$:
\begin{align}
\|\bm W^n\|&\le F,\label{eq:stability-unfiltered-bound}\\
E(\bfu^n,\bfB^n)&\le\frac{F^2}{2},\mhdcondition{n\ge0.}\label{eq:stability-unfiltered-energy-bound}
\end{align}
\end{theorem}
\begin{proof}
The scalar equations~\eqref{eq:stability-scalar-unique}--\eqref{eq:stability-scalar-recover} apply to both startup and multistep updates and give
\begin{gather*}
R^{n+1}=\frac{R^n}{1+\Delta t\overline D^{n+1}/(\overline E^{n+1}+c_0)},\\[2pt]
\xi^{n+1}=\frac{R^{n+1}}{\overline E^{n+1}+c_0}.
\end{gather*}
The denominator is at least one, so $R^n>0$ implies $0<R^{n+1}\le R^n$. Starting from $R^0\ge c_0>0$, induction gives~\eqref{eq:stability-r-monotone}, and the expression for $\xi^{n+1}$ yields
\begin{equation}\label{eq:stability-xi-bound}
0<\xi^{n+1}\le\frac{R^0}{\overline E^{n+1}+c_0}\le\frac{R^0}{c_0}.
\end{equation}
Summing $R^{n+1}-R^n=-\Delta t\xi^{n+1}\overline D^{n+1}$ over $0\le n<N_T$ proves~\eqref{eq:stability-r-balance}.

The correction factor is $\eta=1-(1-\xi)^m$, with $m=k+1$ in multistep updates and $m=k$ in startup steps for $k\ge2$; hence $2\le m\le5$. Since $R^0/c_0\ge1$,~\eqref{eq:stability-xi-bound} implies $|1-\xi|\le R^0/c_0$, giving
\begin{equation}\label{eq:stability-eta-bound}
|\eta|=\xi\left|\sum_{j=0}^{m-1}(1-\xi)^j\right|\le m(R^0/c_0)^{m-1}\xi\le C_\eta\xi\le\frac{C_\eta R^0}{\overline E+c_0}.
\end{equation}
Together with $4c_0\overline E\le(\overline E+c_0)^2$, Equation~\eqref{eq:stability-eta-bound} yields
\begin{equation}\label{eq:stability-corrected-bound}
\|\bm W^{n+1}\|^2=2\overline E^{n+1}|\eta^{n+1}|^2\le\frac{2C_\eta^2(R^0)^2\overline E^{n+1}}{(\overline E^{n+1}+c_0)^2}\le\frac{C_\eta^2(R^0)^2}{2c_0}=F^2.
\end{equation}
The identity $R^0=E(\bfu^0,\bfB^0)+c_0$ and $C_\eta\ge1$ also give
\begin{equation}\label{eq:stability-initial-bound}
\|\bm W^0\|^2=2E(\bfu^0,\bfB^0)\le\frac{(R^0)^2}{2c_0}\le F^2.
\end{equation}
Equations~\eqref{eq:stability-corrected-bound}--\eqref{eq:stability-initial-bound} imply~\eqref{eq:stability-unfiltered-bound}, and the energy identity~\eqref{eq:stability-energy-identity} gives~\eqref{eq:stability-unfiltered-energy-bound}.
\end{proof}

\begin{theorem}[Unconditional stability of BDF$k$--GSAV--TF]\label{thm:stability-unconditional}
For $1\le k\le3$ and every fixed $\Delta t>0$,  Scheme~\ref{alg:equivalent-filter} is unconditionally stable in the sense of~\eqref{eq:stability-r-monotone}--\eqref{eq:stability-r-balance}. Moreover, the numerical velocity and magnetic field satisfy, uniformly in $\Delta t$ and $n$,
\begin{align}
\|\bm W^n\|&\le K_kF,\label{eq:stability-final-bound}\\
E(\bfu^n,\bfB^n)&\le\frac{K_k^2F^2}{2},\mhdcondition{n\ge0.}\label{eq:stability-final-energy-bound}
\end{align}
Here $F=5(R^0/c_0)^4R^0/\sqrt{2c_0}$ and $(K_1,K_2,K_3)=(5/3,27/11,33/5)$.
\end{theorem}
\begin{proof}
The scalar update coincides with that of Scheme~\ref{alg:constant-bdf}, so~\eqref{eq:stability-r-monotone}--\eqref{eq:stability-r-balance} follow as in Theorem~\ref{thm:stability-unfiltered}. The correction powers are $m=k+1$ during startup and $m=k+2$ thereafter, all within $2\le m\le5$. Thus Equations~\eqref{eq:stability-eta-bound}--\eqref{eq:stability-corrected-bound} also hold for the corrected fields $\widehat{\bm W}^{\,n}$. Together with Equation~\eqref{eq:stability-initial-bound} and the unfiltered first $k$ steps, they give
\begin{equation}\label{eq:stability-filter-startup}
\begin{alignedat}{2}
&\max_{0\le j\le k}\|\bm W^j\|\le F,\\
&\|\widehat{\bm W}^{\,n}\|\le F,&&\mhdcondition{n\ge1.}
\end{alignedat}
\end{equation}
The filter relations give $\mathcal F_k(\bm W^n)=\widehat{\bm W}^{\,n}$. For $k=1,2,3$, respectively, they read
\begin{equation*}
\begin{aligned}
&2\widehat{\bm W}^{\,n}=3\bm W^n-2\bm W^{n-1}+\bm W^{n-2},\\
&9\widehat{\bm W}^{\,n}=11\bm W^n-6\bm W^{n-1}+6\bm W^{n-2}-2\bm W^{n-3},\\
&22\widehat{\bm W}^{\,n}=25\bm W^n-12\bm W^{n-1}+18\bm W^{n-2}-12\bm W^{n-3}+3\bm W^{n-4}.
\end{aligned}
\end{equation*}
These recurrences hold for $n\ge k+1$. Taking norms at the first filtered level $n=k+1$ and applying the triangle inequality with~\eqref{eq:stability-filter-startup} gives
\begin{equation}\label{eq:stability-first-filtered-step}
\begin{alignedat}{2}
&k=1:\quad &&3\|\bm W^2\|\le 5F,\\
&k=2:\quad &&11\|\bm W^3\|\le 23F,\\
&k=3:\quad &&25\|\bm W^4\|\le 67F.
\end{alignedat}
\end{equation}
For $n\ge k+2$, combining the recurrences at levels $n$ and $n-1$ with weights $(3,2)$ for $k=1$ and $(2,1)$ for $k=2,3$ yields
\begin{equation}\label{eq:stability-adjacent-filters}
\begin{aligned}
&9\bm W^n=\bm W^{n-2}-2\bm W^{n-3}+6\widehat{\bm W}^{\,n}+4\widehat{\bm W}^{\,n-1},\\
&22\bm W^n=\bm W^{n-1}-6\bm W^{n-2}-2\bm W^{n-3}+2\bm W^{n-4}
 +18\widehat{\bm W}^{\,n}+9\widehat{\bm W}^{\,n-1},\\
&50\bm W^n=-\bm W^{n-1}-24\bm W^{n-2}+6\bm W^{n-3}+6\bm W^{n-4}-3\bm W^{n-5}\\[2pt]
&\qquad+44\widehat{\bm W}^{\,n}+22\widehat{\bm W}^{\,n-1}.
\end{aligned}
\end{equation}
Let $M_n=\max\limits_{\makebox[0pt]{$\scriptstyle n-k-2\le j<n$}}\|\bm W^j\|$. Taking norms in~\eqref{eq:stability-adjacent-filters} and using~\eqref{eq:stability-filter-startup} gives
\begin{equation*}
\begin{alignedat}{2}
&k=1:\quad &&9\|\bm W^n\|\le 3M_n+10F,\\
&k=2:\quad &&22\|\bm W^n\|\le 11M_n+27F,\\
&k=3:\quad &&50\|\bm W^n\|\le 40M_n+66F.
\end{alignedat}
\end{equation*}
Hence
\begin{equation}\label{eq:stability-filter-contraction}
\|\bm W^n\|\le\rho_kM_n+\beta_kF,
\end{equation}
where
\begin{equation*}
\begin{aligned}
&(\rho_1,\rho_2,\rho_3)=\left(\frac13,\frac12,\frac45\right),\\
&(\beta_1,\beta_2,\beta_3)=\left(\frac{10}{9},\frac{27}{22},\frac{33}{25}\right).
\end{aligned}
\end{equation*}
\Needspace{10\baselineskip}
For each $k$, $0<\rho_k<1$ and $K_k=\beta_k/(1-\rho_k)$. Since $K_k\ge1$, Equations~\eqref{eq:stability-filter-startup}--\eqref{eq:stability-first-filtered-step} imply~\eqref{eq:stability-final-bound} for $0\le n\le k+1$. For $n\ge k+2$, assume that $\|\bm W^j\|\le K_kF$ for all $0\le j<n$. Then $M_n\le K_kF$, and~\eqref{eq:stability-filter-contraction}, together with $\rho_kK_k+\beta_k=K_k$, gives
\begin{equation*}
\|\bm W^n\|\le\rho_kM_n+\beta_kF\le\rho_kK_kF+\beta_kF=(\rho_kK_k+\beta_k)F=K_kF.
\end{equation*}
By induction,~\eqref{eq:stability-final-bound} holds for all $n\ge0$, and the energy identity~\eqref{eq:stability-energy-identity} yields~\eqref{eq:stability-final-energy-bound}.
\end{proof}

\endgroup

\Needspace{6\baselineskip}
\section{Adaptive time-stepping schemes}\label{sec:variable-step}
We extend the two constant-step schemes in Section~\ref{sec:time} to nonuniform time grids and present the corresponding rules for adaptive step-size control. Let $t^n<T$ be the current accepted time and $\mathrm{tol}>0$ the absolute tolerance. The trial step size $\Delta t_n$ is the smaller of the proposed step size and $T-t^n$, with endpoint $t^{n+1}=t^n+\Delta t_n$. For $1\le k\le4$ and $1\le j\le m\le5$, the required BDF and extrapolation coefficients are determined by the time nodes~\cite{DeCariaGuzelLaytonLi2021}:
\begin{equation*}
\alpha_k^{(n)}=\Delta t_n\sum_{j=1}^{k}\frac{1}{t^{n+1}-t^{n+1-j}},\qquad
b_{m,j}^{(n)}=\prod_{\substack{\ell=1\\\ell\ne j}}^{m}
 \frac{t^{n+1}-t^{n+1-\ell}}{t^{n+1-j}-t^{n+1-\ell}}.
\end{equation*}

\begin{mhdalgorithm}{BDF$k$--GSAV with adaptive time stepping}\label{alg:variable-step}
Given the accepted history $\{(\bfu^j,\bfB^j,p^j)\}_{j=n-k}^{n}$, $R^n$, and a trial step $\Delta t_n$, the update consists of the following six steps, with \mbox{$\phi^*=\displaystyle\sum_{j=1}^{k+1}b_{k+1,j}^{(n)}\phi^{n+1-j}$} for $\phi\in\{\bfu,\bfB,p\}$.

\mhdstep{1}{Find $\bar\bfu^{\,n+1}\in V_h^u$ as the solution of}
\begin{multline}\label{eq:variable-velocity-prediction}
\left(\frac{\alpha_k^{(n)}}{\Delta t_n}\bar\bfu^{\,n+1}
 -\sum_{j=1}^{k}\frac{b_{k,j}^{(n)}\bfu^{n+1-j}}{t^{n+1}-t^{n+1-j}},\bm v\right)
 +\mathrm{Re}^{-1}(\nabla\bar\bfu^{\,n+1},\nabla\bm v)\\
=(\bff^{n+1},\bm v)-((\bfu^*\cdot\nabla)\bfu^*,\bm v)
 -\mathrm{Sc}(\bfB^*\times\curl\bfB^*,\bm v).
\end{multline}
\mhdstep{2}{Find $\bar\bfB^{\,n+1}\in V_h^B$ as the solution of}
\begin{equation}\label{eq:variable-magnetic-prediction}
\begin{split}
&\left(\frac{\alpha_k^{(n)}}{\Delta t_n}\bar\bfB^{\,n+1}
 -\sum_{j=1}^{k}\frac{b_{k,j}^{(n)}\bfB^{n+1-j}}{t^{n+1}-t^{n+1-j}},\bm C\right)
 +\mathrm{Rm}^{-1}(\curl\bar\bfB^{\,n+1},\curl\bm C)\\[2pt]
&=(\bfg^{n+1},\bm C)+(\bfu^*\times\bfB^*,\curl\bm C).
\end{split}
\end{equation}
\mhdstep{3}{Find $(R^{n+1},\xi^{n+1})$ as the solution of}
\begin{gather}
\frac{R^{n+1}-R^n}{\Delta t_n}=-\xi^{n+1}\overline D^{n+1}+\overline P_f^{n+1},\label{eq:variable-scalar-update}\\[2pt]
\xi^{n+1}=\frac{R^{n+1}}{\overline E^{n+1}+c_0}.\label{eq:variable-energy-ratio}
\end{gather}
\mhdstep{4}{Compute the GSAV correction by}
\begin{align}
\bfu^{n+1}&=\eta_{\mathrm{sav},k}^{n+1}\bar\bfu^{\,n+1},\label{eq:variable-correction-fields}\\[2pt]
\bfB^{n+1}&=\eta_{\mathrm{sav},k}^{n+1}\bar\bfB^{\,n+1},\label{eq:variable-correction-fields-magnetic}
\end{align}
where $\eta_{\mathrm{sav},k}^{n+1}=1-(1-\xi^{n+1})^{k+1}$.
\mhdstep{5}{Find $p^{n+1}\in Q_h$ as the solution of}
\begin{equation}\label{eq:variable-pressure-projection}
\begin{split}
(\nabla p^{n+1},\nabla q)
 &=(\bff^{n+1}-(\bfu^{n+1}\cdot\nabla)\bfu^{n+1}
 -\mathrm{Sc}\,\bfB^{n+1}\times\curl\bfB^{n+1},\nabla q)\\[2pt]
&\quad-\mathrm{Re}^{-1}(\curl\curl\bfu^{n+1},\nabla q).
\end{split}
\end{equation}
\mhdstep{6}{Estimate errors and adjust the step size.}
For $1\le m\le4$, the weights are
\begin{equation*}
\omega_m^{(n)}=\left[(t^{n+1}-t^{n-m})
 \sum_{j=1}^{m+1}\frac{1}{t^{n+1}-t^{n+1-j}}\right]^{-1}.
\end{equation*}
Define the error indicators by~\cite{LiWuFeng2023,DeCariaGuzelLaytonLi2021}
\begin{equation*}
\begin{aligned}
\operatorname{Est}_{u}&=\bigl\|\omega_k^{(n)}\bigl[\bfu^{n+1}-\bfu^*\bigr]\bigr\|,\\
\operatorname{Est}_{B}&=\bigl\|\omega_k^{(n)}\bigl[\bfB^{n+1}-\bfB^*\bigr]\bigr\|,\\
\operatorname{Est}_{p}&=\bigl\|\omega_k^{(n)}\bigl[p^{n+1}-p^*\bigr]\bigr\|.
\end{aligned}
\end{equation*}
Set $\operatorname{Est}=\max\{\operatorname{Est}_u,\operatorname{Est}_B,\operatorname{Est}_p\}$.
\begin{itemize}
\item If $\operatorname{Est}<\mathrm{tol}$, accept the trial solution $(\bfu^{n+1},\bfB^{n+1},p^{n+1},R^{n+1})$ at $t^{n+1}$ and add it to the history. The proposed step size for the next trial is
\begin{equation*}
\Delta t_{n+1}=\frac{0.90\Delta t_n}{\max\left\{\tfrac12,\,(\operatorname{Est}/\mathrm{tol})^{1/(k+1)}\right\}}.
\end{equation*}
\item If $\operatorname{Est}\ge\mathrm{tol}$, reject the step and retain $t^n$, $R^n$, and the accepted history. Reduce the trial step size to
\begin{equation*}
\Delta t_n^{\mathrm{new}}=0.70\Delta t_n\max\left\{\tfrac12,\,\left(\frac{\mathrm{tol}}{\operatorname{Est}}\right)^{1/(k+1)}\right\}.
\end{equation*}
Use $\Delta t_n^{\mathrm{new}}$ to update the trial endpoint, recompute the coefficients and extrapolated fields, and repeat the trial from Step~\ref{alg:variable-step}.1.
\end{itemize}
\end{mhdalgorithm}

\begin{mhdalgorithm}{BDF$k$--GSAV--TF with adaptive time stepping}\label{alg:variable-filter}
Given the accepted history $\{(\bfu^j,\bfB^j,p^j)\}_{j=n-k-1}^{n}$, $R^n$, and a trial step $\Delta t_n$, the update consists of the following seven steps, with $\phi_m^*=\displaystyle\sum_{j=1}^{m}b_{m,j}^{(n)}\phi^{n+1-j}$ for $\phi\in\{\bfu,\bfB,p\}$.

\mhdstep{1}{Find $\bar\bfu^{\,n+1}\in V_h^u$ as the solution of}
\begin{multline}\label{eq:variable-filtered-velocity-prediction}
\left(\frac{\alpha_k^{(n)}}{\Delta t_n}\bar\bfu^{\,n+1}
 -\sum_{j=1}^{k}\frac{b_{k,j}^{(n)}\bfu^{n+1-j}}{t^{n+1}-t^{n+1-j}},\bm v\right)
 +\mathrm{Re}^{-1}(\nabla\bar\bfu^{\,n+1},\nabla\bm v)\\
=(\bff^{n+1},\bm v)-((\bfu_{k+1}^*\cdot\nabla)\bfu_{k+1}^*,\bm v)
 -\mathrm{Sc}(\bfB_{k+1}^*\times\curl\bfB_{k+1}^*,\bm v).
\end{multline}
\mhdstep{2}{Find $\bar\bfB^{\,n+1}\in V_h^B$ as the solution of}
\begin{equation}\label{eq:variable-filtered-magnetic-prediction}
\begin{split}
&\left(\frac{\alpha_k^{(n)}}{\Delta t_n}\bar\bfB^{\,n+1}
 -\sum_{j=1}^{k}\frac{b_{k,j}^{(n)}\bfB^{n+1-j}}{t^{n+1}-t^{n+1-j}},\bm C\right)
 +\mathrm{Rm}^{-1}(\curl\bar\bfB^{\,n+1},\curl\bm C)\\[2pt]
&=(\bfg^{n+1},\bm C)+(\bfu_{k+1}^*\times\bfB_{k+1}^*,\curl\bm C).
\end{split}
\end{equation}
\mhdstep{3}{Find $(R^{n+1},\xi^{n+1})$ as the solution of}
\begin{gather}
\frac{R^{n+1}-R^n}{\Delta t_n}=-\xi^{n+1}\overline D^{n+1}+\overline P_f^{n+1},\label{eq:variable-filtered-scalar-update}\\[2pt]
\xi^{n+1}=\frac{R^{n+1}}{\overline E^{n+1}+c_0}.\label{eq:variable-filtered-energy-ratio}
\end{gather}
\mhdstep{4}{Compute the GSAV correction by}
\begin{align}
\widehat\bfu^{\,n+1}&=\eta_{\mathrm{sav},k}^{\mathrm{TF},n+1}\bar\bfu^{\,n+1},\label{eq:variable-filtered-correction-fields}\\[2pt]
\widehat\bfB^{\,n+1}&=\eta_{\mathrm{sav},k}^{\mathrm{TF},n+1}\bar\bfB^{\,n+1},\label{eq:variable-filtered-correction-fields-magnetic}
\end{align}
where $\eta_{\mathrm{sav},k}^{\mathrm{TF},n+1}=1-(1-\xi^{n+1})^{k+2}$.
\mhdstep{5}{Apply TF with the weight $\omega_k^{(n)}$ defined in Step~\ref{alg:variable-step}.6 to obtain}
\begin{align}
\bfu^{n+1}&=\widehat\bfu^{\,n+1}
 -\omega_k^{(n)}\bigl[\widehat\bfu^{\,n+1}-\bfu_{k+1}^*\bigr],\label{eq:variable-field-filter}\\[2pt]
\bfB^{n+1}&=\widehat\bfB^{\,n+1}
 -\omega_k^{(n)}\bigl[\widehat\bfB^{\,n+1}-\bfB_{k+1}^*\bigr].\label{eq:variable-field-filter-magnetic}
\end{align}
\mhdstep{6}{Find $p^{n+1}\in Q_h$ as the solution of}
\begin{equation}\label{eq:variable-filtered-pressure-projection}
\begin{split}
(\nabla p^{n+1},\nabla q)
 &=(\bff^{n+1}-(\bfu^{n+1}\cdot\nabla)\bfu^{n+1}
 -\mathrm{Sc}\,\bfB^{n+1}\times\curl\bfB^{n+1},\nabla q)\\[2pt]
&\quad-\mathrm{Re}^{-1}(\curl\curl\bfu^{n+1},\nabla q).
\end{split}
\end{equation}
\mhdstep{7}{Estimate errors and adjust the step size.}
The error indicators are
\begin{equation*}
\begin{aligned}
\operatorname{Est}_{u}&=\bigl\|\omega_{k+1}^{(n)}\bigl[\bfu^{n+1}-\bfu_{k+2}^*\bigr]\bigr\|,\\
\operatorname{Est}_{B}&=\bigl\|\omega_{k+1}^{(n)}\bigl[\bfB^{n+1}-\bfB_{k+2}^*\bigr]\bigr\|,\\
\operatorname{Est}_{p}&=\bigl\|\omega_{k+1}^{(n)}\bigl[p^{n+1}-p_{k+2}^*\bigr]\bigr\|.
\end{aligned}
\end{equation*}
Set $\operatorname{Est}=\max\{\operatorname{Est}_u,\operatorname{Est}_B,\operatorname{Est}_p\}$.
\begin{itemize}
\item If $\operatorname{Est}<\mathrm{tol}$, accept the trial solution $(\bfu^{n+1},\bfB^{n+1},p^{n+1},R^{n+1})$ at $t^{n+1}$ and add it to the history. The proposed step size for the next trial is
\begin{equation*}
\Delta t_{n+1}=\frac{0.90\Delta t_n}{\max\left\{0.90/2,\,(\operatorname{Est}/\mathrm{tol})^{1/(k+2)}\right\}}.
\end{equation*}
\item If $\operatorname{Est}\ge\mathrm{tol}$, reject the step and retain $t^n$, $R^n$, and the accepted history. Reduce the trial step size to
\begin{equation*}
\Delta t_n^{\mathrm{new}}=0.70\Delta t_n\max\left\{\tfrac12,\,\left(\frac{\mathrm{tol}}{\operatorname{Est}}\right)^{1/(k+2)}\right\}.
\end{equation*}
Use $\Delta t_n^{\mathrm{new}}$ to update the trial endpoint, recompute the coefficients and extrapolated fields, and repeat the trial from Step~\ref{alg:variable-filter}.1.
\end{itemize}
\end{mhdalgorithm}

\Needspace{4\baselineskip}
\section{Numerical experiments}\label{sec:numerics}

\subsection{Accuracy test}\label{sec:numerics-exact}
We examine the temporal convergence of the proposed schemes on $\Omega=(-1,1)^d$, $d=2,3$, using constant and adaptive time stepping. The initial and boundary data and the source terms are determined by the analytical solutions below.

\begingroup
\newlength{\mhdaccuracyrhswidth}
\newlength{\mhdaccuracycheckwidth}
\settowidth{\mhdaccuracyrhswidth}{$\displaystyle\bigl(\sin(2\pi y)\sin^2(\pi x),-\sin(2\pi x)\sin^2(\pi y)\bigr)^{\mathrm T}q_2(t),$}
\settowidth{\mhdaccuracycheckwidth}{$\displaystyle\bigl(\partial_yF+\partial_zF,2\partial_zF-\partial_xF,-\partial_xF-2\partial_yF\bigr)^{\mathrm T},$}
\ifdim\mhdaccuracyrhswidth<\mhdaccuracycheckwidth
\setlength{\mhdaccuracyrhswidth}{\mhdaccuracycheckwidth}
\fi
For $d=2$, the analytical solution is given by
\begin{equation}\label{eq:numerics-profiles-2d}
\left\{\begin{aligned}
\bfu&=\makebox[\mhdaccuracyrhswidth][l]{\(\displaystyle\bigl(\sin(2\pi y)\sin^2(\pi x),-\sin(2\pi x)\sin^2(\pi y)\bigr)^{\mathrm T}q_2(t),\)}\\
\bfB&=c_B\bigl(\sin(\pi x)\cos(\pi y),-\sin(\pi y)\cos(\pi x)\bigr)^{\mathrm T}q_2(t),\\
p&=c_pe^{x+y}q_2(t).
\end{aligned}\right.
\end{equation}
where $c_B=c_p=1$ and $q_2(t)=\sin t$.

\Needspace{8\baselineskip}
For $d=3$, the analytical solution is given by
\begin{equation}\label{eq:numerics-profiles-3d}
\left\{\begin{aligned}
\bfu&=\makebox[\mhdaccuracyrhswidth][l]{\(\displaystyle\bigl(\partial_y\partial_z A,\tfrac35\partial_x\partial_z A,-\tfrac85\partial_x\partial_y A\bigr)^{\mathrm T},\)}\\
\bfB&=\bigl(\partial_yF+\partial_zF,2\partial_zF-\partial_xF,-\partial_xF-2\partial_yF\bigr)^{\mathrm T},\\
p&=10^{-2}(xy+yz+xz)q_3(t),
\end{aligned}\right.
\end{equation}
where $A=10^{-2}h(x)h(y)h(z)q_3(t)$, $F=10^{-2}r(x)r(y)r(z)\tau_3(t)$, $h(s)=\tfrac{15}{8}(1-s^2)^2$, $r(s)=(1-s^2)^3$, $q_3(t)=\cos t$, and $\tau_3(t)=\cos(2t)$.
\endgroup
In both dimensions, the parameters are $\mathrm{Re}=100$, $\mathrm{Rm}=\mathrm{Sc}=c_0=1$, and $T=1$. The polynomial degrees for the fields and pressure are $M=N=30$, $N_p=28$ in two dimensions and $(N_x,N_y,N_z)=(28,30,32)$ in three dimensions, with each pressure degree reduced by two.

\begingroup
\setlength{\floatsep}{5pt plus 2pt minus 1pt}
\setlength{\intextsep}{3pt plus 1pt minus 1pt}

\begin{figure}[!htbp]
\centering
\setlength{\abovecaptionskip}{5pt}
\setlength{\belowcaptionskip}{1pt}
\begin{tabular}{@{}c@{\hspace{.010\linewidth}}c@{}}
\exactplot{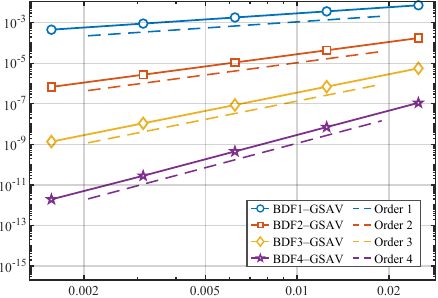}{Time step}{-13 -17.472546 210 147.327449} &
\exactplot{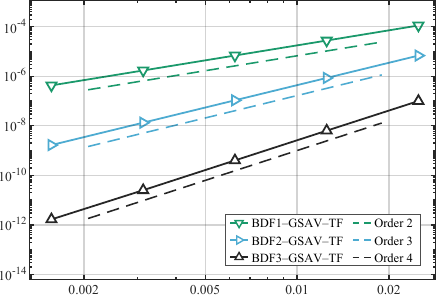}{Time step}{-13 -17.125127 210 147.674868}\\[0pt]
\exactpanelcaption{(a) BDF$k$--GSAV} & \exactpanelcaption{(b) BDF$k$--GSAV--TF}
\end{tabular}
\caption{Final-time $L^2$ velocity errors in the two-dimensional accuracy test with constant time stepping}\label{fig:exact2d-convergence}
\end{figure}

\begin{figure}[!htbp]
\centering
\setlength{\abovecaptionskip}{5pt}
\setlength{\belowcaptionskip}{1pt}
\begin{tabular}{@{}c@{\hspace{.010\linewidth}}c@{}}
\exactplot{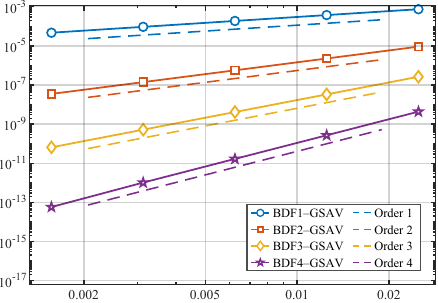}{Time step}{-13 -17.574995 210 147.225000} &
\exactplot{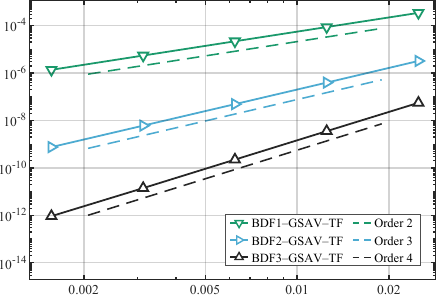}{Time step}{-13 -17.125127 210 147.674868}\\[0pt]
\exactpanelcaption{(a) BDF$k$--GSAV} & \exactpanelcaption{(b) BDF$k$--GSAV--TF}
\end{tabular}
\caption{Final-time $L^2$ magnetic-field errors in the two-dimensional accuracy test with constant time stepping}\label{fig:exact2d-convergence-magnetic}
\end{figure}

\begin{figure}[!htbp]
\centering
\setlength{\abovecaptionskip}{5pt}
\setlength{\belowcaptionskip}{1pt}
\begin{tabular}{@{}c@{\hspace{.010\linewidth}}c@{}}
\exactplot{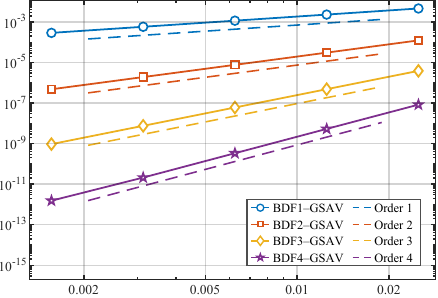}{Time step}{-13 -17.125127 210 147.674868} &
\exactplot{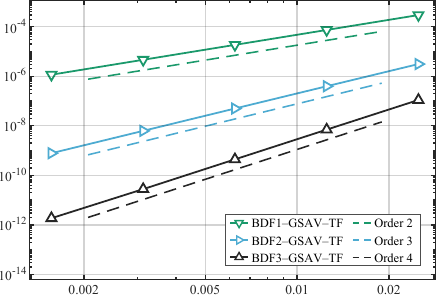}{Time step}{-13 -17.125127 210 147.674868}\\[0pt]
\exactpanelcaption{(a) BDF$k$--GSAV} & \exactpanelcaption{(b) BDF$k$--GSAV--TF}
\end{tabular}
\caption{Final-time $L^2$ pressure errors in the two-dimensional accuracy test with constant time stepping}\label{fig:exact2d-convergence-pressure}
\end{figure}

\begin{figure}[!htbp]
\centering
\setlength{\abovecaptionskip}{5pt}
\setlength{\belowcaptionskip}{1pt}
\begin{tabular}{@{}c@{\hspace{.010\linewidth}}c@{}}
\exactplot{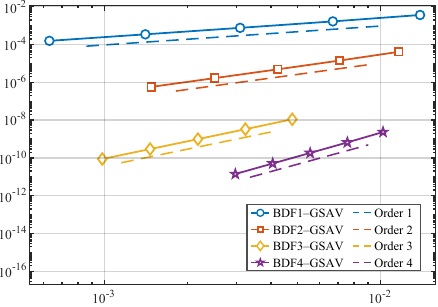}{Average time step}{-13 -15.574995 210 149.225000} &
\exactplot{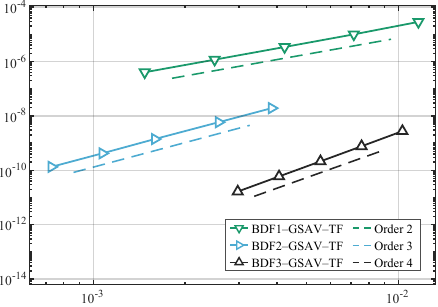}{Average time step}{-13 -15.574995 210 149.225000}\\[0pt]
\exactpanelcaption{(a) BDF$k$--GSAV} & \exactpanelcaption{(b) BDF$k$--GSAV--TF}
\end{tabular}
\caption{Final-time $L^2$ velocity errors in the two-dimensional accuracy test with adaptive time stepping}\label{fig:exact2d-convergence-variable}
\end{figure}

\begin{figure}[!htbp]
\centering
\setlength{\abovecaptionskip}{5pt}
\setlength{\belowcaptionskip}{1pt}
\begin{tabular}{@{}c@{\hspace{.010\linewidth}}c@{}}
\exactplot{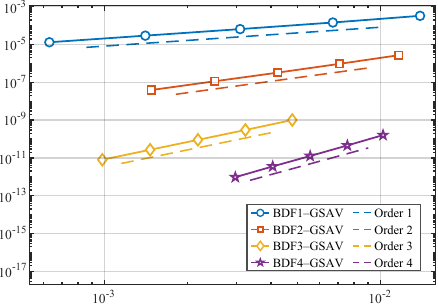}{Average time step}{-13 -15.574995 210 149.225000} &
\exactplot{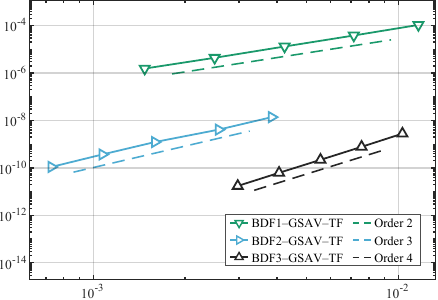}{Average time step}{-13 -16.125127 210 148.674868}\\[0pt]
\exactpanelcaption{(a) BDF$k$--GSAV} & \exactpanelcaption{(b) BDF$k$--GSAV--TF}
\end{tabular}
\caption{Final-time $L^2$ magnetic-field errors in the two-dimensional accuracy test with adaptive time stepping}\label{fig:exact2d-convergence-variable-magnetic}
\end{figure}

\begin{figure}[!htbp]
\centering
\setlength{\abovecaptionskip}{5pt}
\setlength{\belowcaptionskip}{1pt}
\begin{tabular}{@{}c@{\hspace{.010\linewidth}}c@{}}
\exactplot{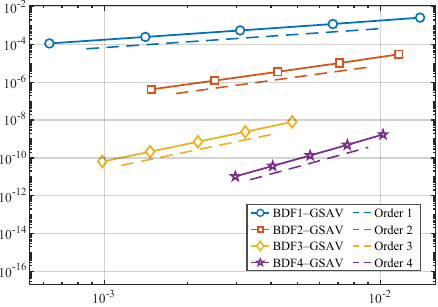}{Average time step}{-13 -15.574995 210 149.225000} &
\exactplot{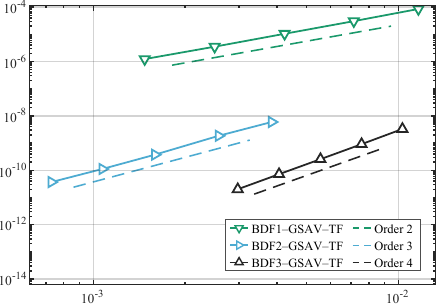}{Average time step}{-13 -15.574995 210 149.225000}\\[0pt]
\exactpanelcaption{(a) BDF$k$--GSAV} & \exactpanelcaption{(b) BDF$k$--GSAV--TF}
\end{tabular}
\caption{Final-time $L^2$ pressure errors in the two-dimensional accuracy test with adaptive time stepping}\label{fig:exact2d-convergence-variable-pressure}
\end{figure}

\begin{figure}[!htbp]
\centering
\setlength{\abovecaptionskip}{5pt}
\setlength{\belowcaptionskip}{1pt}
\begin{tabular}{@{}c@{\hspace{.010\linewidth}}c@{}}
\exactplot{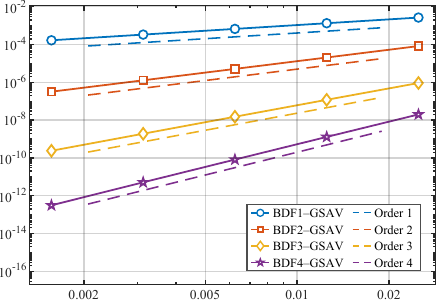}{Time step}{-13 -17.574995 210 147.225000} &
\exactplot{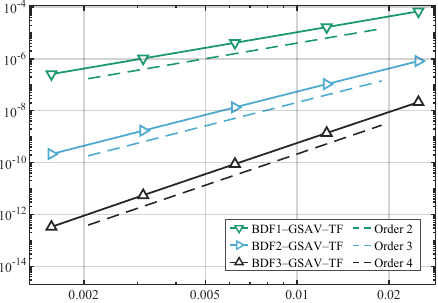}{Time step}{-13 -17.574995 210 147.225000}\\[0pt]
\exactpanelcaption{(a) BDF$k$--GSAV} & \exactpanelcaption{(b) BDF$k$--GSAV--TF}
\end{tabular}
\caption{Final-time $L^2$ velocity errors in the three-dimensional accuracy test with constant time stepping}\label{fig:exact3d-convergence}
\end{figure}

\begin{figure}[!htbp]
\centering
\setlength{\abovecaptionskip}{5pt}
\setlength{\belowcaptionskip}{1pt}
\begin{tabular}{@{}c@{\hspace{.010\linewidth}}c@{}}
\exactplot{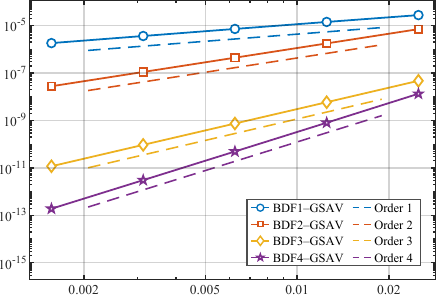}{Time step}{-13 -17.125127 210 147.674868} &
\exactplot{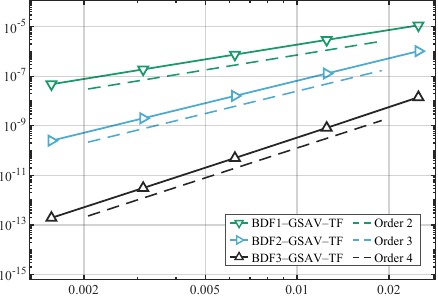}{Time step}{-13 -17.125127 210 147.674868}\\[0pt]
\exactpanelcaption{(a) BDF$k$--GSAV} & \exactpanelcaption{(b) BDF$k$--GSAV--TF}
\end{tabular}
\caption{Final-time $L^2$ magnetic-field errors in the three-dimensional accuracy test with constant time stepping}\label{fig:exact3d-convergence-magnetic}
\end{figure}

\begin{figure}[!htbp]
\centering
\setlength{\abovecaptionskip}{5pt}
\setlength{\belowcaptionskip}{1pt}
\begin{tabular}{@{}c@{\hspace{.010\linewidth}}c@{}}
\exactplot{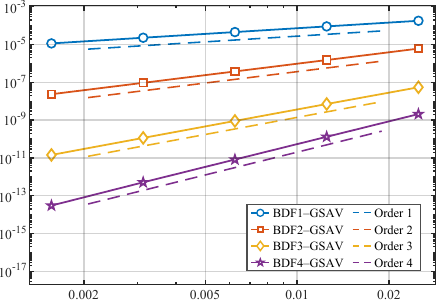}{Time step}{-13 -17.574995 210 147.225000} &
\exactplot{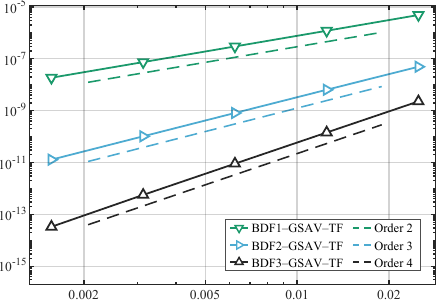}{Time step}{-13 -17.512495 210 147.287500}\\[0pt]
\exactpanelcaption{(a) BDF$k$--GSAV} & \exactpanelcaption{(b) BDF$k$--GSAV--TF}
\end{tabular}
\caption{Final-time $L^2$ pressure errors in the three-dimensional accuracy test with constant time stepping}\label{fig:exact3d-convergence-pressure}
\end{figure}

\begin{figure}[!htbp]
\centering
\setlength{\abovecaptionskip}{5pt}
\setlength{\belowcaptionskip}{1pt}
\begin{tabular}{@{}c@{\hspace{.010\linewidth}}c@{}}
\exactplot{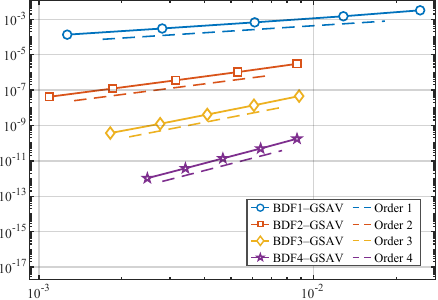}{Average time step}{-13 -16.125127 210 148.674868} &
\exactplot{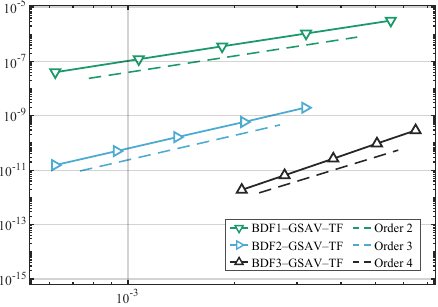}{Average time step}{-13 -15.512495 210 149.287500}\\[0pt]
\exactpanelcaption{(a) BDF$k$--GSAV} & \exactpanelcaption{(b) BDF$k$--GSAV--TF}
\end{tabular}
\caption{Final-time $L^2$ velocity errors in the three-dimensional accuracy test with adaptive time stepping}\label{fig:exact3d-convergence-variable}
\end{figure}

\begin{figure}[!htbp]
\centering
\setlength{\abovecaptionskip}{5pt}
\setlength{\belowcaptionskip}{1pt}
\begin{tabular}{@{}c@{\hspace{.010\linewidth}}c@{}}
\exactplot{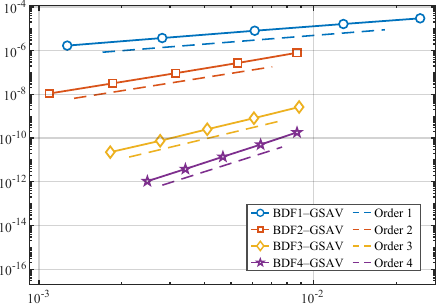}{Average time step}{-13 -15.574995 210 149.225000} &
\exactplot{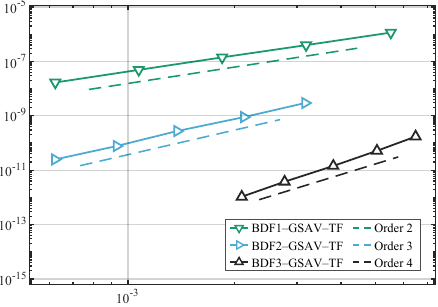}{Average time step}{-13 -15.512495 210 149.287500}\\[0pt]
\exactpanelcaption{(a) BDF$k$--GSAV} & \exactpanelcaption{(b) BDF$k$--GSAV--TF}
\end{tabular}
\caption{Final-time $L^2$ magnetic-field errors in the three-dimensional accuracy test with adaptive time stepping}\label{fig:exact3d-convergence-variable-magnetic}
\end{figure}

\begin{figure}[!htbp]
\centering
\setlength{\abovecaptionskip}{5pt}
\setlength{\belowcaptionskip}{1pt}
\begin{tabular}{@{}c@{\hspace{.010\linewidth}}c@{}}
\exactplot{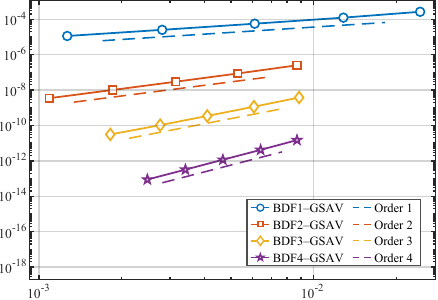}{Average time step}{-13 -16.125127 210 148.674868} &
\exactplot{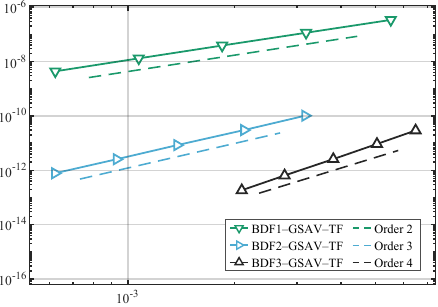}{Average time step}{-13 -15.574995 210 149.225000}\\[0pt]
\exactpanelcaption{(a) BDF$k$--GSAV} & \exactpanelcaption{(b) BDF$k$--GSAV--TF}
\end{tabular}
\caption{Final-time $L^2$ pressure errors in the three-dimensional accuracy test with adaptive time stepping}\label{fig:exact3d-convergence-variable-pressure}
\end{figure}

\endgroup
Figures~\ref{fig:exact2d-convergence}--\ref{fig:exact3d-convergence-variable-pressure} show the expected convergence orders for velocity, magnetic field, and pressure in two and three dimensions. At comparable time steps in the constant-step tests and comparable average time steps in the adaptive tests, BDF3--GSAV--TF yields smaller errors than BDF3--GSAV and exhibits fourth-order temporal convergence, with accuracy close to that of BDF4--GSAV. The filter combines the corrected and stored fields linearly, so both BDF3-based schemes require the same number of prediction solves per step~\cite{GuzelLayton2018,DeCariaGuzelLaytonLi2021}. We use BDF3--GSAV--TF in most subsequent benchmarks because of its accuracy and low filtering cost.

\FloatBarrier
\Needspace{8\baselineskip}

\subsection{Constant- and adaptive-step comparison}\label{sec:numerics-comparison}

Following the test strategy in~\cite{Jiang2025}, we prescribe analytical solutions with rapid temporal transitions on $\Omega=(-1,1)^d$ for $d=2,3$. For the third-order BDF3--GSAV scheme and its filtered counterpart BDF3--GSAV--TF, we compare the accuracy and computational efficiency of constant-step and adaptive time stepping.

\Needspace{5\baselineskip}
For $d=2$, we use the analytical solution in~\eqref{eq:numerics-profiles-2d} with $c_B=0.8660254038$, $c_p=0.33770$, and
\begin{equation*}
q_2(t)=0.06+0.12\left[1+\tanh\!\left(\frac{t-1.53}{0.0045}\right)\right]+0.12\left[1+\tanh\!\left(\frac{t-3.73}{0.0045}\right)\right].
\end{equation*}

For $d=3$, we use the analytical solution in~\eqref{eq:numerics-profiles-3d} with $\tau_3(t)=q_3(t)$ and
\begin{equation*}
\begin{aligned}
q_3(t)&=1.58-0.36[1+\tanh(260(t-0.55))]-0.345[1+\tanh(260(t-1.25))]\\
&\quad+0.345[1+\tanh(260(t-3.25))]+0.36[1+\tanh(260(t-3.95))].
\end{aligned}
\end{equation*}

In both dimensions, the parameters are $\mathrm{Re}=100$, $\mathrm{Rm}=\mathrm{Sc}=c_0=1$, and $T=5$. The polynomial degrees for the fields and pressure are $M=N=30$, $N_p=28$ in two dimensions and $(N_x,N_y,N_z)=(28,30,32)$ in three dimensions, with each pressure degree reduced by two.

\begin{figure}[!htbp]
\centering
\setlength{\abovecaptionskip}{4pt}
\setlength{\belowcaptionskip}{0pt}
\begin{tabular}{@{}c@{\hspace{.0015\linewidth}}c@{\hspace{.0015\linewidth}}c@{}}
\rapidpanel{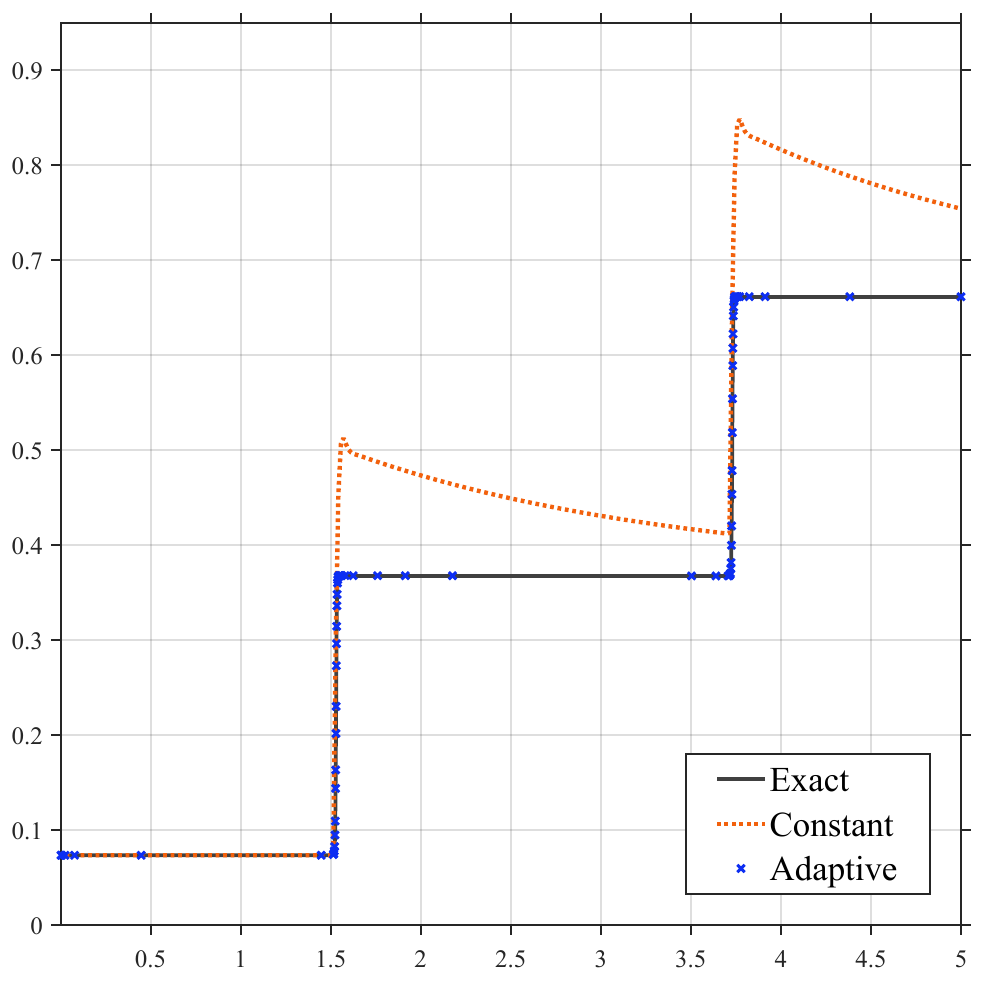}{\|\bfu\|} &
\rapidpanel{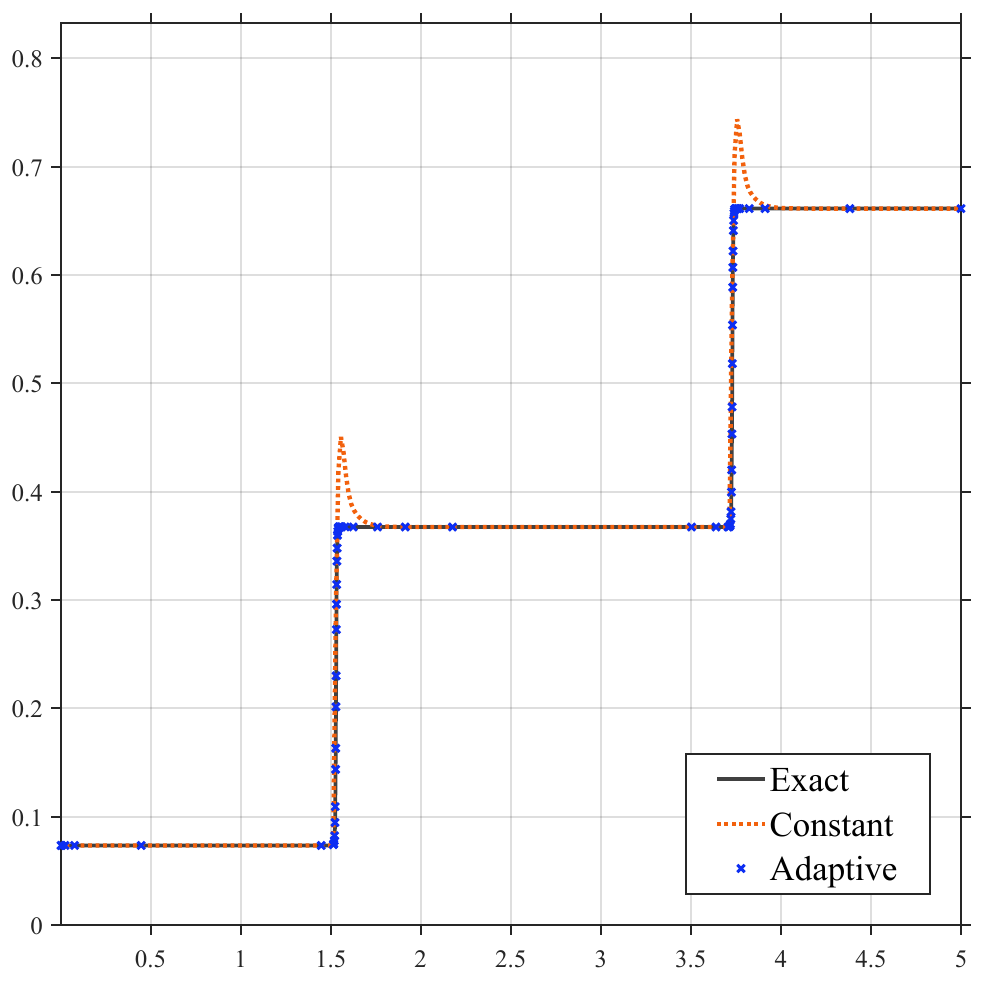}{\|\bfB\|} &
\rapidpanel{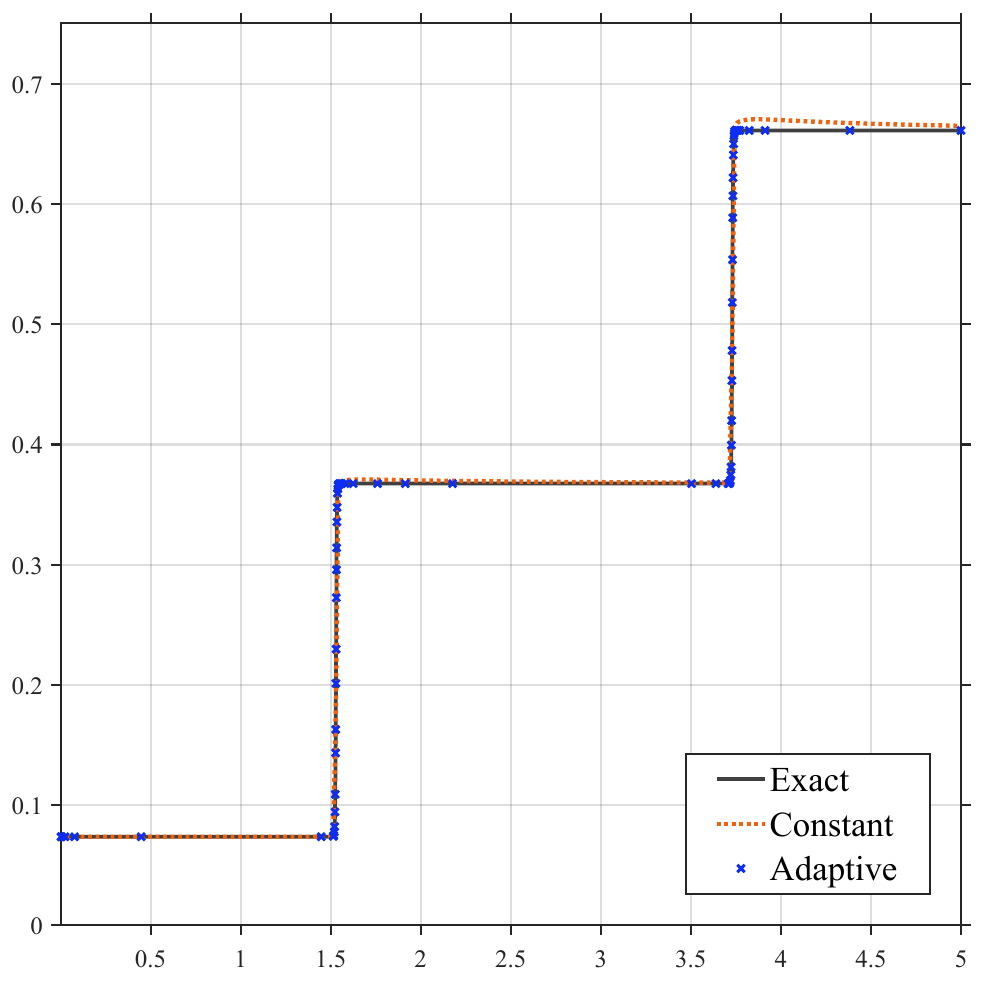}{\|p\|}\\[1pt]
\comparisonpanelcaption{(a) Velocity} &
\comparisonpanelcaption{(b) Magnetic field} &
\comparisonpanelcaption{(c) Pressure}
\end{tabular}
\caption{Two-dimensional rapid transitions: constant- and adaptive-step BDF3--GSAV}\label{fig:exact2d-comparison}
\end{figure}

\begin{figure}[!htbp]
\centering
\setlength{\abovecaptionskip}{4pt}
\setlength{\belowcaptionskip}{0pt}
\begin{tabular}{@{}c@{\hspace{.0015\linewidth}}c@{\hspace{.0015\linewidth}}c@{}}
\rapidpanel{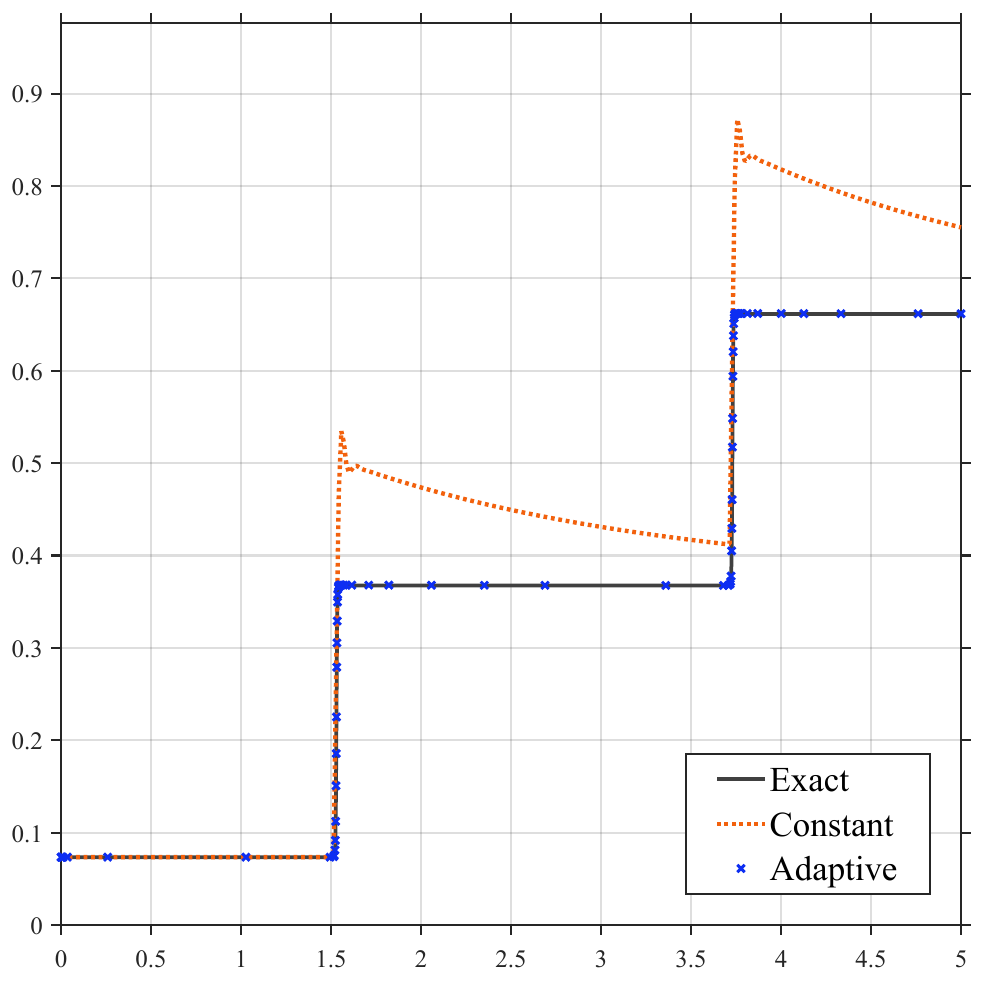}{\|\bfu\|} &
\rapidpanel{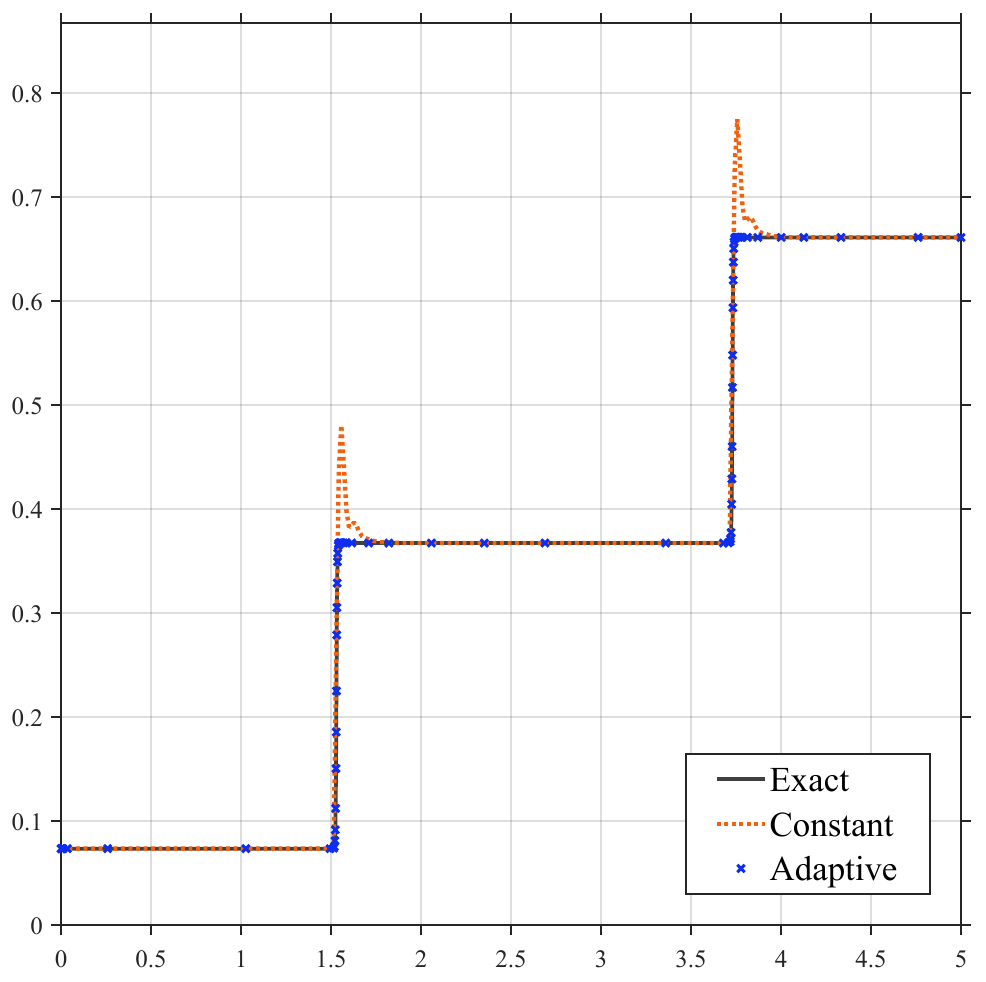}{\|\bfB\|} &
\rapidpanel{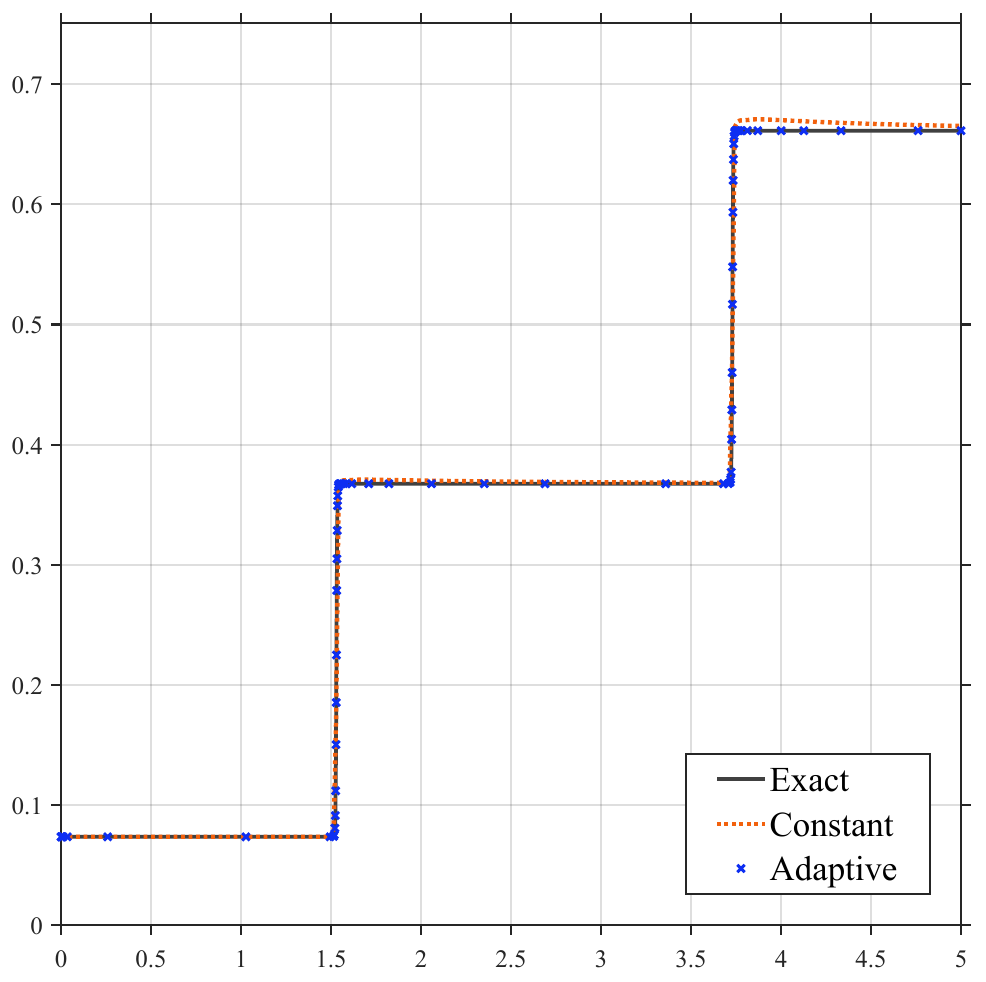}{\|p\|}\\[1pt]
\comparisonpanelcaption{(a) Velocity} &
\comparisonpanelcaption{(b) Magnetic field} &
\comparisonpanelcaption{(c) Pressure}
\end{tabular}
\caption{Two-dimensional rapid transitions: constant- and adaptive-step BDF3--GSAV--TF}\label{fig:exact2d-comparison-tf}
\end{figure}

\begin{figure}[!htbp]
\centering
\setlength{\abovecaptionskip}{4pt}
\setlength{\belowcaptionskip}{0pt}
\begin{tabular}{@{}c@{\hspace{.0015\linewidth}}c@{\hspace{.0015\linewidth}}c@{}}
\rapidpanel{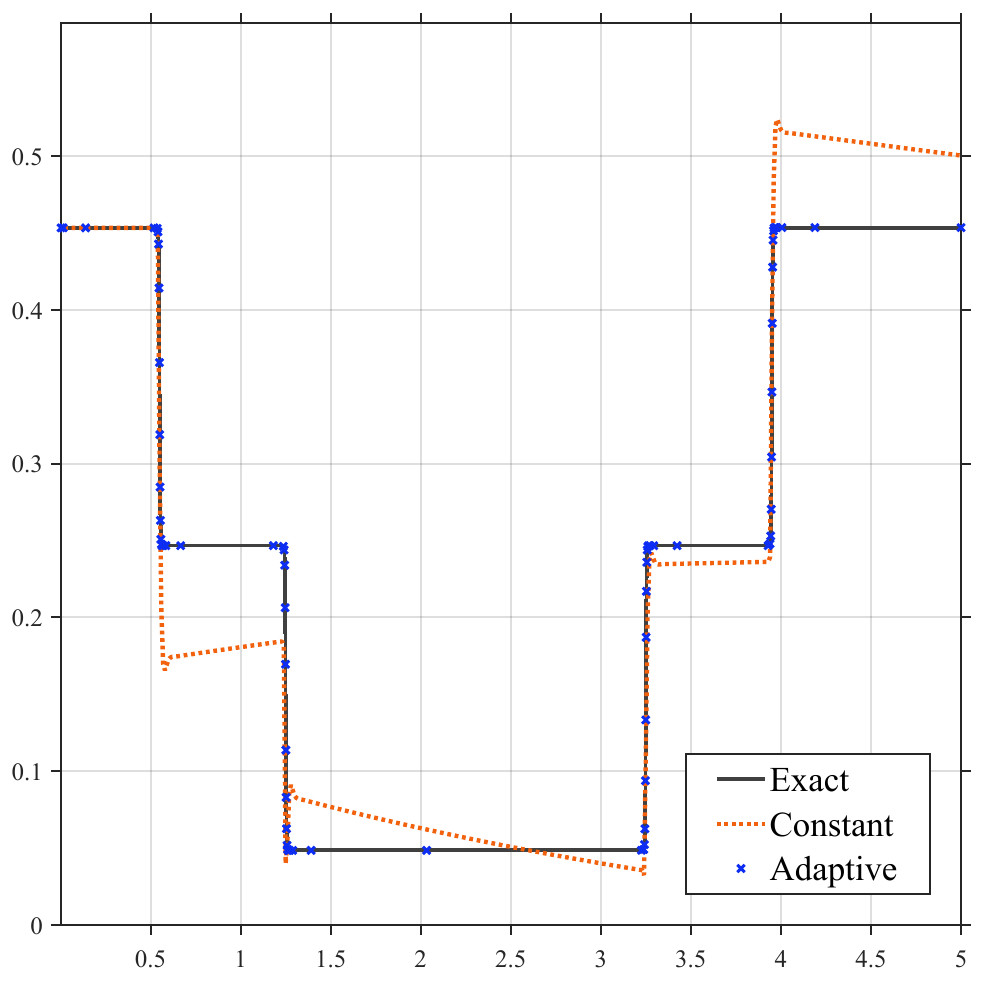}{\|\bfu\|} &
\rapidpanel{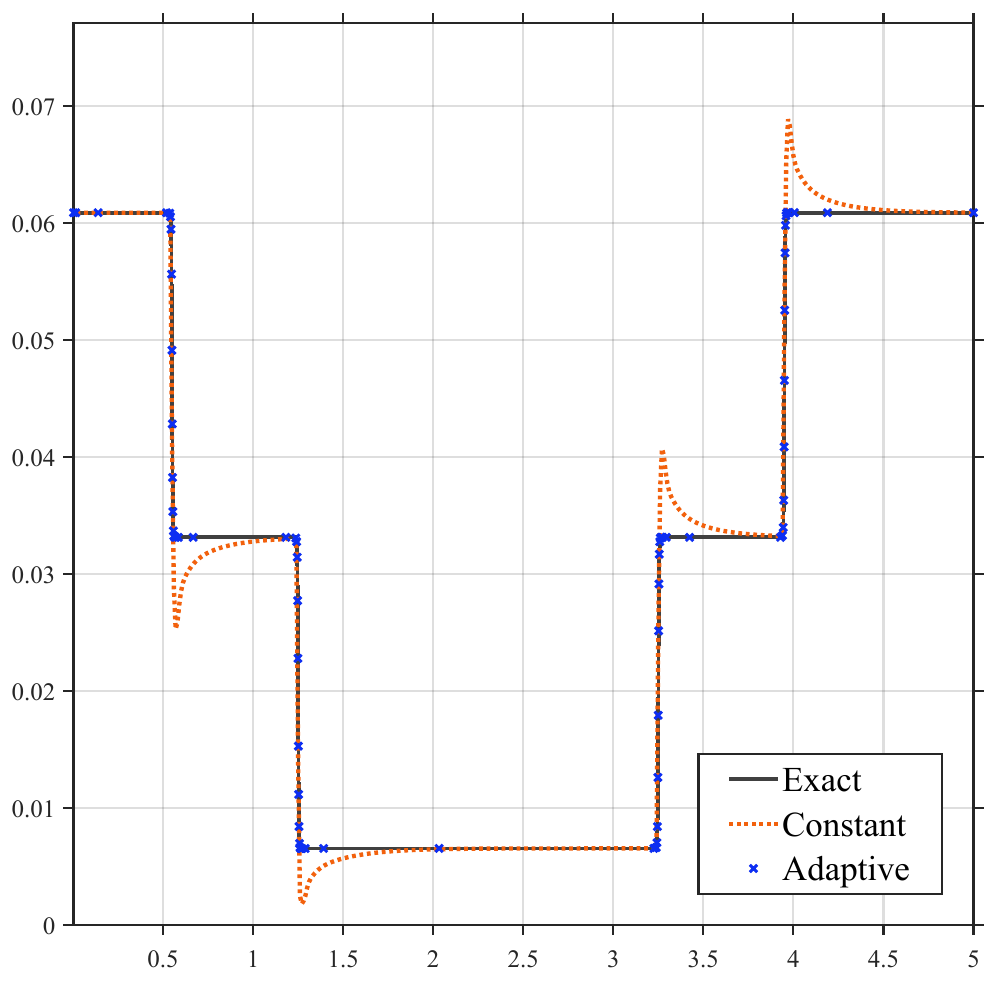}{\|\bfB\|} &
\rapidpanel{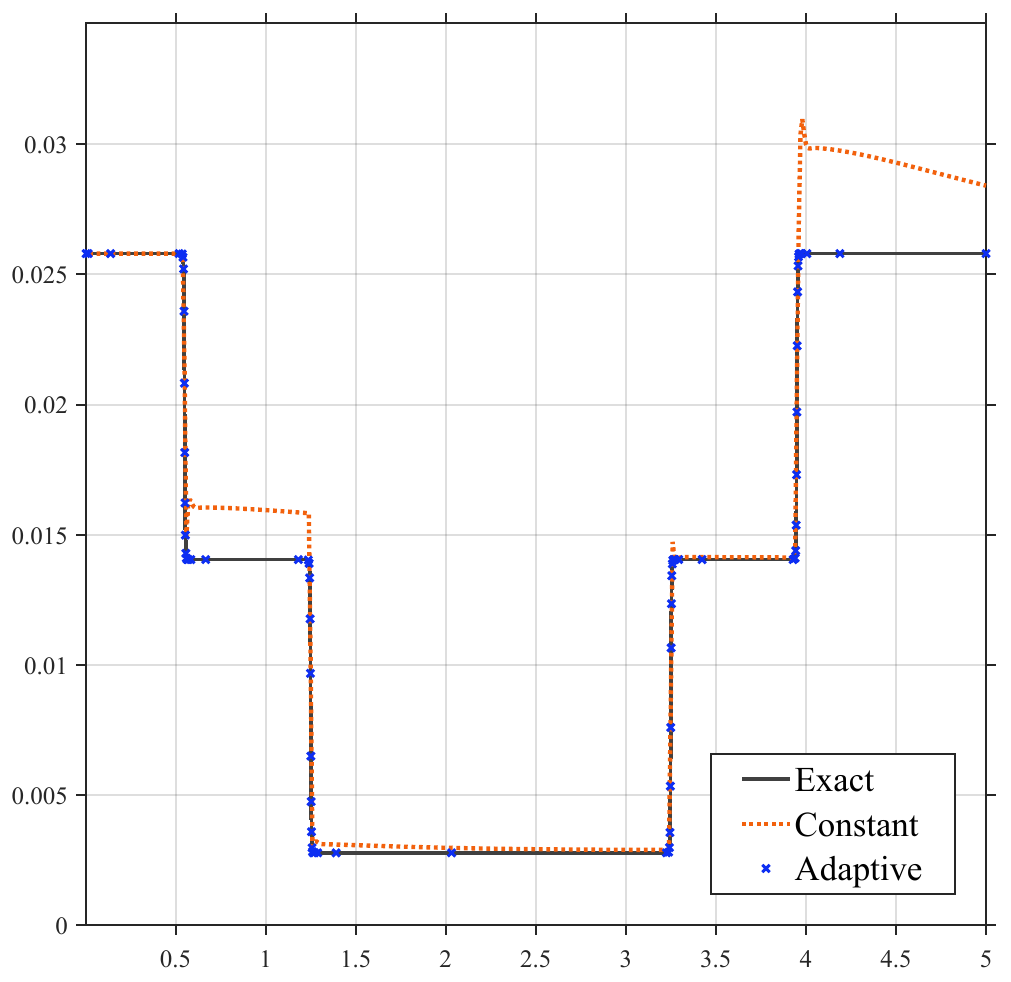}{\|p\|}\\[1pt]
\comparisonpanelcaption{(a) Velocity} &
\comparisonpanelcaption{(b) Magnetic field} &
\comparisonpanelcaption{(c) Pressure}
\end{tabular}
\caption{Three-dimensional rapid transitions: constant- and adaptive-step BDF3--GSAV}\label{fig:exact3d-comparison}
\end{figure}

\begin{figure}[!htbp]
\centering
\setlength{\abovecaptionskip}{4pt}
\setlength{\belowcaptionskip}{0pt}
\begin{tabular}{@{}c@{\hspace{.0015\linewidth}}c@{\hspace{.0015\linewidth}}c@{}}
\rapidpanel{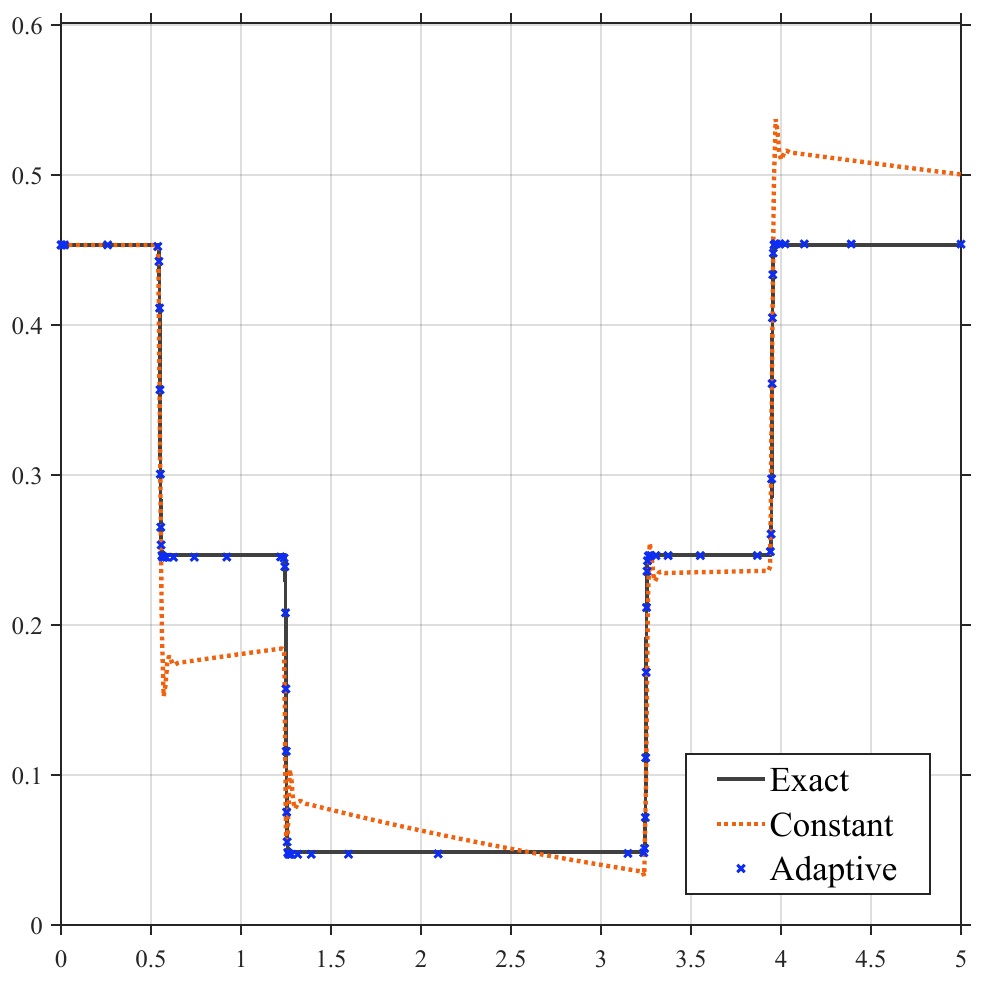}{\|\bfu\|} &
\rapidpanel{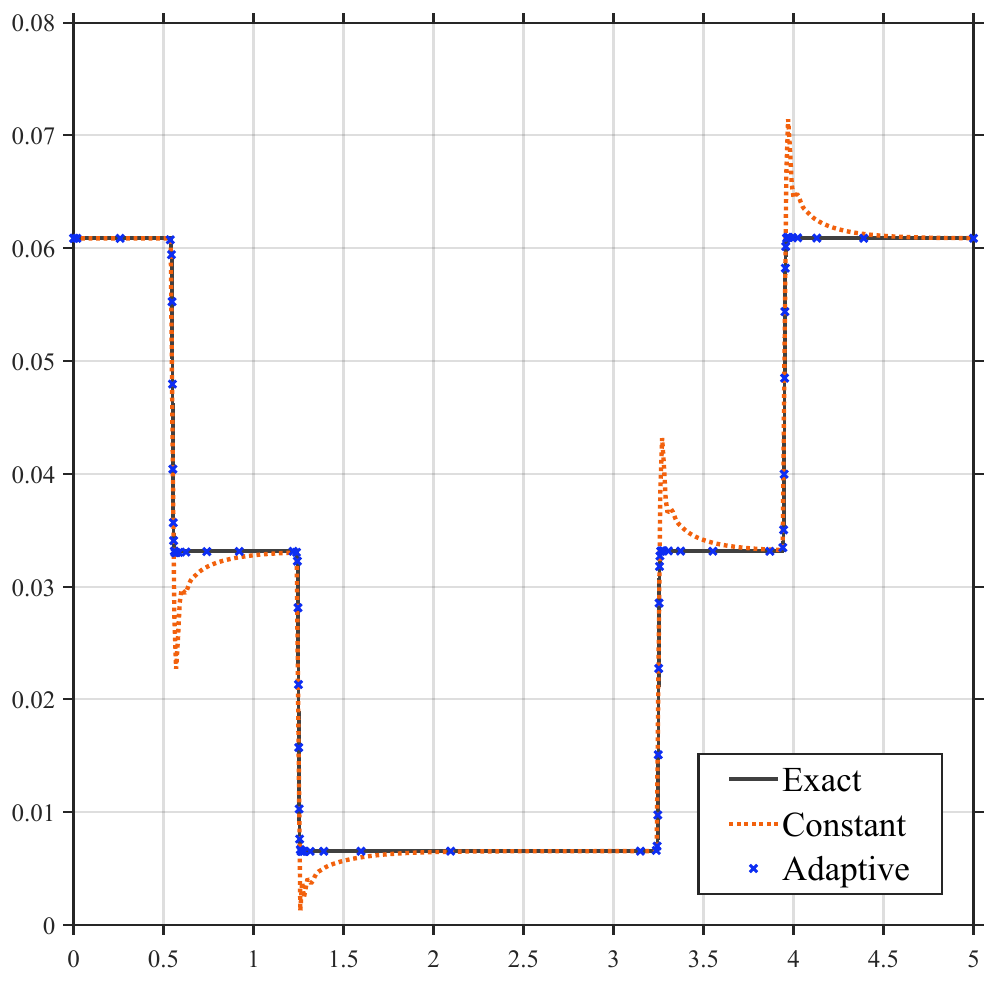}{\|\bfB\|} &
\rapidpanel{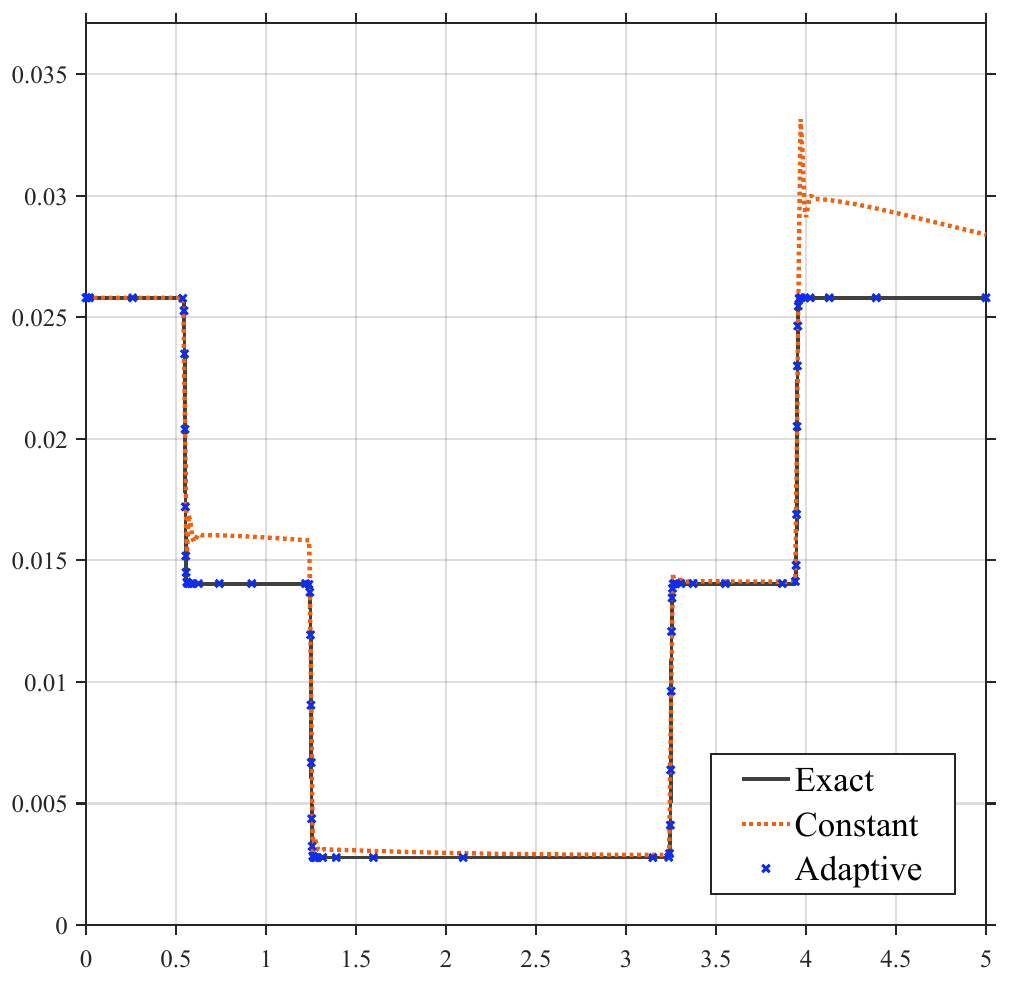}{\|p\|}\\[1pt]
\comparisonpanelcaption{(a) Velocity} &
\comparisonpanelcaption{(b) Magnetic field} &
\comparisonpanelcaption{(c) Pressure}
\end{tabular}
\caption{Three-dimensional rapid transitions: constant- and adaptive-step BDF3--GSAV--TF}\label{fig:exact3d-comparison-tf}
\end{figure}

In the two-dimensional test, the adaptive-step computations use $\mathrm{tol}=8\times10^{-6}$ and require $193$ trials for BDF3--GSAV and $184$ for BDF3--GSAV--TF, whereas the constant-step computations for both schemes use $\Delta t=1/70$ and require $350$ steps each. In the three-dimensional test, the adaptive-step computations use $\mathrm{tol}=10^{-5}$ and require $325$ trials for BDF3--GSAV and $299$ for BDF3--GSAV--TF, whereas the constant-step computations for both schemes use $\Delta t=1/100$ and require $500$ steps each. As shown in Figures~\ref{fig:exact2d-comparison}--\ref{fig:exact3d-comparison-tf}, the constant-step results of both schemes do not adequately resolve the rapid transitions in either dimension, whereas their respective adaptive-step results capture these changes more accurately.

\FloatBarrier

\FloatBarrier
\Needspace{18\baselineskip}

\begin{samepage}
\subsection{Kelvin--Helmholtz (KH) instability}\label{sec:numerics-physical}

\subsubsection{Two-dimensional case}\label{sec:physical-kh-2d}

We consider a perturbed shear flow on $\Omega=(0,2)\times(0,1)$~\cite{ZhangYangHe2023}. Periodic boundary conditions are imposed in $x$. On $y=0,1$, the velocity satisfies $u_2=0$, with natural boundary conditions for its tangential component, and the magnetic conditions are $B_1=\tanh(y/\delta_B)$, $\partial_yB_2=0$. The initial velocity and magnetic field are
\begin{equation}\label{eq:physical-kh-2d-initial}
\left\{
\begin{aligned}
\bfu_0&=\bigl(1.5\operatorname{sgn}(y-1/2)+aF'(y)S(x),-aF(y)S'(x)\bigr)^{\mathrm T},\\[2pt]
\bfB_0&=\bigl(\tanh(y/\delta_B),0\bigr)^{\mathrm T},
\end{aligned}
\right.
\end{equation}
where $F(y)=y^2(1-y)^2\exp[-((y-1/2)/\sigma)^2]$ and $S(x)=\sin(\kappa x+3\pi/2)/\kappa+\lambda\sin(\pi x+\pi/2)/\pi$, with $\sigma=0.08$, $\kappa=2\pi$, $\lambda=0.85$, and $\delta_B=1/(4\pi)$.
The two terms in $S$ represent the primary and pairing modes. The amplitude $a$ is chosen to give a maximum vertical perturbation $V_{\mathrm{pert}}=1.7\times10^{-5}$. The source terms vanish, $\bff=\bfg=\bm0$, and the physical parameters are $\mathrm{Re}=\mathrm{Rm}=1000$ and $\mathrm{Sc}=0.1$. The computation uses constant-step BDF3--GSAV--TF with $M=100$, $\Delta t=8\times10^{-5}$, $T=2.7$, and $c_0=1$.
\end{samepage}

\begin{figure}[!htbp]
\centering
\setlength{\abovecaptionskip}{4pt}
\setlength{\belowcaptionskip}{0pt}
\noindent\makebox[\linewidth][c]{%
\begin{minipage}{\linewidth}
\centering
\begin{tabular}{@{}c@{\hspace{.012\linewidth}}c@{}}
\makebox[.494\linewidth][c]{\includegraphics[width=.494\linewidth]{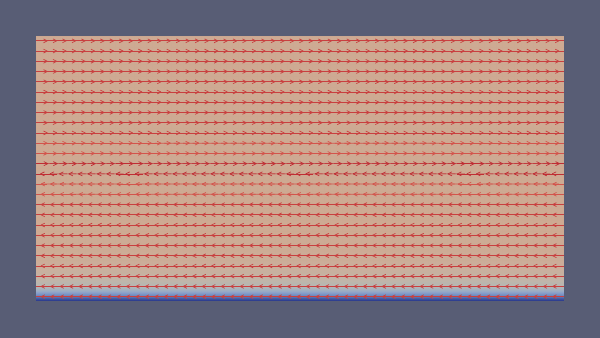}} &
\makebox[.494\linewidth][c]{\includegraphics[width=.494\linewidth]{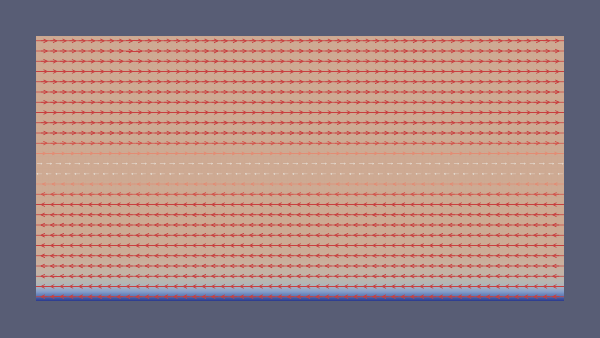}}\\[-.9ex]
\paneltime{0.494\linewidth}{0.247000\linewidth}{a}{0} & \paneltime{0.494\linewidth}{0.247000\linewidth}{b}{1}\\[1pt]
\makebox[.494\linewidth][c]{\includegraphics[width=.494\linewidth]{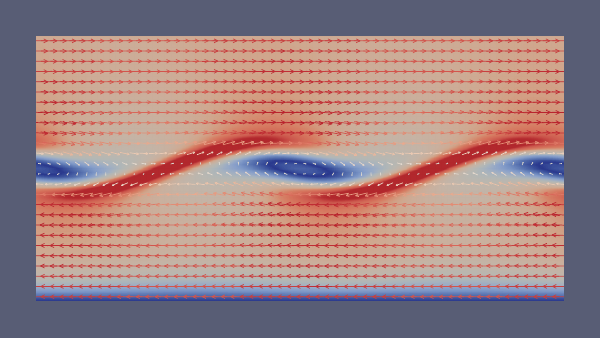}} &
\makebox[.494\linewidth][c]{\includegraphics[width=.494\linewidth]{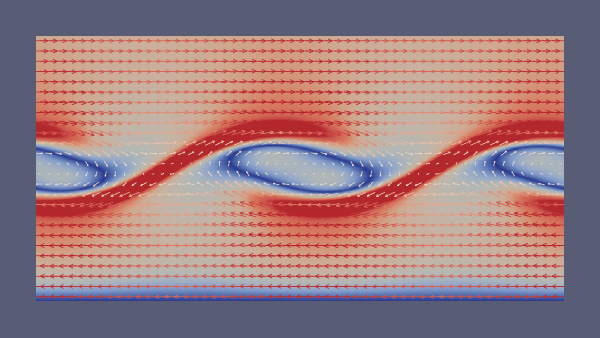}}\\[-.9ex]
\paneltime{0.494\linewidth}{0.247000\linewidth}{c}{2.4} & \paneltime{0.494\linewidth}{0.247000\linewidth}{d}{2.7}
\end{tabular}
\end{minipage}}
\caption{Two-dimensional KH instability: snapshots of velocity (in arrows) and $|B_1|$ (in colormap) at $t=0,1,2.4,2.7$}\label{fig:physical-kh-2d}
\end{figure}

Figure~\ref{fig:physical-kh-2d} shows the evolution of the shear layer, which is nearly horizontal at $t=1$ and develops a wave at $t=2.4$. By $t=2.7$, the layer has rolled up and the velocity arrows show recirculation around the deformed magnetic band. The resulting vortex and magnetic-band structures are qualitatively consistent with those reported in \cite{ZhangYangHe2023}.

\FloatBarrier
\Needspace{10\baselineskip}
\subsubsection{Comparison of temporal orders}\label{sec:numerics-kh-comparison}

To examine the effect of temporal order on shear-layer roll-up, we compare BDF$k$--GSAV ($1\le k\le4$) and BDF$k$--GSAV--TF ($1\le k\le3$) at a common spatial resolution and time step. The domain and boundary conditions are those in Section~\ref{sec:physical-kh-2d}, and the source terms vanish, $\bff=\bfg=\bm0$. The initial velocity and magnetic field are given by~\eqref{eq:physical-kh-2d-initial} with $\sigma=0.14$, $\kappa=12\pi$, and $\lambda=1.5$, and the amplitude $a$ is chosen to give a maximum vertical perturbation $V_{\mathrm{pert}}=3\times10^{-8}$. The computational parameters are $M=100$, $N_p=98$, $\mathrm{Re}=24000$, $\mathrm{Rm}=7000$, $\mathrm{Sc}=0.01$, $c_0=1$, $\Delta t=10^{-4}$, and $T=2$.

\Needspace{7\baselineskip}
Figures~\ref{fig:kh-comparison-bdf1}--\ref{fig:kh-comparison-bdf3-tf} show the shear-layer evolution obtained with the seven schemes. The velocity and magnetic perturbations computed with BDF1--GSAV, BDF2--GSAV, and BDF1--GSAV--TF decay markedly at later times, whereas the other four schemes retain clear vortical structures at $t=2$ and resolve the shear-layer roll-up and its subsequent evolution more clearly.

\begingroup
\setlength{\intextsep}{6pt plus 2pt minus 1pt}
\begin{figure}[!htbp]
\centering
\setlength{\abovecaptionskip}{4pt}
\setlength{\belowcaptionskip}{0pt}
\begin{tabular}{@{}c@{\hspace{.004\linewidth}}c@{\hspace{.004\linewidth}}c@{}}
\raisebox{-.5\height}{\includegraphics[width=.3306\linewidth]{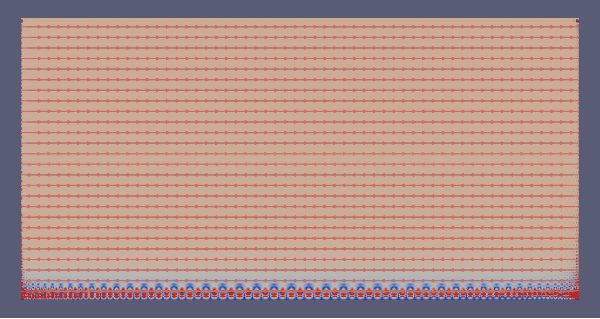}} &
\raisebox{-.5\height}{\includegraphics[width=.3306\linewidth]{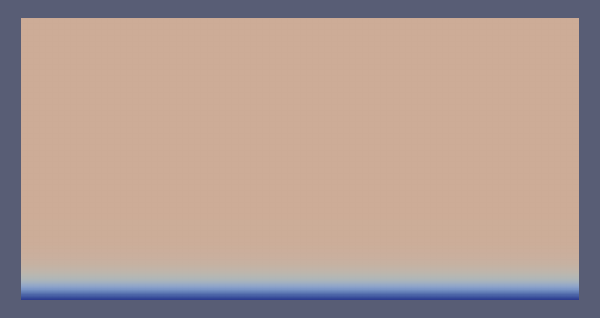}} &
\raisebox{-.5\height}{\includegraphics[width=.3306\linewidth]{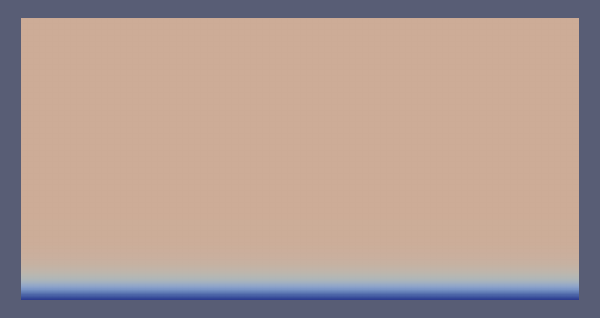}}\\[-.2ex]
\paneltime{.3306\linewidth}{.1653\linewidth}{a}{0.5601} & \paneltime{.3306\linewidth}{.1653\linewidth}{b}{1.7989} & \paneltime{.3306\linewidth}{.1653\linewidth}{c}{2}
\end{tabular}
\caption{Two-dimensional KH instability: snapshots of velocity (in arrows) and $|B_1|$ (in colormap) computed with constant-step BDF1--GSAV at $t=0.5601,1.7989,2$}\label{fig:kh-comparison-bdf1}
\end{figure}

\begin{figure}[!htbp]
\centering
\setlength{\abovecaptionskip}{4pt}
\setlength{\belowcaptionskip}{0pt}
\begin{tabular}{@{}c@{\hspace{.004\linewidth}}c@{\hspace{.004\linewidth}}c@{}}
\raisebox{-.5\height}{\includegraphics[width=.3306\linewidth]{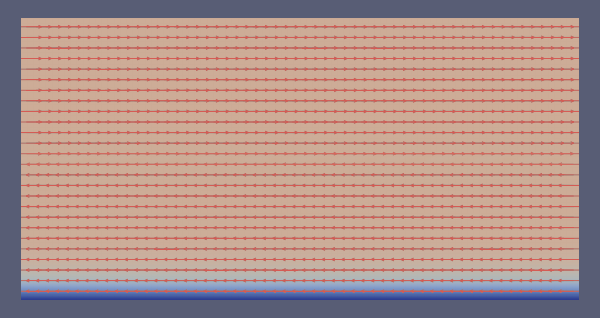}} &
\raisebox{-.5\height}{\includegraphics[width=.3306\linewidth]{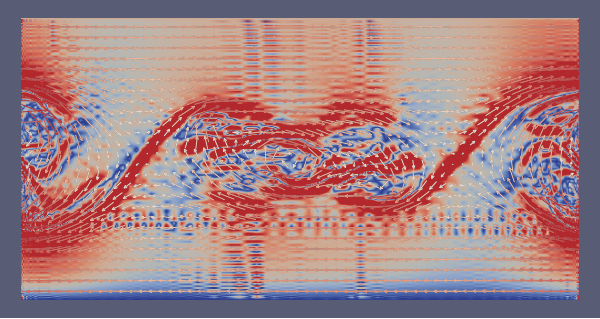}} &
\raisebox{-.5\height}{\includegraphics[width=.3306\linewidth]{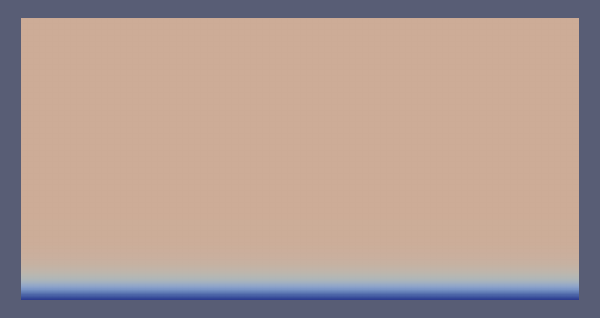}}\\[-.2ex]
\paneltime{.3306\linewidth}{.1653\linewidth}{a}{0.5601} & \paneltime{.3306\linewidth}{.1653\linewidth}{b}{1.7989} & \paneltime{.3306\linewidth}{.1653\linewidth}{c}{2}
\end{tabular}
\caption{Two-dimensional KH instability: snapshots of velocity (in arrows) and $|B_1|$ (in colormap) computed with constant-step BDF2--GSAV at $t=0.5601,1.7989,2$}\label{fig:kh-comparison-bdf2}
\end{figure}

\begin{figure}[!htbp]
\centering
\setlength{\abovecaptionskip}{4pt}
\setlength{\belowcaptionskip}{0pt}
\begin{tabular}{@{}c@{\hspace{.004\linewidth}}c@{\hspace{.004\linewidth}}c@{}}
\raisebox{-.5\height}{\includegraphics[width=.3306\linewidth]{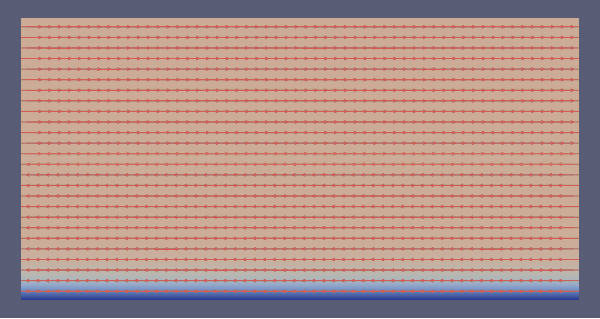}} &
\raisebox{-.5\height}{\includegraphics[width=.3306\linewidth]{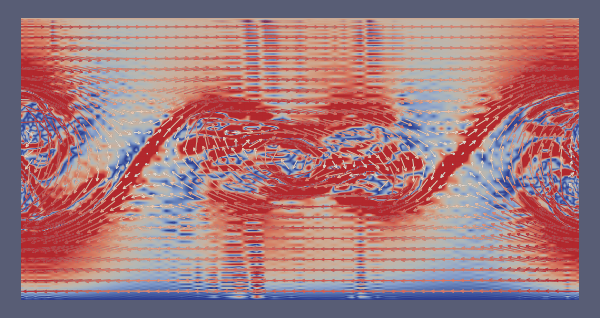}} &
\raisebox{-.5\height}{\includegraphics[width=.3306\linewidth]{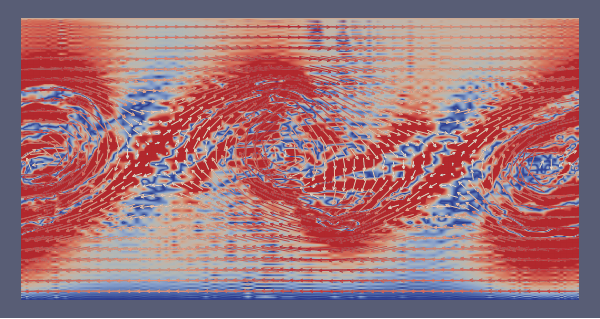}}\\[-.2ex]
\paneltime{.3306\linewidth}{.1653\linewidth}{a}{0.5601} & \paneltime{.3306\linewidth}{.1653\linewidth}{b}{1.7989} & \paneltime{.3306\linewidth}{.1653\linewidth}{c}{2}
\end{tabular}
\caption{Two-dimensional KH instability: snapshots of velocity (in arrows) and $|B_1|$ (in colormap) computed with constant-step BDF3--GSAV at $t=0.5601,1.7989,2$}\label{fig:kh-comparison-bdf3}
\end{figure}

\begin{figure}[!htbp]
\centering
\setlength{\abovecaptionskip}{4pt}
\setlength{\belowcaptionskip}{0pt}
\begin{tabular}{@{}c@{\hspace{.004\linewidth}}c@{\hspace{.004\linewidth}}c@{}}
\raisebox{-.5\height}{\includegraphics[width=.3306\linewidth]{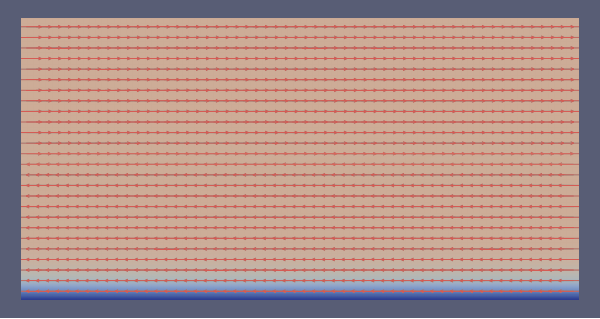}} &
\raisebox{-.5\height}{\includegraphics[width=.3306\linewidth]{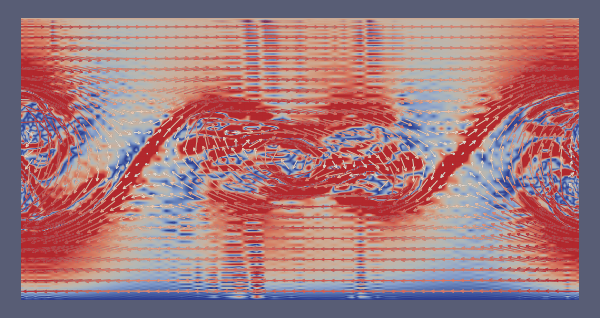}} &
\raisebox{-.5\height}{\includegraphics[width=.3306\linewidth]{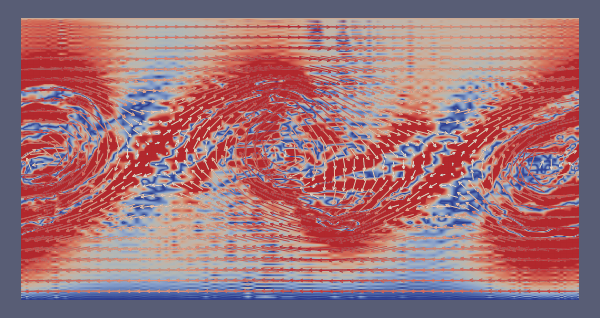}}\\[-.2ex]
\paneltime{.3306\linewidth}{.1653\linewidth}{a}{0.5601} & \paneltime{.3306\linewidth}{.1653\linewidth}{b}{1.7989} & \paneltime{.3306\linewidth}{.1653\linewidth}{c}{2}
\end{tabular}
\caption{Two-dimensional KH instability: snapshots of velocity (in arrows) and $|B_1|$ (in colormap) computed with constant-step BDF4--GSAV at $t=0.5601,1.7989,2$}\label{fig:kh-comparison-bdf4}
\end{figure}

\begin{figure}[!htbp]
\centering
\setlength{\abovecaptionskip}{4pt}
\setlength{\belowcaptionskip}{0pt}
\begin{tabular}{@{}c@{\hspace{.004\linewidth}}c@{\hspace{.004\linewidth}}c@{}}
\raisebox{-.5\height}{\includegraphics[width=.3306\linewidth]{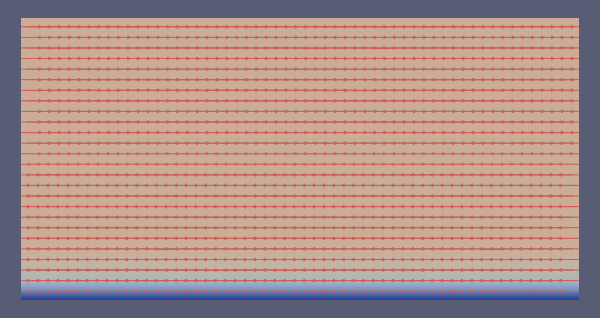}} &
\raisebox{-.5\height}{\includegraphics[width=.3306\linewidth]{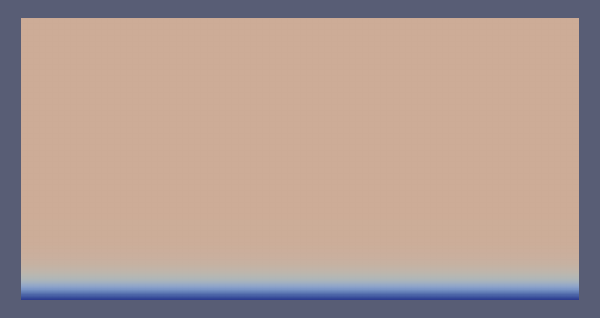}} &
\raisebox{-.5\height}{\includegraphics[width=.3306\linewidth]{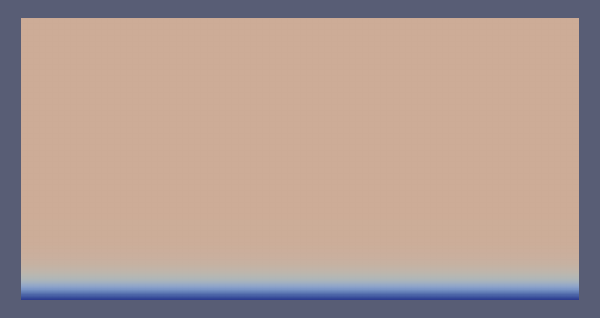}}\\[-.2ex]
\paneltime{.3306\linewidth}{.1653\linewidth}{a}{0.5601} & \paneltime{.3306\linewidth}{.1653\linewidth}{b}{1.7989} & \paneltime{.3306\linewidth}{.1653\linewidth}{c}{2}
\end{tabular}
\caption{Two-dimensional KH instability: snapshots of velocity (in arrows) and $|B_1|$ (in colormap) computed with constant-step BDF1--GSAV--TF at $t=0.5601,1.7989,2$}\label{fig:kh-comparison-bdf1-tf}
\label{fig:kh-comparison-tf}
\end{figure}

\begin{figure}[!htbp]
\centering
\setlength{\abovecaptionskip}{4pt}
\setlength{\belowcaptionskip}{0pt}
\begin{tabular}{@{}c@{\hspace{.004\linewidth}}c@{\hspace{.004\linewidth}}c@{}}
\raisebox{-.5\height}{\includegraphics[width=.3306\linewidth]{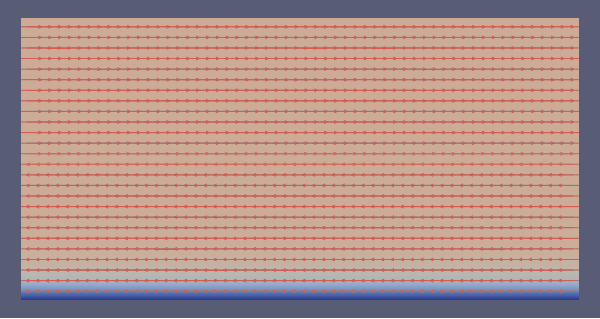}} &
\raisebox{-.5\height}{\includegraphics[width=.3306\linewidth]{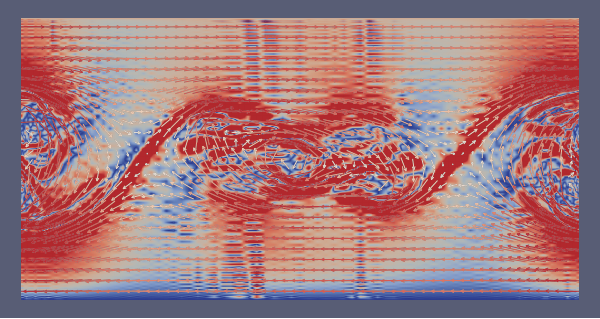}} &
\raisebox{-.5\height}{\includegraphics[width=.3306\linewidth]{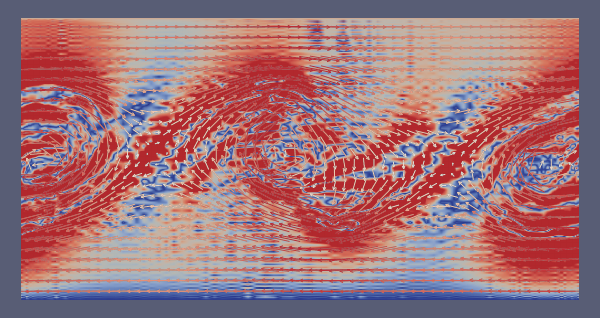}}\\[-.2ex]
\paneltime{.3306\linewidth}{.1653\linewidth}{a}{0.5601} & \paneltime{.3306\linewidth}{.1653\linewidth}{b}{1.7989} & \paneltime{.3306\linewidth}{.1653\linewidth}{c}{2}
\end{tabular}
\caption{Two-dimensional KH instability: snapshots of velocity (in arrows) and $|B_1|$ (in colormap) computed with constant-step BDF2--GSAV--TF at $t=0.5601,1.7989,2$}\label{fig:kh-comparison-bdf2-tf}
\end{figure}

\begin{figure}[!htbp]
\centering
\setlength{\abovecaptionskip}{4pt}
\setlength{\belowcaptionskip}{0pt}
\begin{tabular}{@{}c@{\hspace{.004\linewidth}}c@{\hspace{.004\linewidth}}c@{}}
\raisebox{-.5\height}{\includegraphics[width=.3306\linewidth]{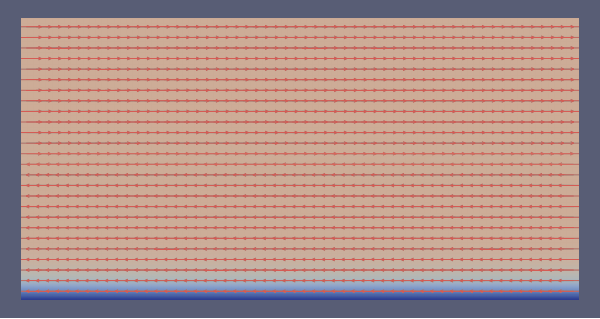}} &
\raisebox{-.5\height}{\includegraphics[width=.3306\linewidth]{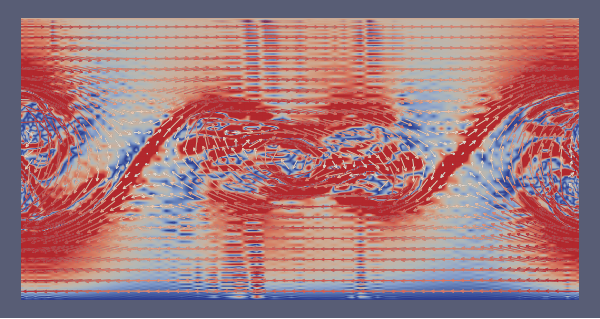}} &
\raisebox{-.5\height}{\includegraphics[width=.3306\linewidth]{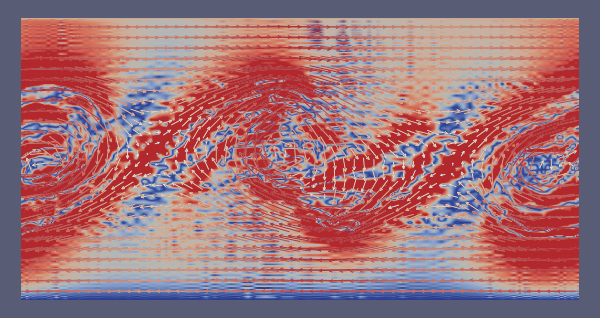}}\\[-.2ex]
\paneltime{.3306\linewidth}{.1653\linewidth}{a}{0.5601} & \paneltime{.3306\linewidth}{.1653\linewidth}{b}{1.7989} & \paneltime{.3306\linewidth}{.1653\linewidth}{c}{2}
\end{tabular}
\caption{Two-dimensional KH instability: snapshots of velocity (in arrows) and $|B_1|$ (in colormap) computed with constant-step BDF3--GSAV--TF at $t=0.5601,1.7989,2$}\label{fig:kh-comparison-bdf3-tf}
\end{figure}
\endgroup

\FloatBarrier
\Needspace{12\baselineskip}
\begin{samepage}
\subsubsection{Three-dimensional case}\label{sec:physical-kh-3d}

We consider a three-dimensional shear flow on $\Omega=(0,2)\times(0,1)^2$~\cite{DingMaoXi2024}. Periodic boundary conditions are imposed in $x$. The boundary conditions are $u_2=B_2=0$ on $y=0,1$, and $u_2=u_3=0$, $B_1=\tanh(4\pi z)$, $B_2=0$ on $z=0,1$; the remaining components satisfy natural boundary conditions. The initial velocity and magnetic field are uniform in $y$ and given by
\begin{equation*}
\left\{
\begin{aligned}
\bfu_0&=\bigl(1.5\tanh(28(2z-1)),0,0\bigr)^{\mathrm T}+10^{-3}(\partial_z\Phi,0,-\partial_x\Phi)^{\mathrm T},\\[2pt]
\bfB_0&=\bigl(\tanh(4\pi z),0,0\bigr)^{\mathrm T},
\end{aligned}
\right.
\end{equation*}
where $\Phi(x,z)=\exp[-((z-1/2)/0.20)^2]\cos(5\pi x)$.
The source terms vanish, $\bff=\bfg=\bm0$, and the physical parameters are $\mathrm{Re}=\mathrm{Rm}=1000$ and $\mathrm{Sc}=0.1$. The computation uses constant-step BDF3--GSAV--TF with $M=50$, $\Delta t=2.5\times10^{-4}$, $T=6$, and $c_0=1$.
\end{samepage}

\begin{figure}[!htbp]
\centering
\setlength{\abovecaptionskip}{4pt}
\setlength{\belowcaptionskip}{0pt}
\noindent\makebox[\linewidth][c]{%
\begin{minipage}{\linewidth}
\centering
\begin{tabular}{@{}c@{\hspace{.012\linewidth}}c@{}}
\includegraphics[width=.494\linewidth]{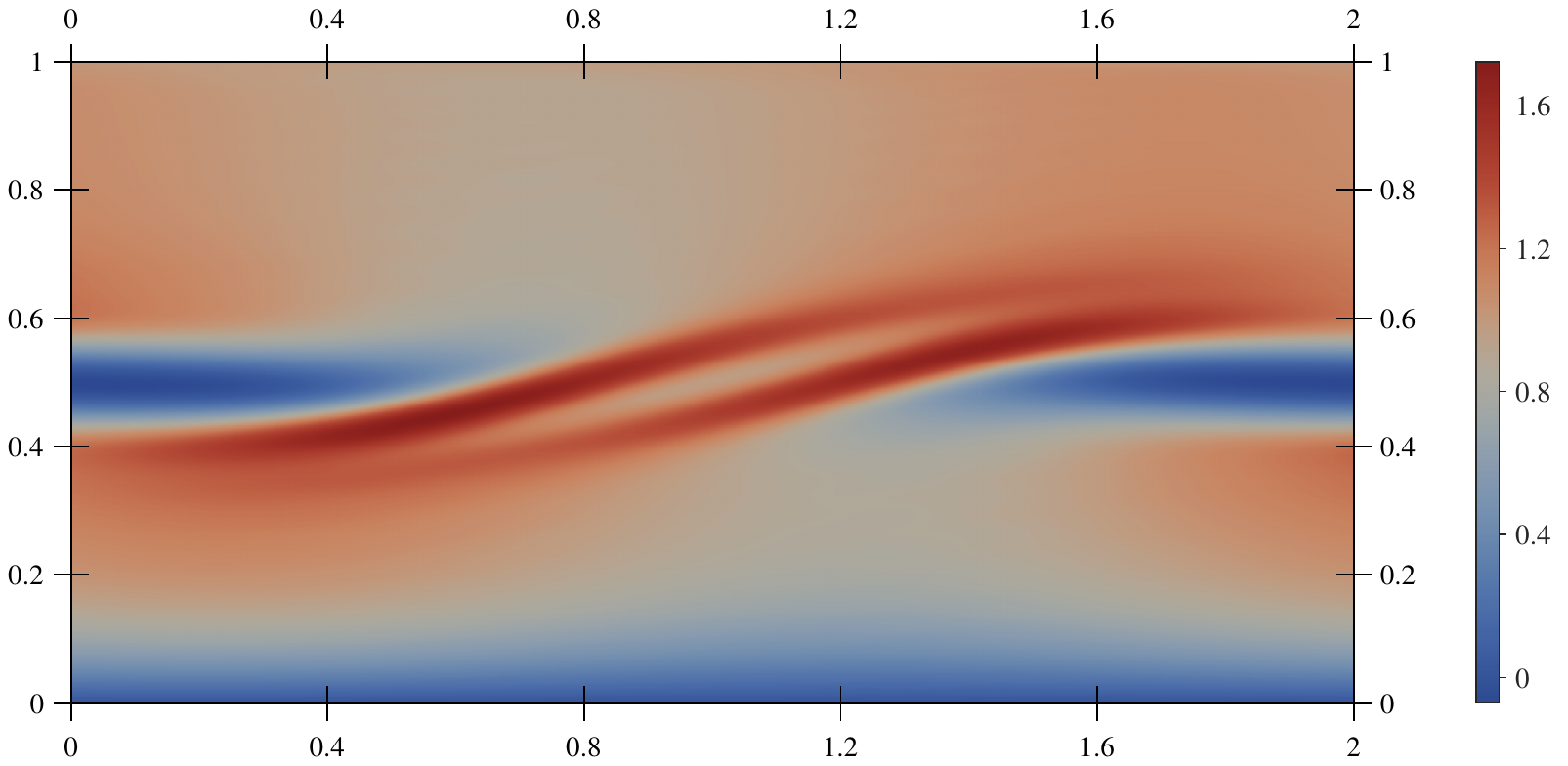} &
\includegraphics[width=.494\linewidth]{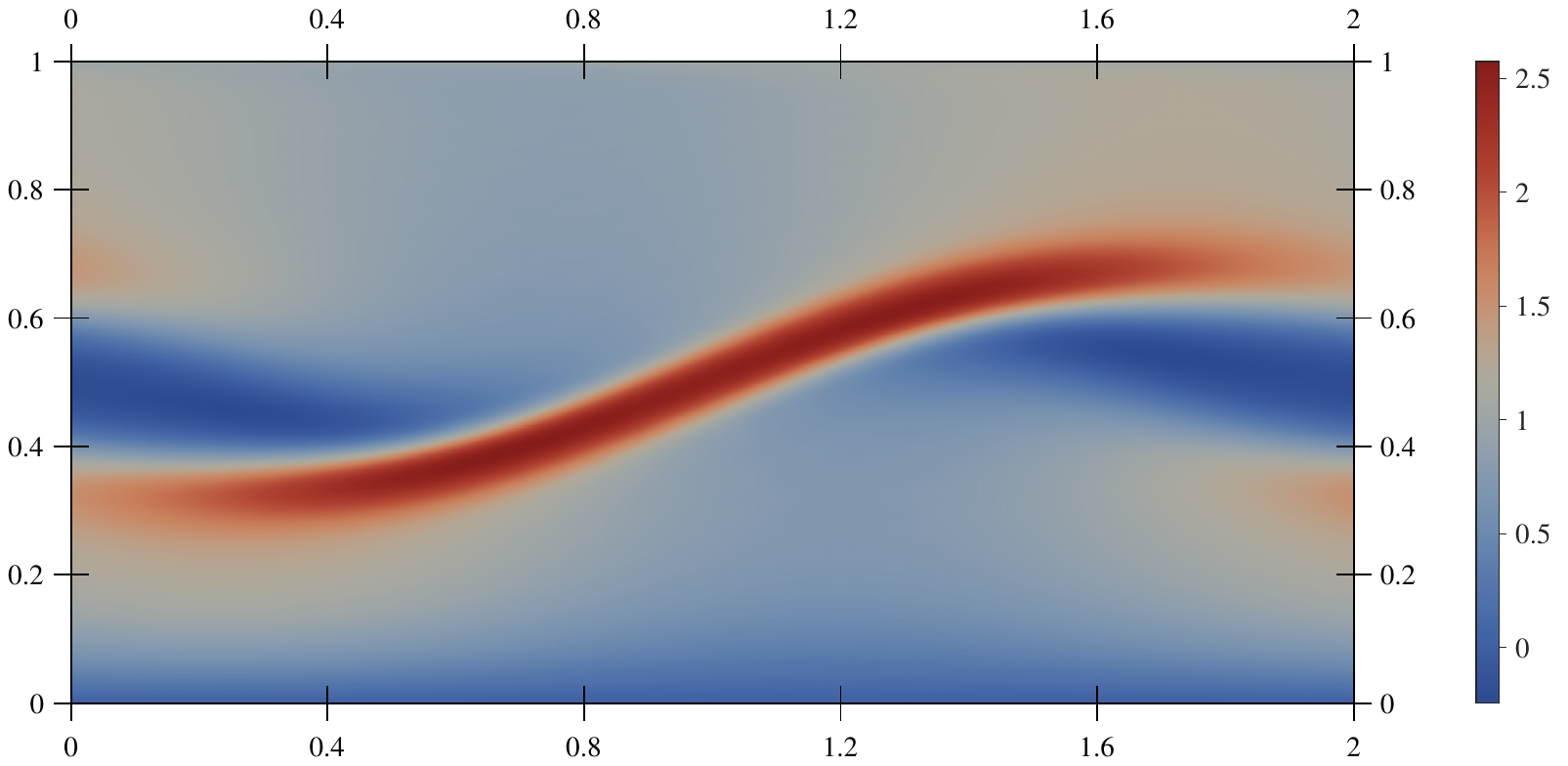}\\[-.9ex]
\paneltime{0.494\linewidth}{0.224579\linewidth}{a}{4} & \paneltime{0.494\linewidth}{0.224579\linewidth}{b}{4.5}\\[1pt]
\includegraphics[width=.494\linewidth]{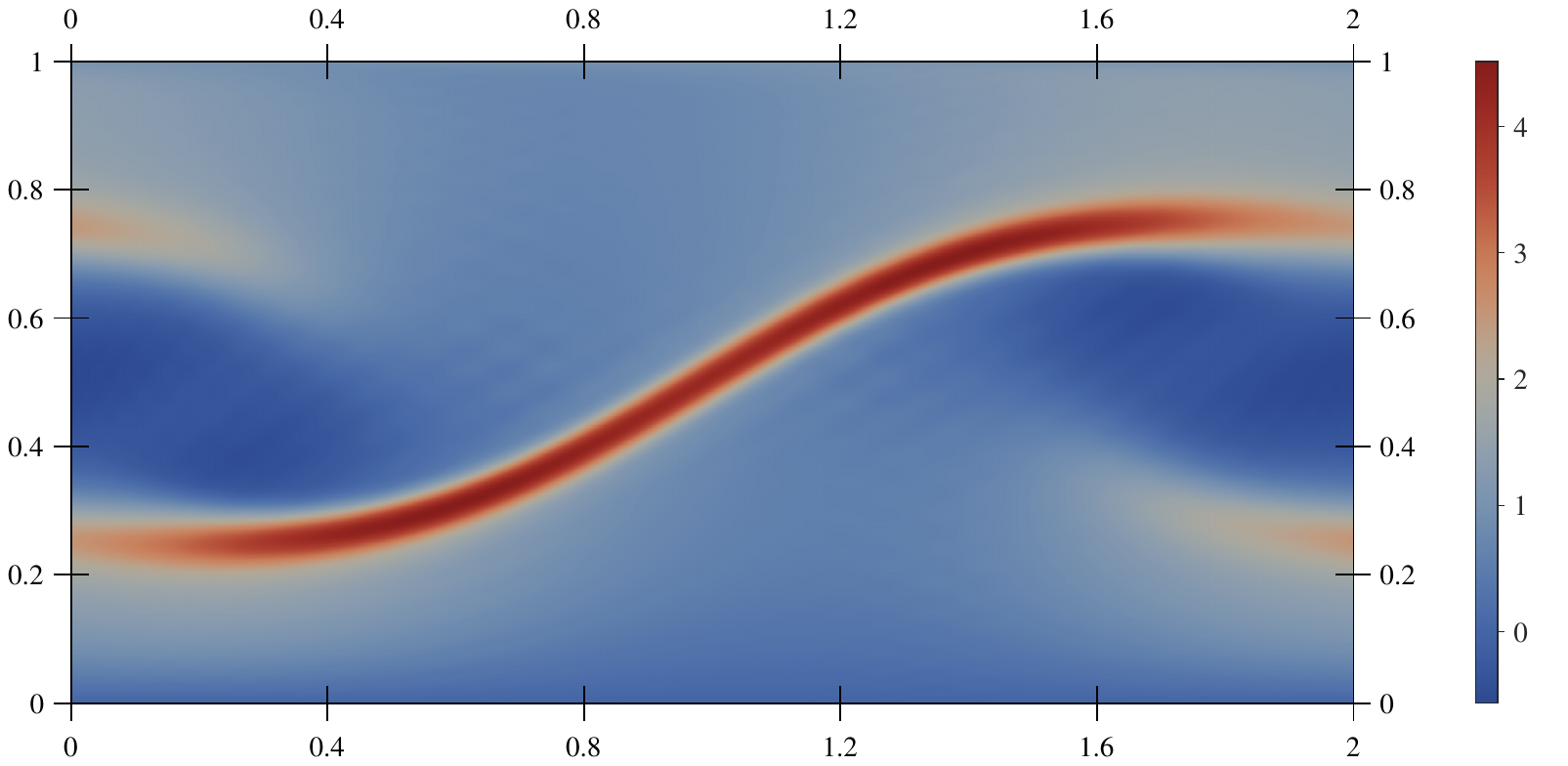} &
\includegraphics[width=.494\linewidth]{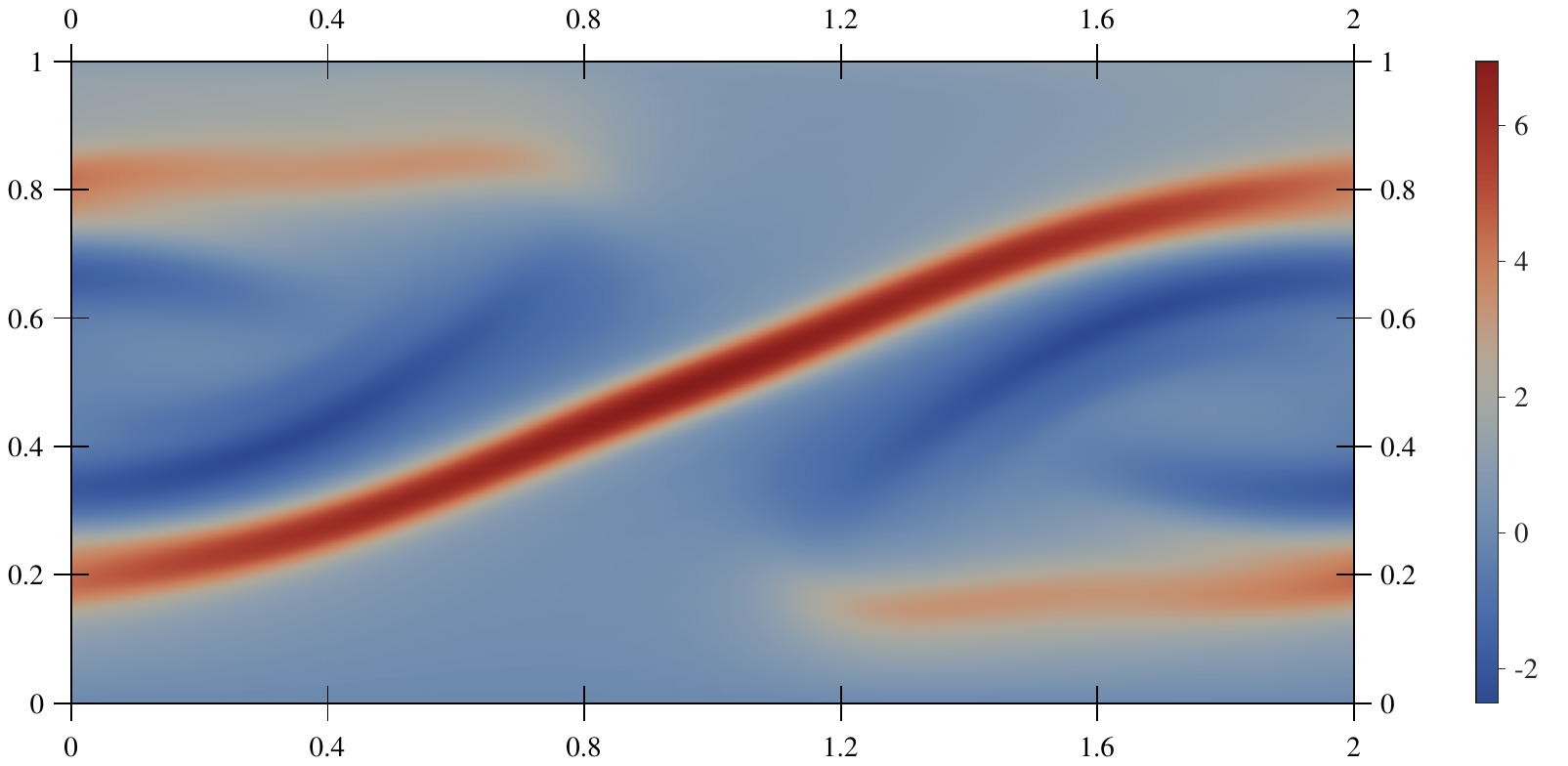}\\[-.9ex]
\paneltime{0.494\linewidth}{0.224514\linewidth}{c}{5} & \paneltime{0.494\linewidth}{0.224616\linewidth}{d}{6}
\end{tabular}
\end{minipage}}
\caption{Three-dimensional KH instability: snapshots of the magnetic-field component $B_1$ on the cross-section $y=0.5$ at $t=4,4.5,5,6$}\label{fig:physical-kh-3d-b1}
\end{figure}

\begin{figure}[!htbp]
\centering
\setlength{\abovecaptionskip}{4pt}
\setlength{\belowcaptionskip}{0pt}
\noindent\makebox[\linewidth][c]{%
\begin{minipage}{\linewidth}
\centering
\begin{tabular}{@{}c@{\hspace{.012\linewidth}}c@{}}
\includegraphics[width=.494\linewidth]{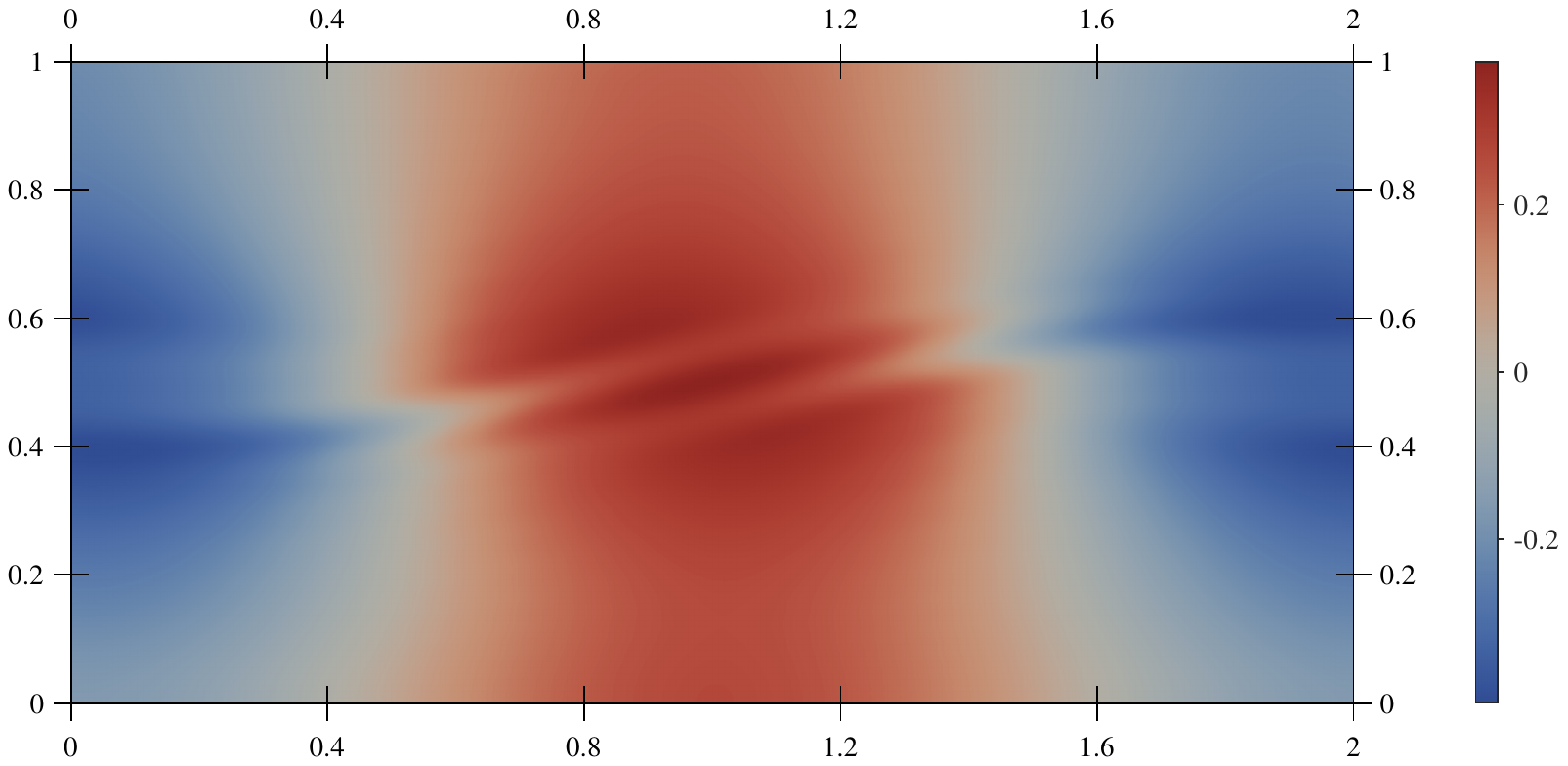} &
\includegraphics[width=.494\linewidth]{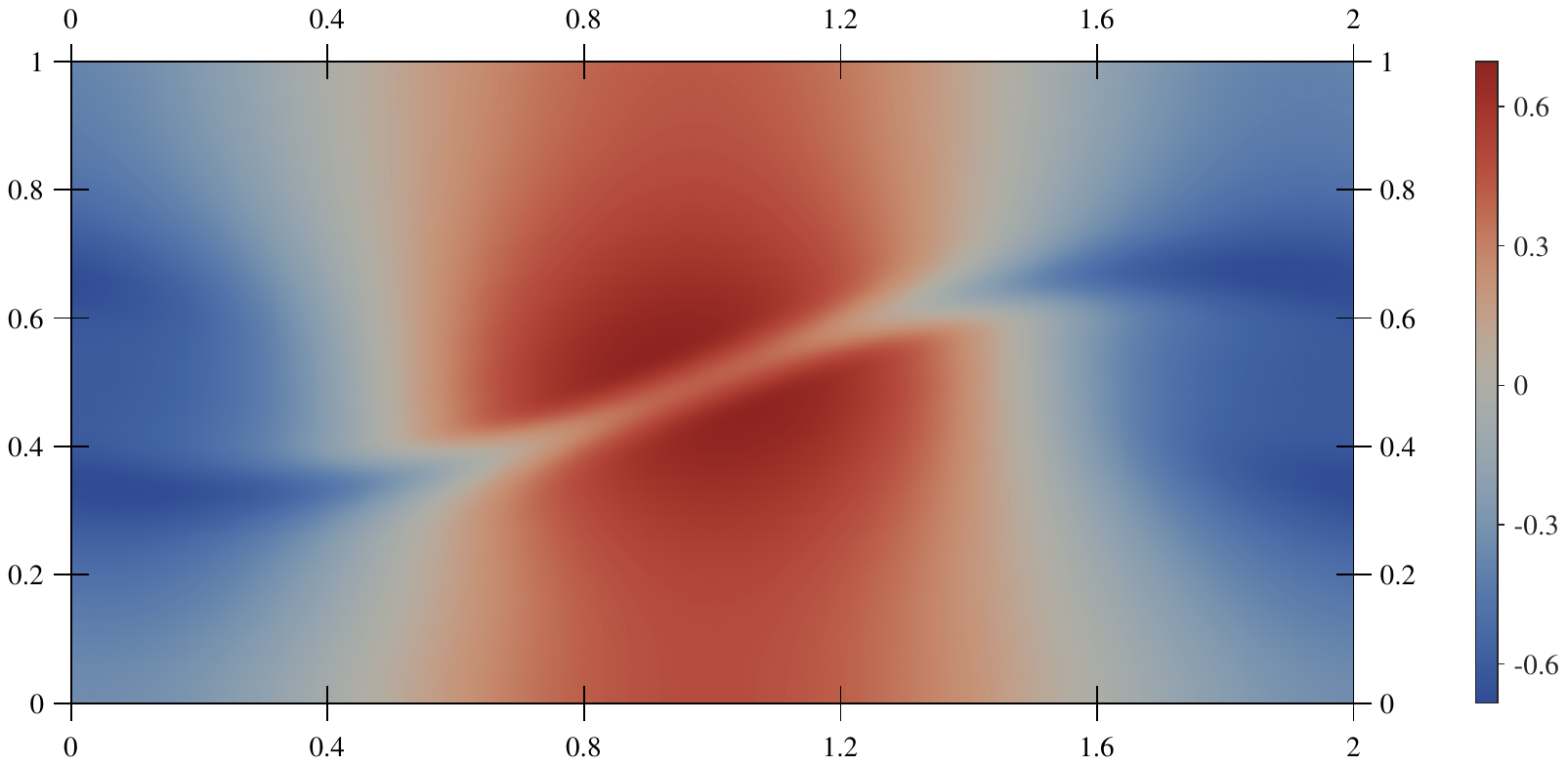}\\[-.9ex]
\paneltime{0.494\linewidth}{0.224549\linewidth}{a}{4} & \paneltime{0.494\linewidth}{0.224549\linewidth}{b}{4.5}\\[1pt]
\includegraphics[width=.494\linewidth]{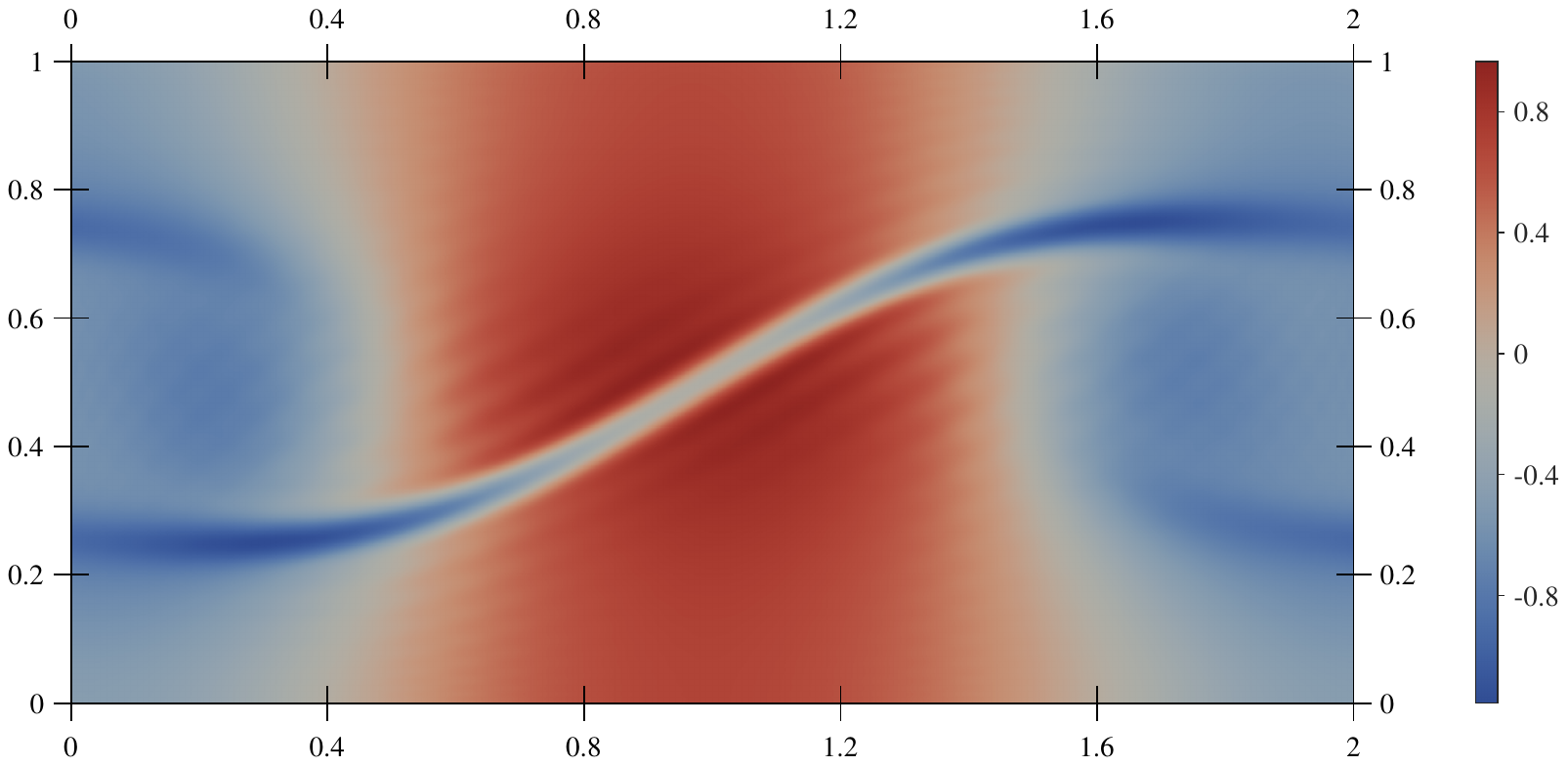} &
\includegraphics[width=.494\linewidth]{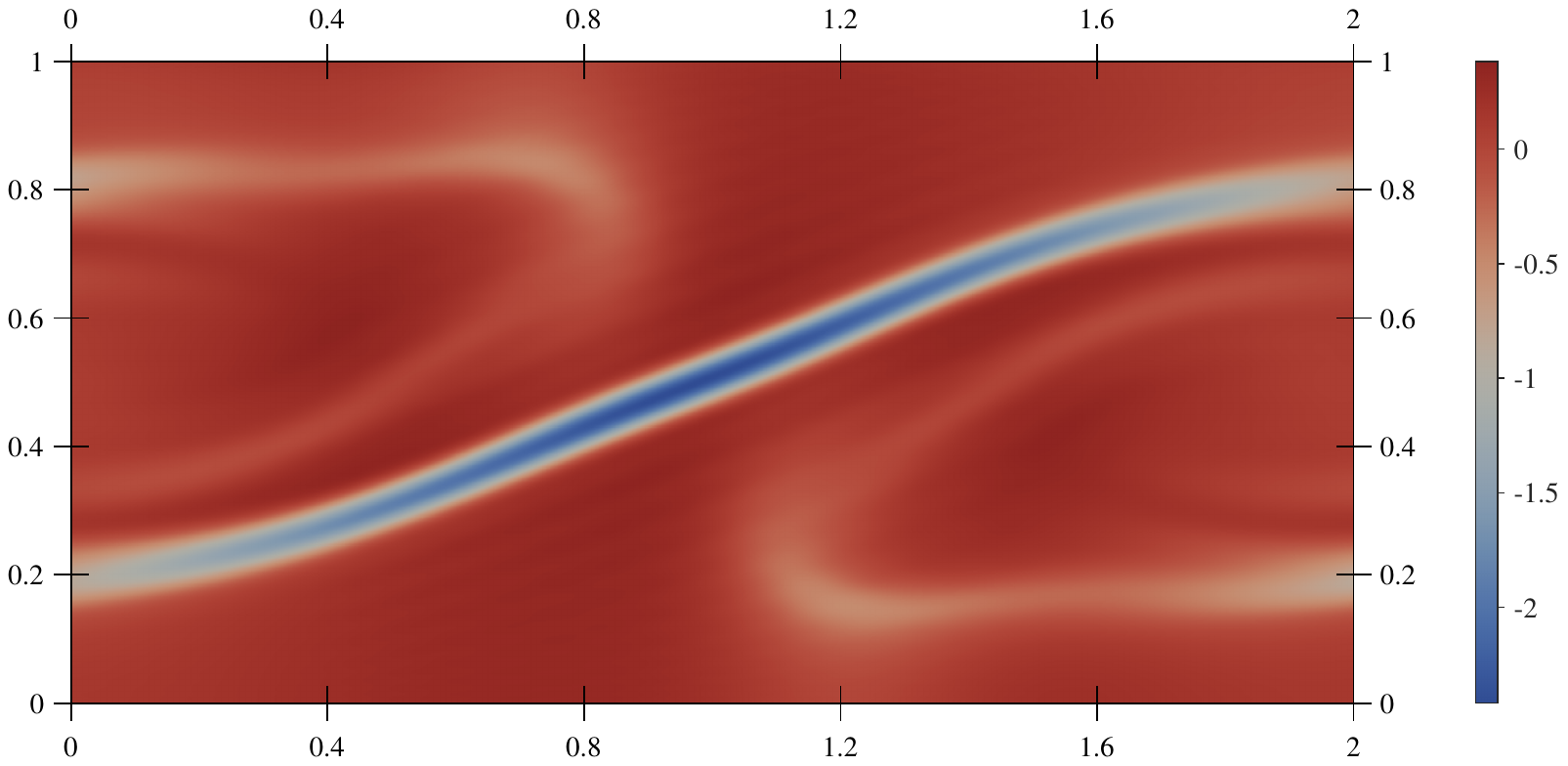}\\[-.9ex]
\paneltime{0.494\linewidth}{0.224549\linewidth}{c}{5} & \paneltime{0.494\linewidth}{0.224549\linewidth}{d}{6}
\end{tabular}
\end{minipage}}
\caption{Three-dimensional KH instability: snapshots of pressure on the cross-section $y=0.5$ at $t=4,4.5,5,6$}\label{fig:physical-kh-3d-pressure}
\end{figure}

Figures~\ref{fig:physical-kh-3d-b1}--\ref{fig:physical-kh-3d-pressure} show the magnetic-field component $B_1$ and pressure on $y=0.5$. The magnetic band bends and becomes more inclined between $t=4$ and $6$. The pressure pattern tilts by $t=4.5$, and a narrow low-pressure band develops along the deformed shear layer at $t=5$ and $6$. These magnetic-field and pressure patterns are qualitatively consistent with the cross-sectional results reported in \cite{DingMaoXi2024}.

\Needspace{8\baselineskip}
\subsection{Lid-driven cavity flow}\label{sec:numerics-cavity}

\subsubsection{Two-dimensional case}\label{sec:physical-cavity-2d}

We consider two-dimensional lid-driven cavity flow on $\Omega=(0,1)^2$~\cite{ShiSuFeng2024}. The velocity is prescribed as $\bfu=(1,0)^{\mathrm T}$ on the top wall $y=1$, with no-slip conditions on the remaining walls. The initial magnetic field is $\bfB_D=(1,0)^{\mathrm T}$, and the magnetic boundary condition is $\bm n\times\bfB=\bm n\times\bfB_D$ on $\partial\Omega$. The lid velocity is regularized near the corners. The source terms vanish, $\bff=\bfg=\bm0$. To examine how the recirculation depends on $\mathrm{Re}$, we vary $\mathrm{Re}$ over $1,100,1000$ with $\mathrm{Rm}=1$ and $\mathrm{Sc}=10$. Constant-step BDF3--GSAV--TF is used with $M=100$, $\Delta t=10^{-4}$, $T=10$, and $c_0=1000$.

\begin{figure}[!htbp]
\centering
\setlength{\abovecaptionskip}{4pt}
\setlength{\belowcaptionskip}{0pt}
\begin{tabular}{@{}c@{\hspace{.0095\linewidth}}c@{\hspace{.0095\linewidth}}c@{}}
\includegraphics[width=.327\linewidth]{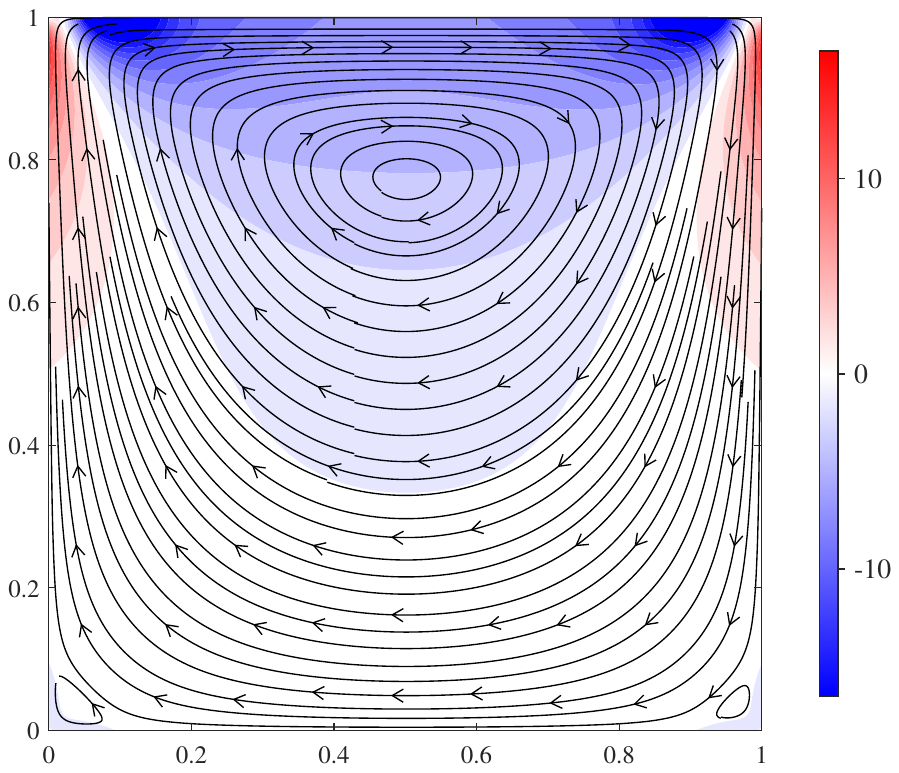} &
\includegraphics[width=.327\linewidth]{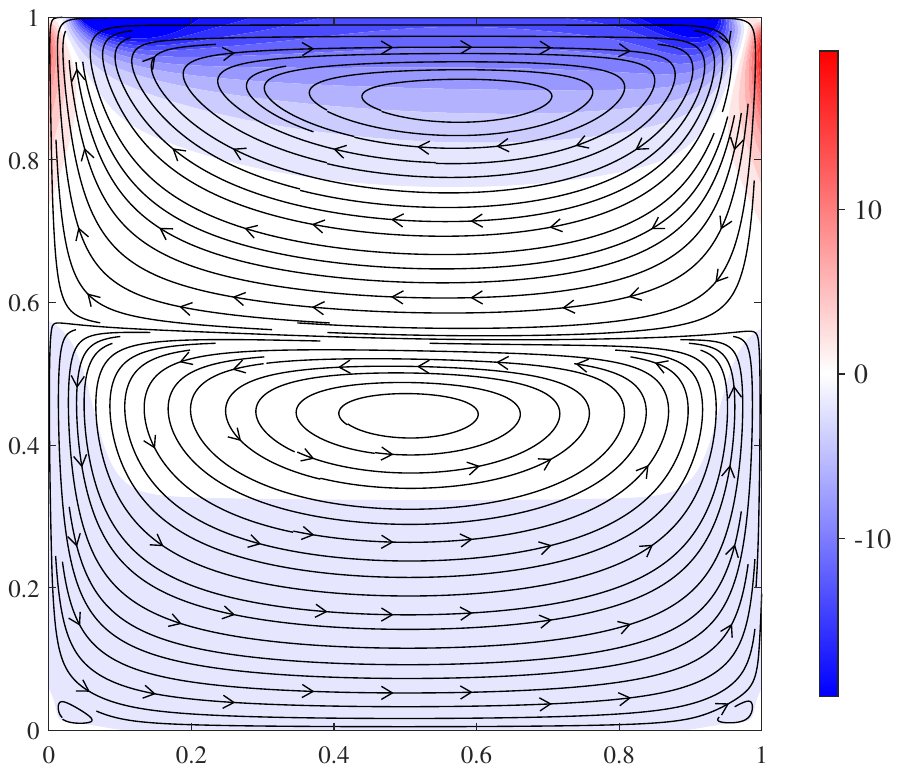} &
\includegraphics[width=.327\linewidth]{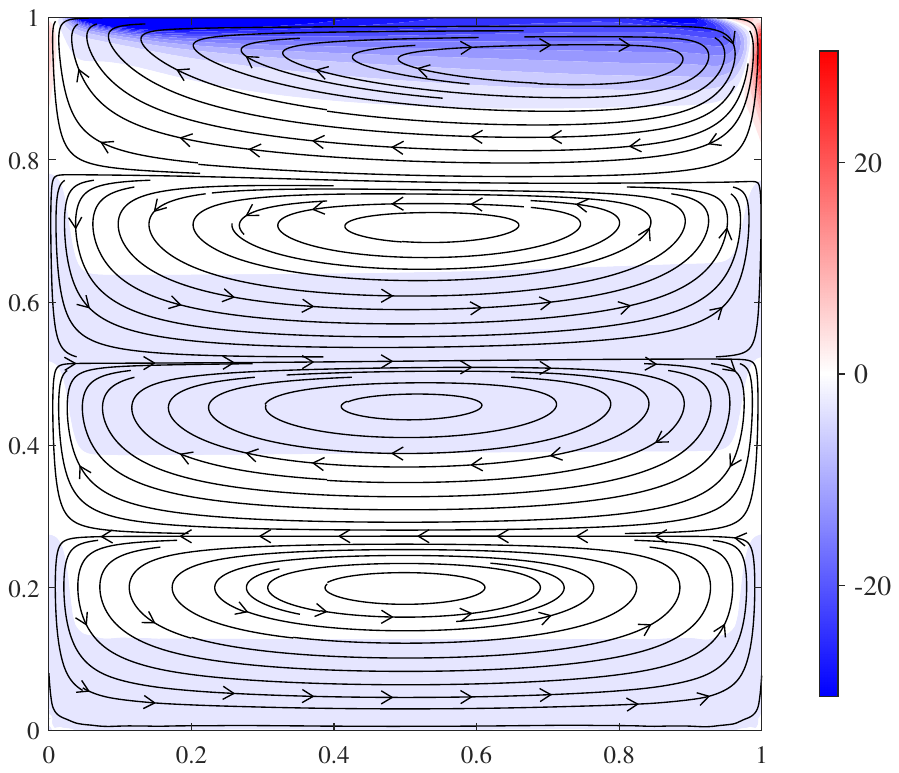}\\[-.4ex]
{\figurelabelstyle (a) $\mathrm{Re}=1$} & {\figurelabelstyle (b) $\mathrm{Re}=100$} & {\figurelabelstyle (c) $\mathrm{Re}=1000$}
\end{tabular}
\caption{Two-dimensional lid-driven cavity flow: velocity streamlines and vorticity $\omega_z$ (in colormap) at $t=10$ for $\mathrm{Re}=1,100,1000$}\label{fig:physical-cavity-2d}
\end{figure}

In Figure~\ref{fig:physical-cavity-2d}, a single dominant vortex occupies most of the cavity for $\mathrm{Re}=1$, whereas two and four vertically stacked recirculation regions appear for $\mathrm{Re}=100$ and $1000$, respectively. Adjacent vortices rotate in opposite directions, while strong vorticity is concentrated near the moving lid and sidewalls. These vortex patterns are qualitatively consistent with those reported in \cite{ShiSuFeng2024}.

\subsubsection{Three-dimensional case}\label{sec:physical-cavity-3d}

We consider three-dimensional lid-driven cavity flow on $\Omega=(0,1)^3$~\cite{LiZhangZheng2021}. The top wall $z=1$ moves with velocity $\bfu=(1,0,0)^{\mathrm T}$, and no-slip conditions are imposed on the remaining walls. The initial magnetic field is $\bfB_D=(-1,0,0)^{\mathrm T}$, with $\bm n\times\bfB=\bm n\times\bfB_D$ on $\partial\Omega$. The lid velocity is regularized near the corners. The source terms vanish, $\bff=\bfg=\bm0$. With $\mathrm{Re}=100$ and $\mathrm{Sc}=1$ fixed, we compare recirculation patterns for $\mathrm{Rm}=1,10,50$. Constant-step BDF3--GSAV--TF is used with $M=50$, $\Delta t=10^{-3}$, $T=10$, and $c_0=1000$.

\begin{figure}[!htbp]
\centering
\setlength{\abovecaptionskip}{4pt}
\setlength{\belowcaptionskip}{0pt}
\begin{tabular}{@{}c@{\hspace{.0095\linewidth}}c@{\hspace{.0095\linewidth}}c@{}}
\includegraphics[width=.327\linewidth]{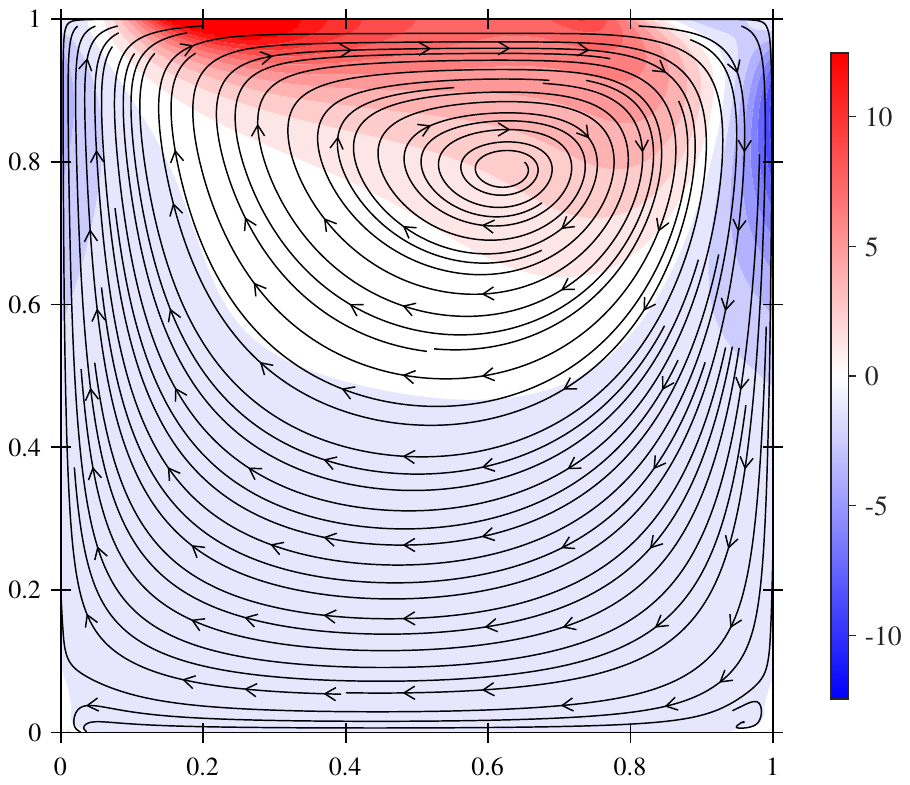} &
\includegraphics[width=.327\linewidth]{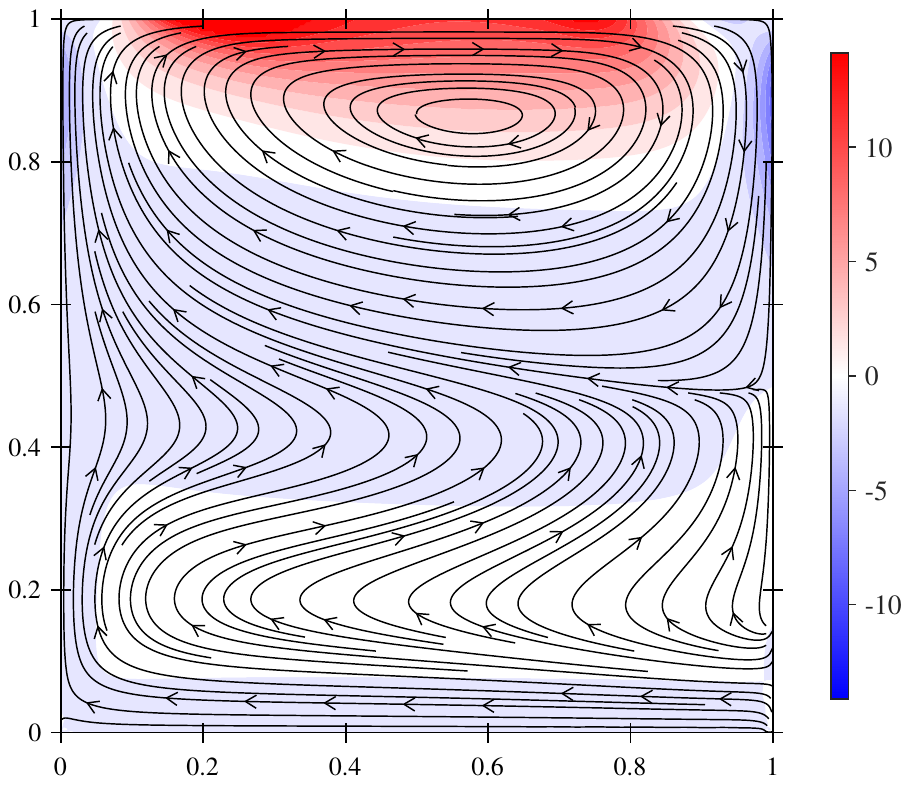} &
\includegraphics[width=.327\linewidth]{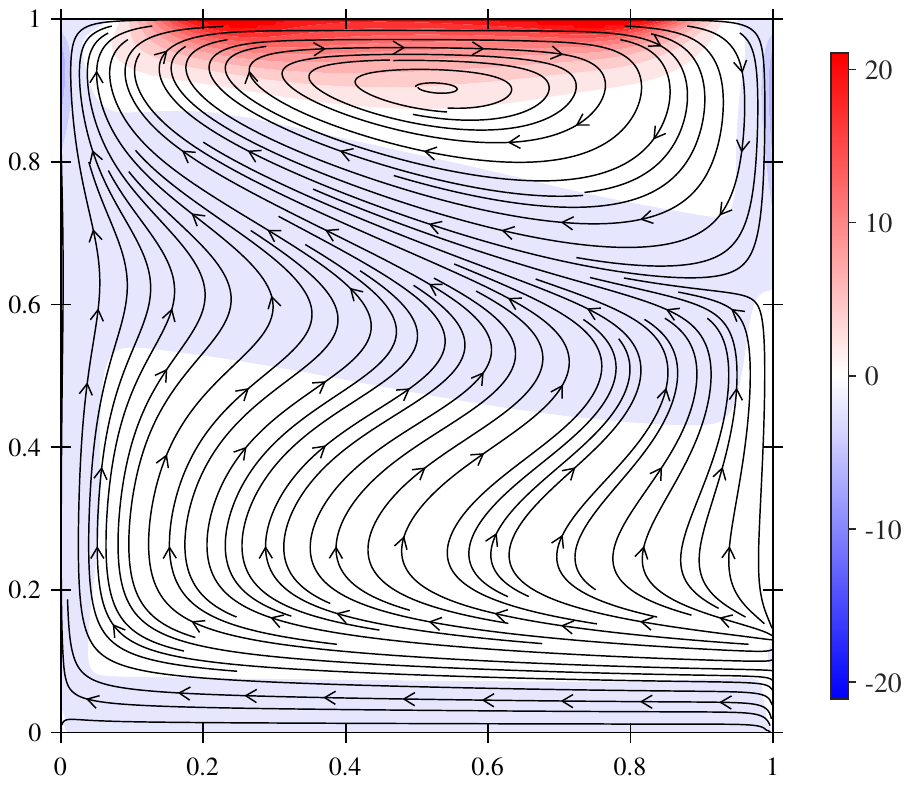}\\[-.4ex]
{\figurelabelstyle (a) $\mathrm{Rm}=1$} & {\figurelabelstyle (b) $\mathrm{Rm}=10$} & {\figurelabelstyle (c) $\mathrm{Rm}=50$}
\end{tabular}
\caption{Three-dimensional lid-driven cavity flow: streamlines of $(u_1,u_3)$ and vorticity $\omega_y$ (in colormap) on the cross-section $y=0.5$ at $t=10$ for $\mathrm{Rm}=1,10,50$}\label{fig:physical-cavity-3d}
\end{figure}

Figure~\ref{fig:physical-cavity-3d} shows streamlines of the velocity components $(u_1,u_3)$ and vorticity $\omega_y$ on $y=0.5$ at $t=10$. For $\mathrm{Rm}=1$, a broad recirculation region fills most of the section. As $\mathrm{Rm}$ increases to $10$ and $50$, the upper vortex becomes shallower and moves toward the lid, while the lower streamlines become increasingly deflected. The streamline patterns on this cross-section are qualitatively consistent with those reported in \cite{LiZhangZheng2021}.

\Needspace{6\baselineskip}
\begin{samepage}
\subsection{Magnetic-island coalescence}\label{sec:numerics-islands}

\subsubsection{Two-dimensional case}\label{sec:physical-island-2d}

We study the interaction of two magnetic islands on $\Omega=(-1,1)\times(-1/2,1/2)$~\cite{DuSuFeng2024}. The external force is $\bff=(0,0)^{\mathrm T}$, and the magnetic source is $\bfg=\frac{2\zeta(1-\varepsilon^2)}{\delta^2D^3}\bigl(\sinh(y/\delta),\varepsilon\sin(x/\delta)\bigr)^{\mathrm T}$.
The initial conditions are
\begin{equation*}
\left\{\begin{aligned}
\bfu_0&=(0,0)^{\mathrm T},\\[2pt]
\bfB_0&=\biggl(\frac{\sinh(y/\delta)}{D}-\frac{\beta}{\alpha}\cos(\alpha x)\sin(\alpha y/2),\\[2pt]
&\quad\,\frac{\varepsilon\sin(x/\delta)}{D}+\frac{2\beta}{\alpha}\sin(\alpha x)\cos(\alpha y/2)\biggr)^{\mathrm T},
\end{aligned}\right.
\end{equation*}
where $D(x,y)=\cosh(y/\delta)+\varepsilon\cos(x/\delta)$, $\varepsilon=0.2$, $\delta=1/(2\pi)$, $\zeta=0.95$, $\alpha=\pi$, and $\beta=-0.0105$. Periodic boundary conditions are imposed in $x$. On $y=\pm1/2$, we prescribe $u_2=B_2=0$ and impose natural boundary conditions on the remaining components. The physical parameters are $\mathrm{Re}=\mathrm{Rm}=1000$ and $\mathrm{Sc}=1$. The computation uses constant-step BDF3--GSAV--TF with $M_x=M_y=64$, $\Delta t=1/40000$, $T=0.78$, and $c_0=1$.
\end{samepage}

\begin{figure}[!htbp]
\centering
\setlength{\abovecaptionskip}{4pt}
\setlength{\belowcaptionskip}{0pt}
\noindent\makebox[\linewidth][c]{%
\begin{minipage}{\linewidth}
\centering
\begin{tabular}{@{}c@{\hspace{.012\linewidth}}c@{}}
\includegraphics[width=.494\linewidth]{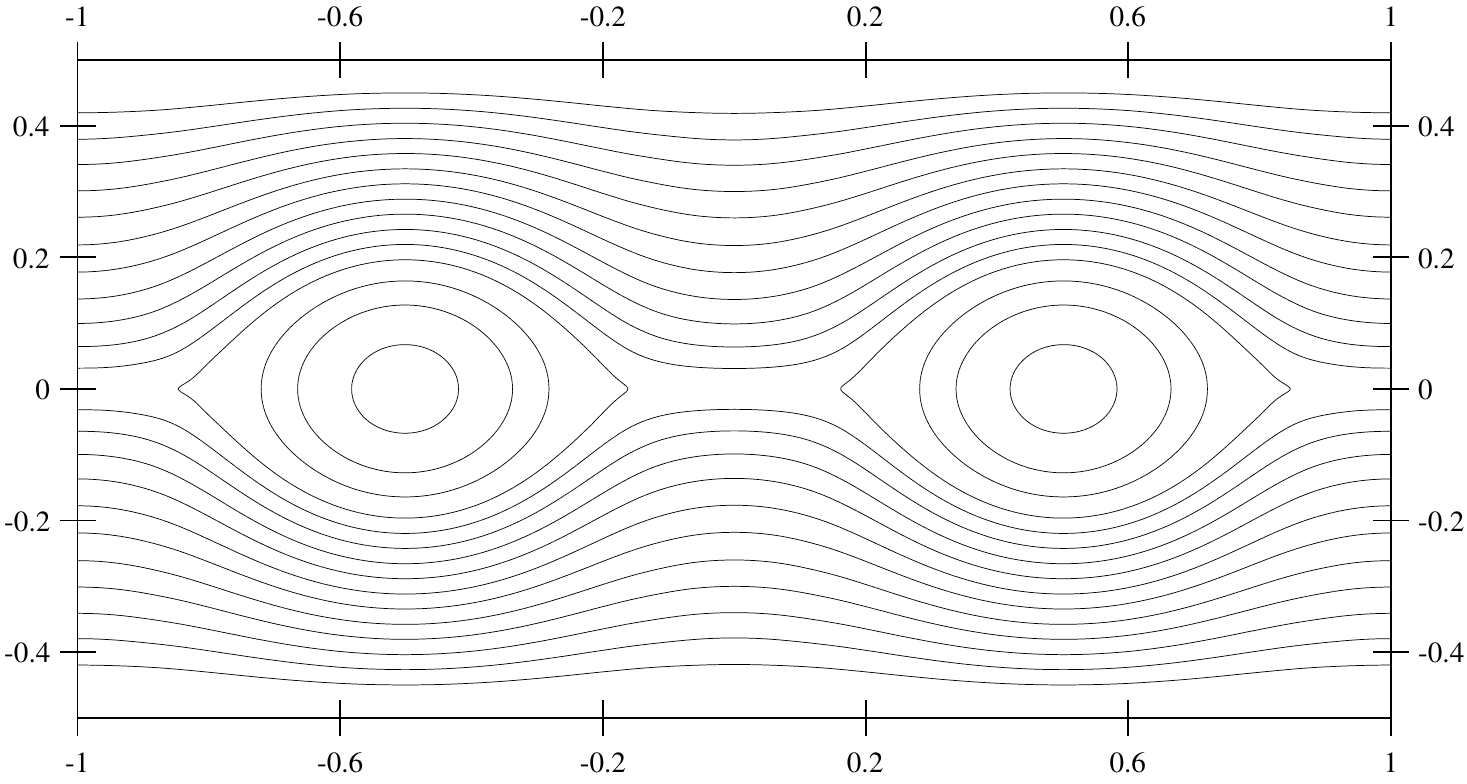} &
\includegraphics[width=.494\linewidth]{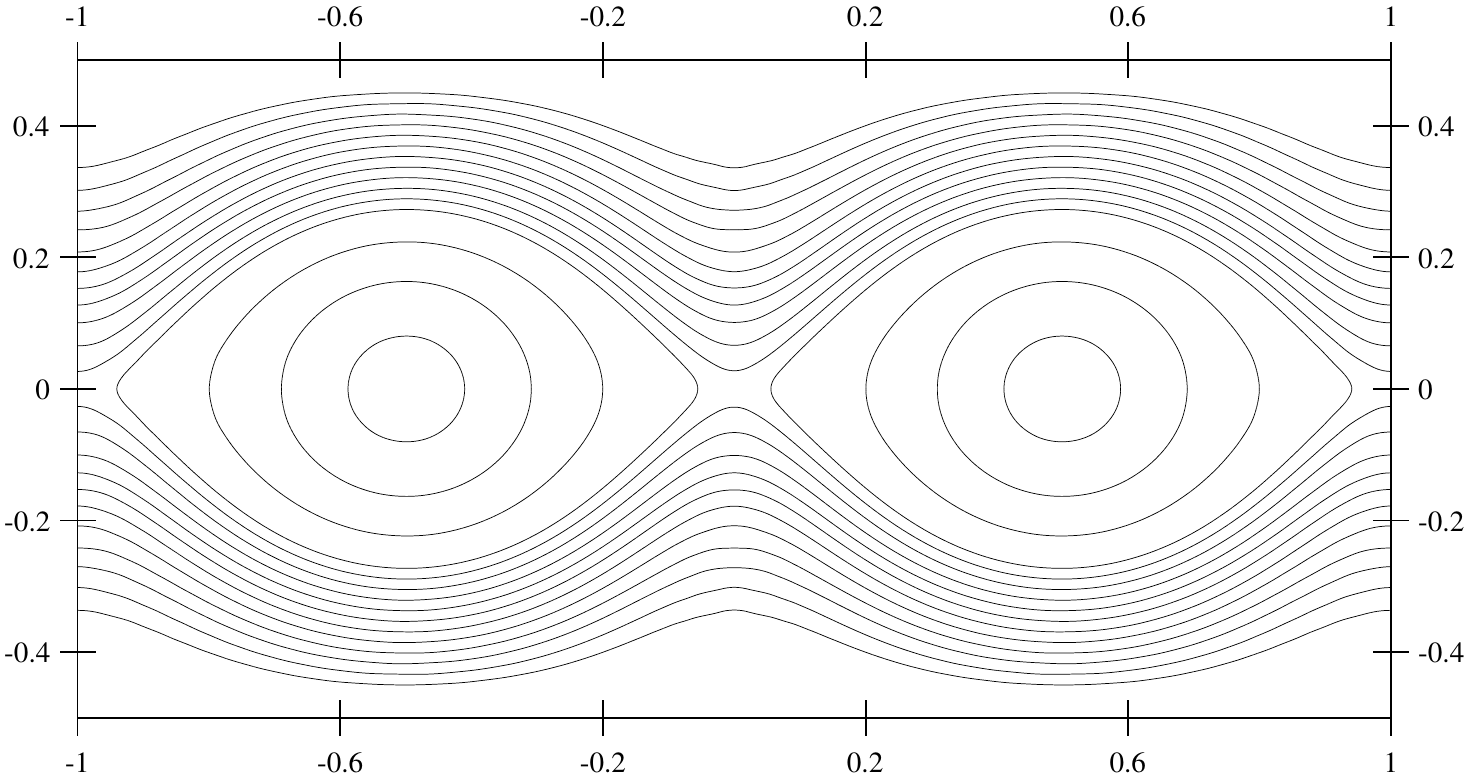}\\[-.9ex]
\paneltime{0.494\linewidth}{0.247013\linewidth}{a}{0.2} & \paneltime{0.494\linewidth}{0.247013\linewidth}{b}{0.52}\\[1pt]
\includegraphics[width=.494\linewidth]{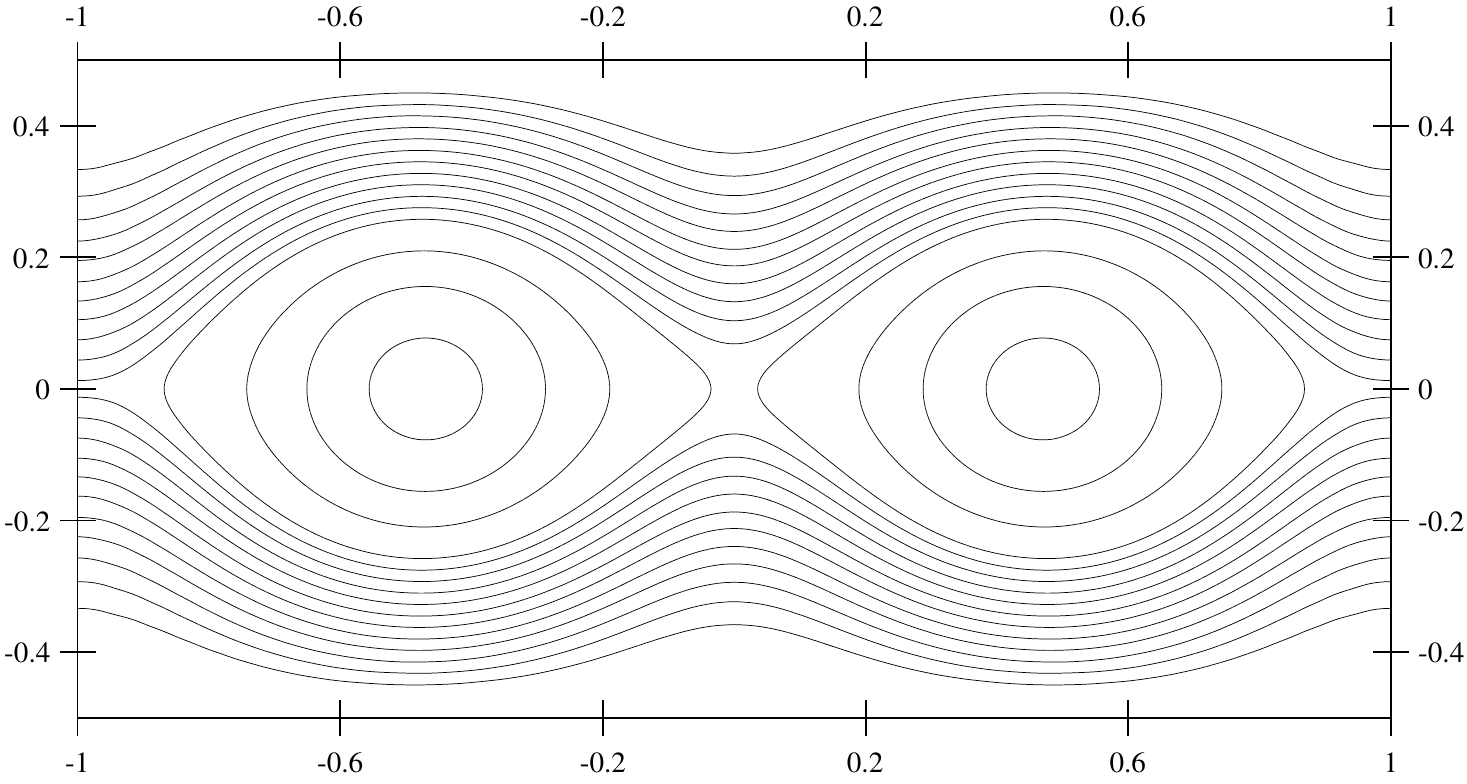} &
\includegraphics[width=.494\linewidth]{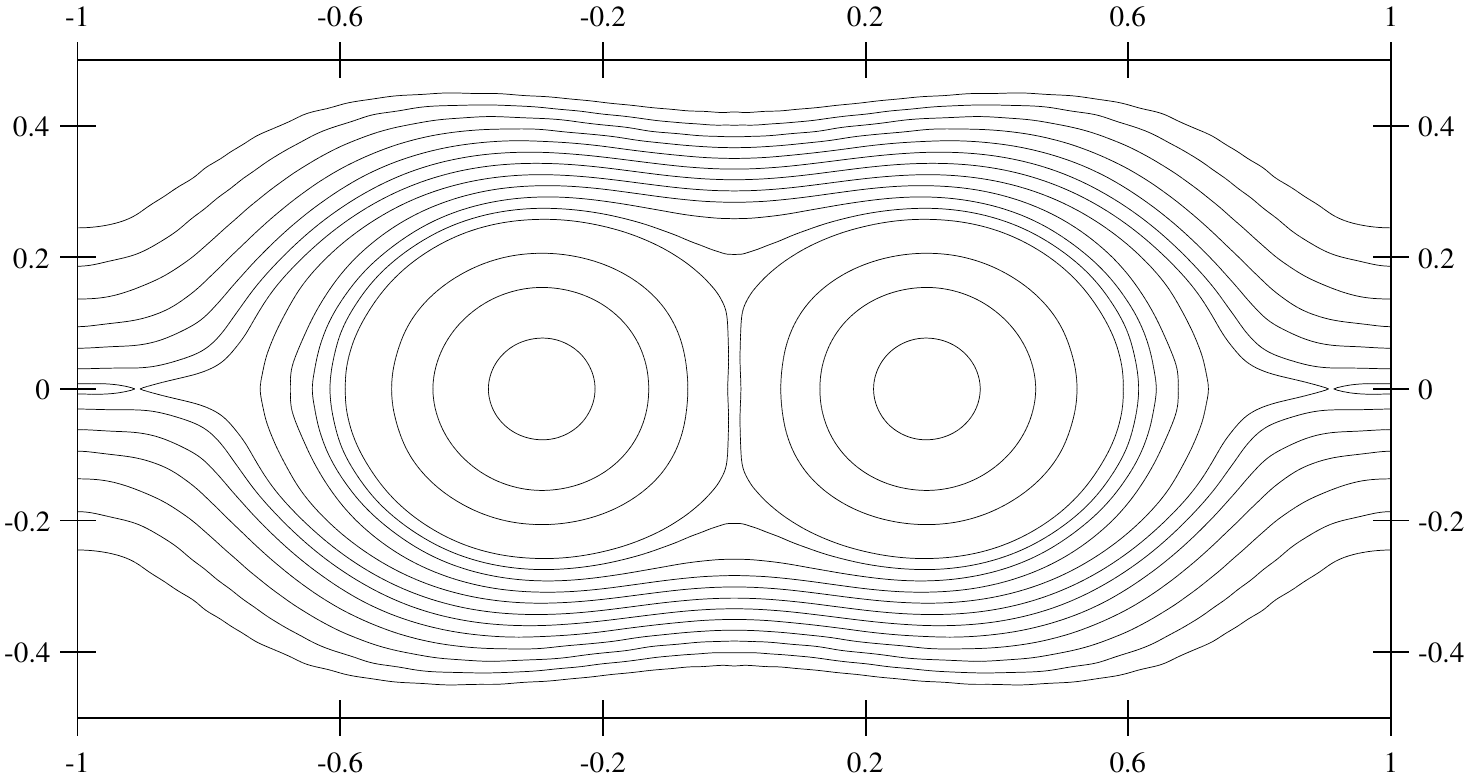}\\[-.9ex]
\paneltime{0.494\linewidth}{0.247013\linewidth}{c}{0.68} & \paneltime{0.494\linewidth}{0.247013\linewidth}{d}{0.78}
\end{tabular}
\end{minipage}}
\caption{Two-dimensional magnetic-island coalescence: contours of the magnetic vector potential component $A_z$ at $t=0.2,0.52,0.68,0.78$}\label{fig:physical-island-2d-az}
\end{figure}

\begin{figure}[!htbp]
\centering
\setlength{\abovecaptionskip}{4pt}
\setlength{\belowcaptionskip}{0pt}
\noindent\makebox[\linewidth][c]{%
\begin{minipage}{\linewidth}
\centering
\begin{tabular}{@{}c@{\hspace{.012\linewidth}}c@{}}
\includegraphics[viewport=0 0 772 368,clip,width=.494\linewidth]{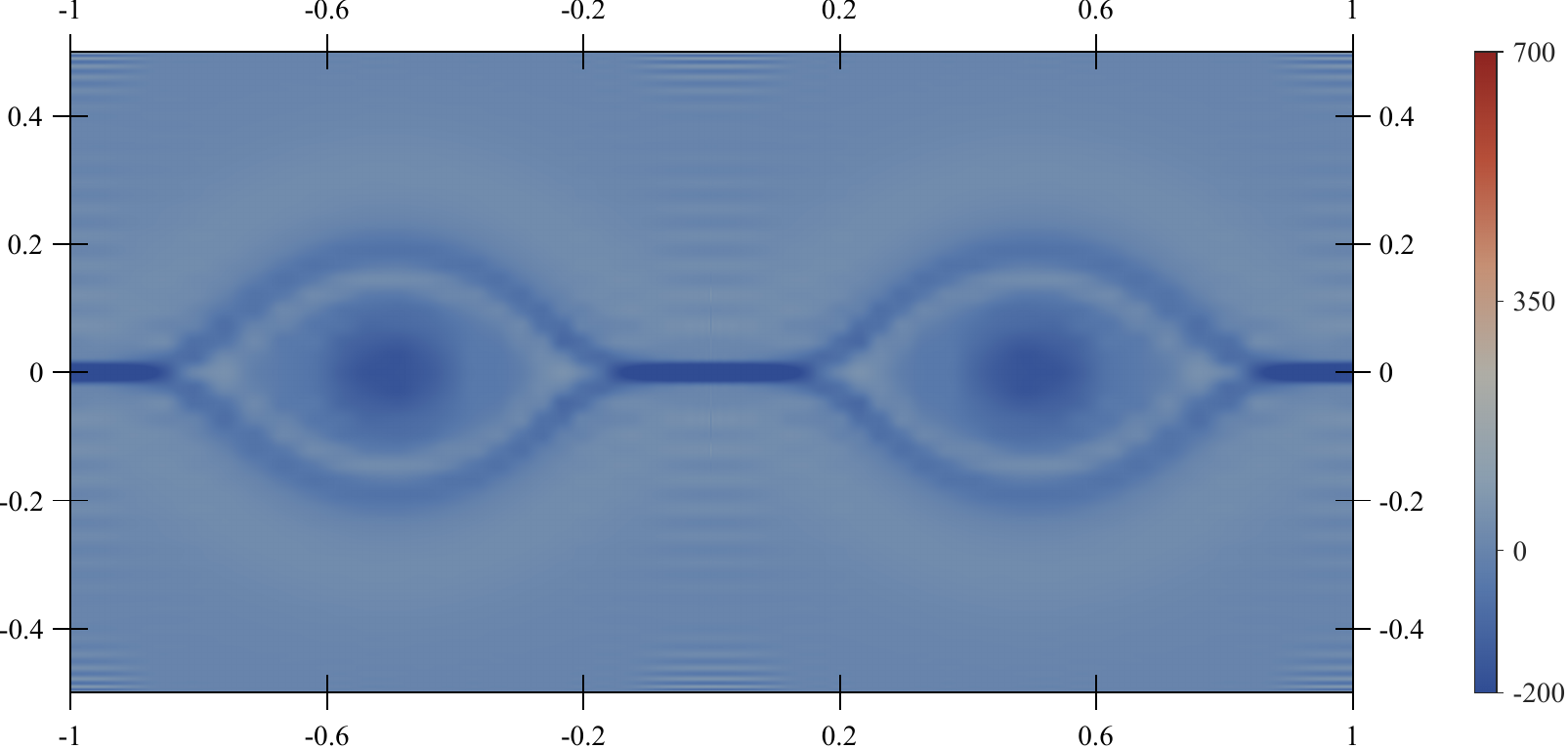} &
\includegraphics[viewport=0 0 772 368,clip,width=.494\linewidth]{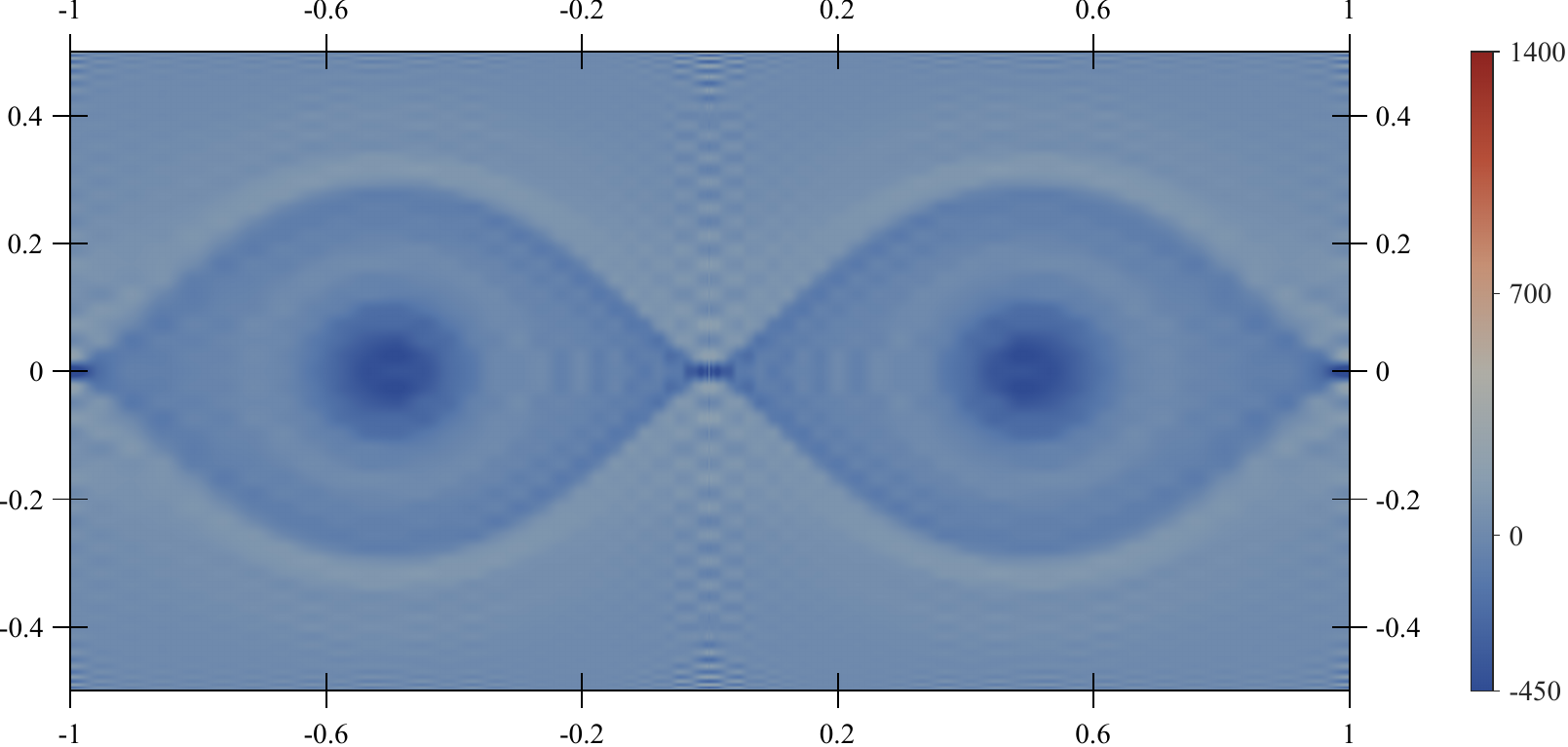}\\[-.9ex]
\paneltime{0.494\linewidth}{0.223725\linewidth}{a}{0.2} & \paneltime{0.494\linewidth}{0.223725\linewidth}{b}{0.52}\\[1pt]
\includegraphics[viewport=0 0 772 368,clip,width=.494\linewidth]{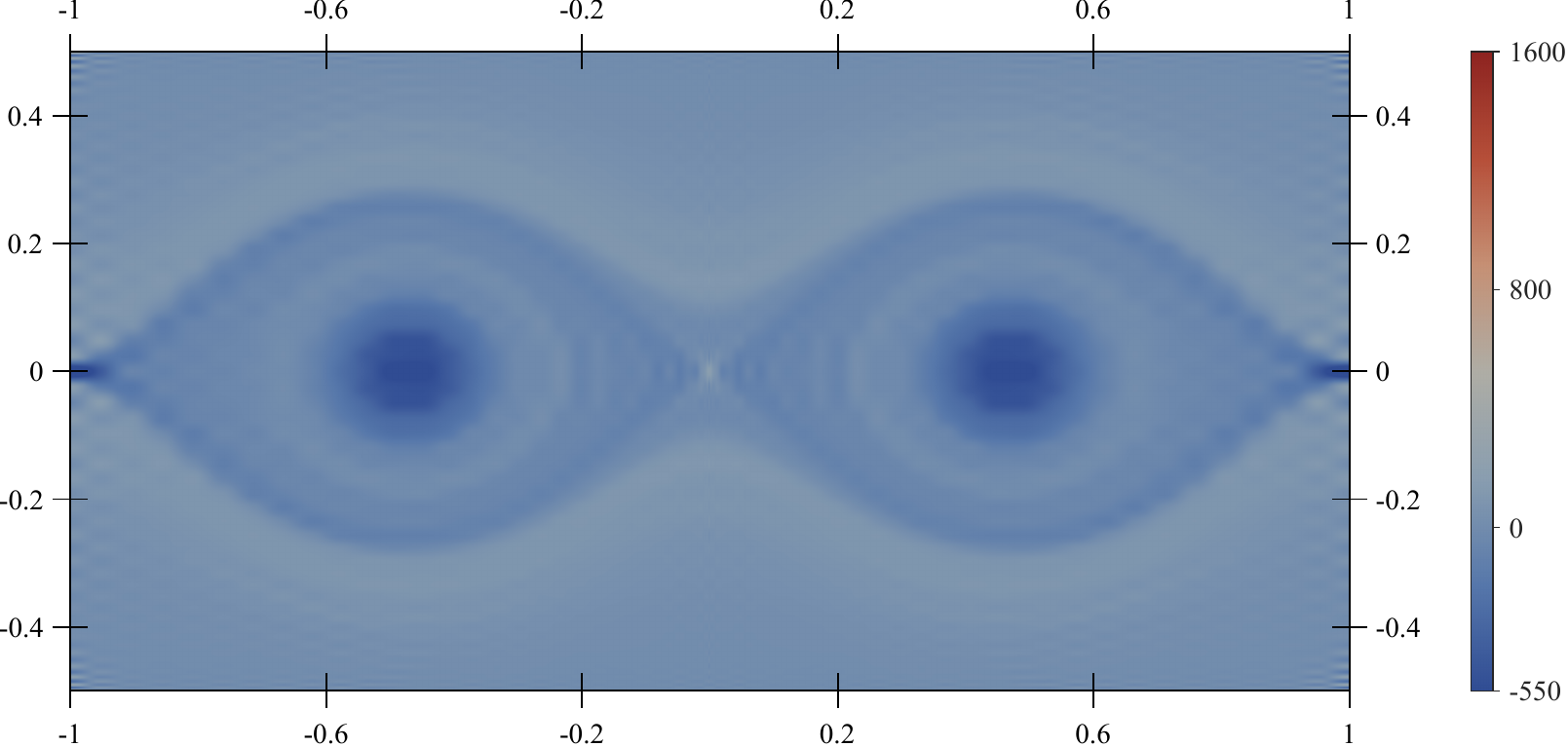} &
\includegraphics[viewport=0 0 772 368,clip,width=.494\linewidth]{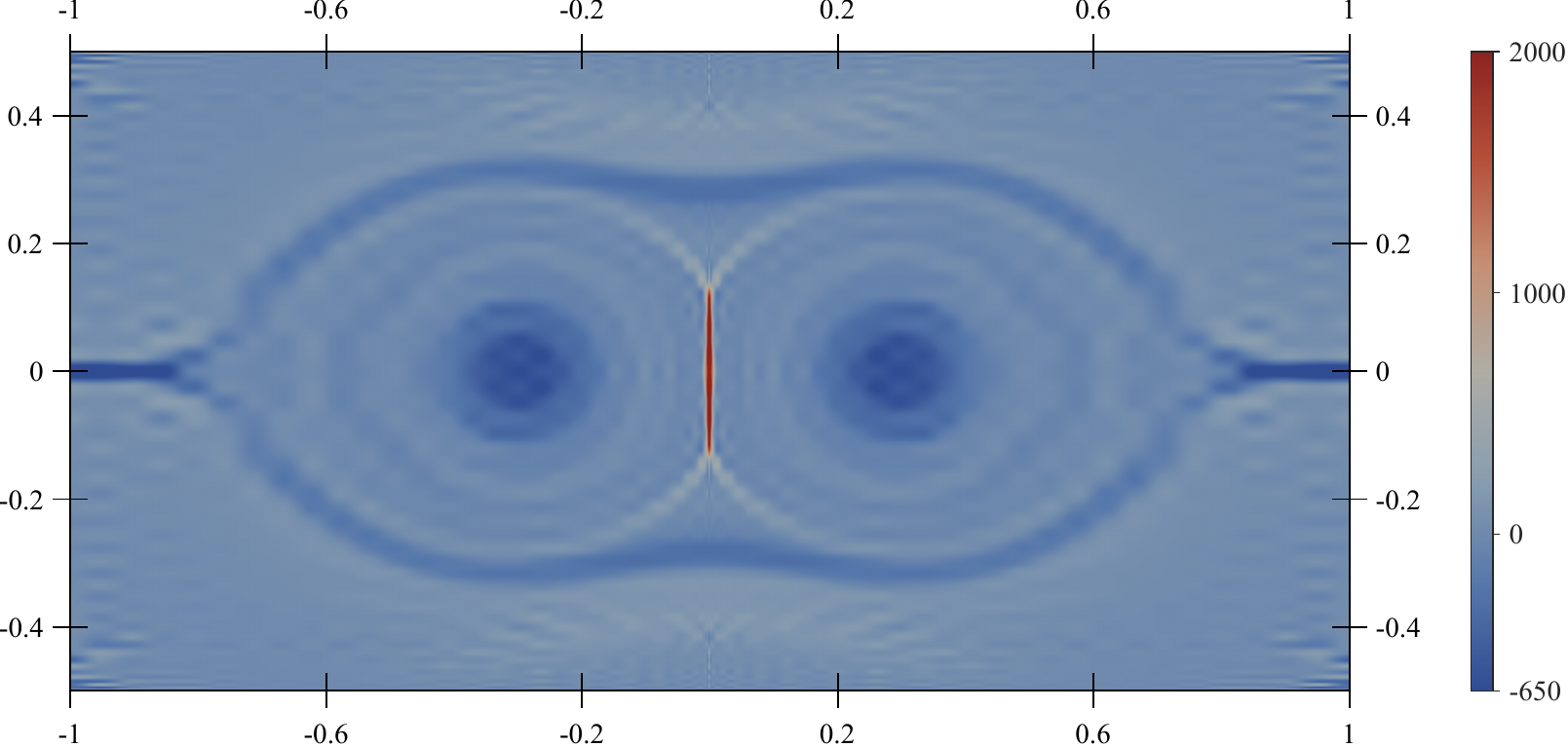}\\[-.9ex]
\paneltime{0.494\linewidth}{0.223725\linewidth}{c}{0.68} & \paneltime{0.494\linewidth}{0.223725\linewidth}{d}{0.78}
\end{tabular}
\end{minipage}}
\caption{Two-dimensional magnetic-island coalescence: snapshots of the current-density component $J_z$ at $t=0.2,0.52,0.68,0.78$}\label{fig:physical-island-2d}
\end{figure}

\begin{figure}[!htbp]
\centering
\setlength{\abovecaptionskip}{4pt}
\setlength{\belowcaptionskip}{0pt}
\noindent\makebox[\linewidth][c]{%
\begin{minipage}{\linewidth}
\centering
\begin{tabular}{@{}c@{\hspace{.012\linewidth}}c@{}}
\includegraphics[viewport=0 0 772 368,clip,width=.494\linewidth]{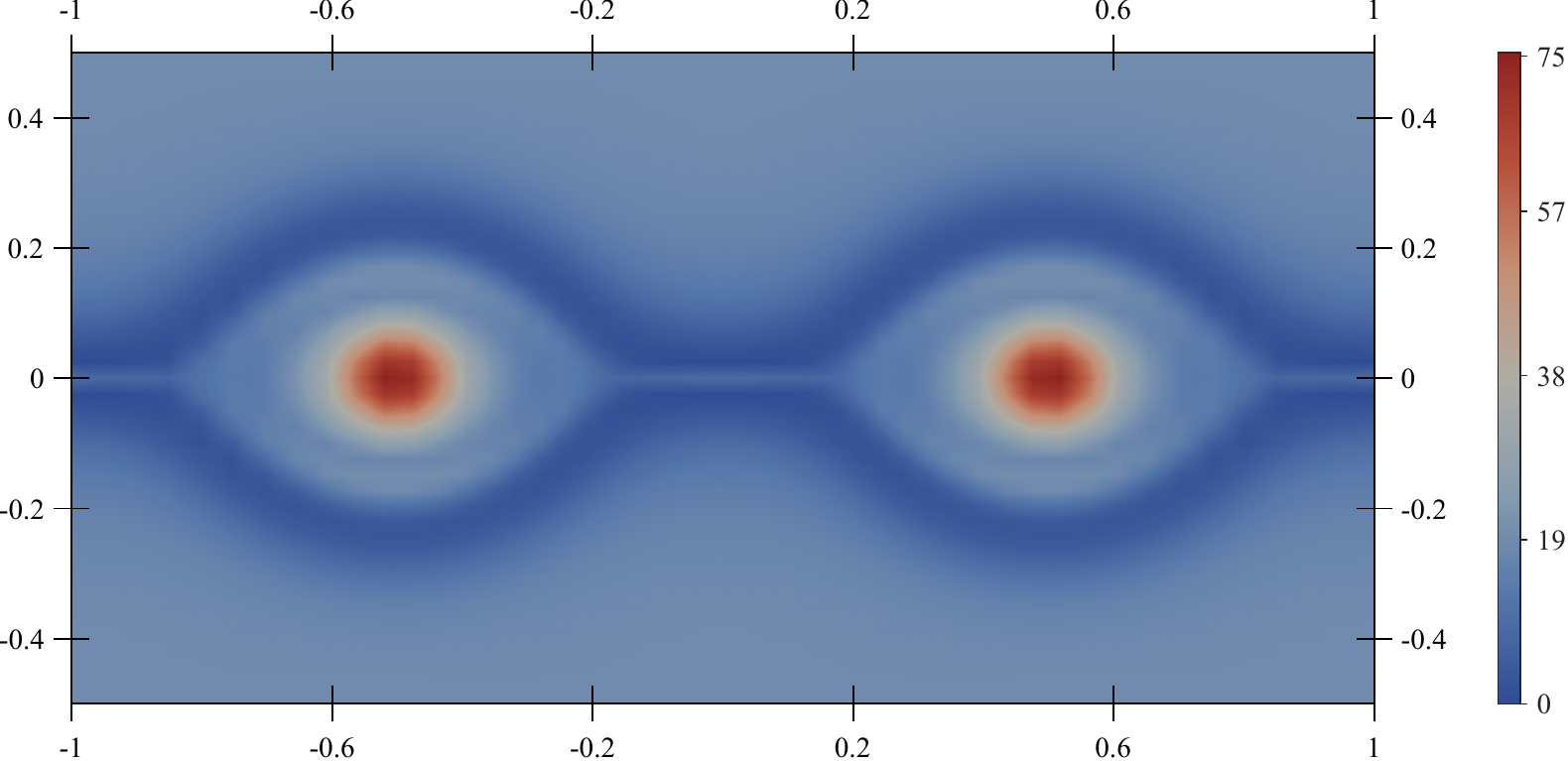} &
\includegraphics[viewport=0 0 772 368,clip,width=.494\linewidth]{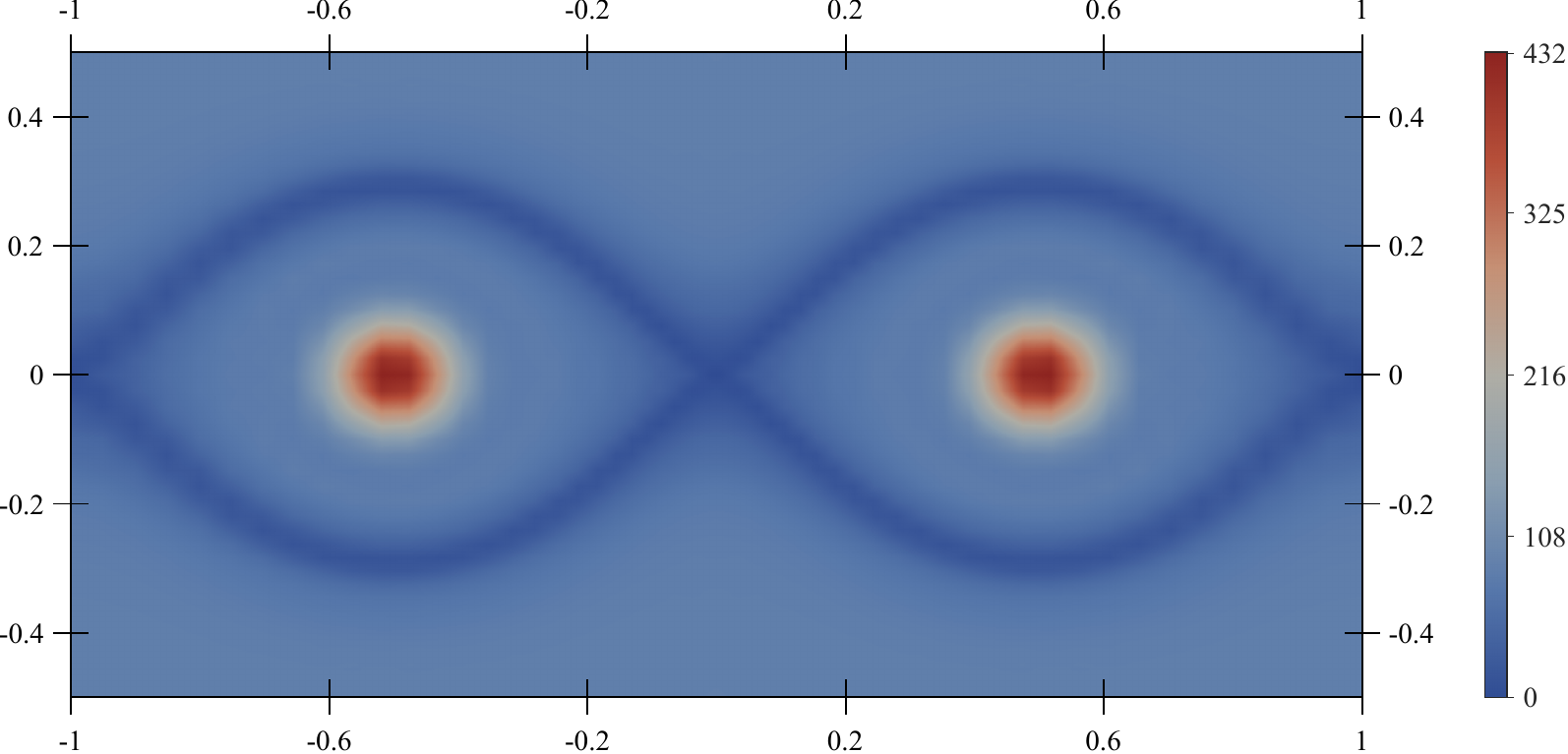}\\[-.9ex]
\paneltime{0.494\linewidth}{0.223725\linewidth}{a}{0.2} & \paneltime{0.494\linewidth}{0.223725\linewidth}{b}{0.52}\\[1pt]
\includegraphics[viewport=0 0 772 368,clip,width=.494\linewidth]{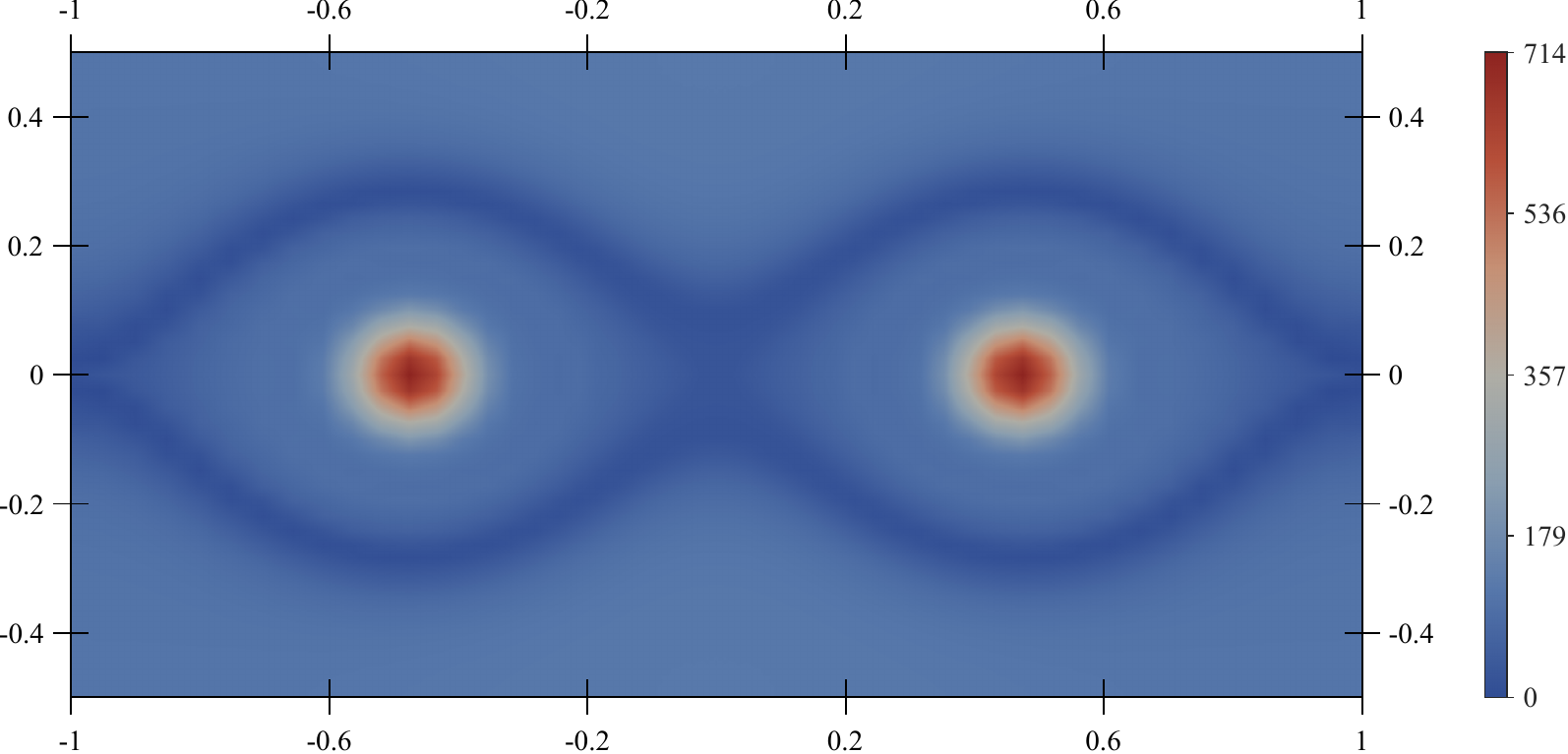} &
\includegraphics[viewport=0 0 772 368,clip,width=.494\linewidth]{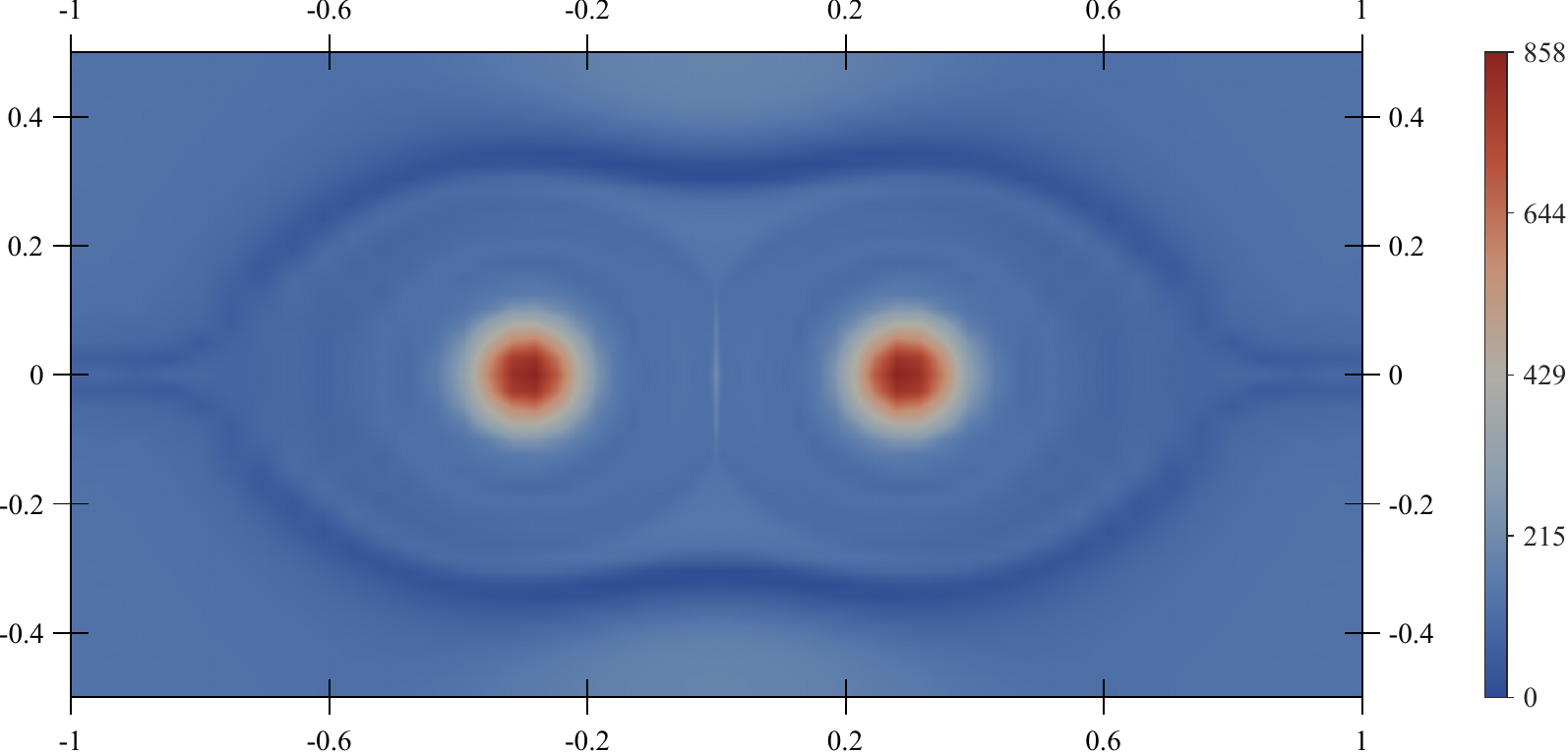}\\[-.9ex]
\paneltime{0.494\linewidth}{0.223725\linewidth}{c}{0.68} & \paneltime{0.494\linewidth}{0.223725\linewidth}{d}{0.78}
\end{tabular}
\end{minipage}}
\caption{Two-dimensional magnetic-island coalescence: snapshots of pressure $p-\min_{\Omega}p$ at $t=0.2,0.52,0.68,0.78$}\label{fig:physical-island-2d-pressure}
\end{figure}

Figures~\ref{fig:physical-island-2d-az}--\ref{fig:physical-island-2d-pressure} show contours of $A_z$, the current-density component $J_z$, and pressure, respectively. Here $A_z$ is the $z$-component of a magnetic vector potential $\bm A$ satisfying $\bfB=\nabla\times\bm A$, and $J_z=(\nabla\times\bfB)_z$ is the $z$-component of the current density. The $A_z$ contours show the islands approaching one another, with two cores still distinct at $t=0.78$. At that time, a narrow current sheet with positive $J_z$ forms between the cores near $x=0$, and the pressure peaks move closer with the cores. The localized current concentration and the motion of the pressure peaks are qualitatively consistent with the reconnection process illustrated in \cite{DuSuFeng2024}.

\Needspace{10\baselineskip}
\subsubsection{Three-dimensional case}\label{sec:physical-island-3d}
\begingroup
\setlength{\intextsep}{6pt plus 2pt minus 1pt}
\begin{samepage}
We consider the coalescence of two magnetic islands in a current sheet on $\Omega=(0,2)\times(-1,1)\times(0,1)$~\cite{DingMaoXi2024,KnollChacon2006}. Reflection symmetry restricts the computation to $\Omega_c=(0,1)^3$. The external force is $\bff(\bfB)=\mathrm{Sc}\,\mathrm{Rm}\,\bfB\times\bm G$, and the magnetic source is $\bfg=\curl\bm G$.
The initial conditions are
\begin{equation*}
\left\{\begin{aligned}
\bfu_0&=(0,0,0)^{\mathrm T},\\[2pt]
\bfB_0&=\biggl(\frac{\sinh(y/\delta)}{D}-\frac{\pi\gamma}{2}\cos(\pi x)\sin(\pi y/2),\\[2pt]
&\quad\,\frac{\varepsilon\sin(x/\delta)}{D}+\pi\gamma\sin(\pi x)\cos(\pi y/2),\,0\biggr)^{\mathrm T},
\end{aligned}\right.
\end{equation*}
where $\bm G=-\frac{s(1-\varepsilon^2)}{\mathrm{Rm}\,\delta D^2}(0,0,1)^{\mathrm T}$, $D(x,y)=\cosh(y/\delta)+\varepsilon\cos(x/\delta)$, $\varepsilon=0.2$, $\delta=1/(2\pi)$, $s=0.02$, and $\gamma=0.00805$.
The symmetry conditions are $u_1=B_2=B_3=0$ on $x=0,1$ and $u_2=B_1=B_3=0$ on $y=0$, with zero normal derivatives for the other velocity components on these faces. The velocity vanishes on $y=1$ and $z=0,1$, with $B_2=B_{0,2}$ on $y=1$ and $B_3=0$ on $z=0,1$.
The magnetic boundary condition is $\bm n\times\bigl(\mathrm{Rm}^{-1}\curl\bfB-\bm G\bigr)=\bm0$ on $y=1$ and $z=0,1$. We use constant-step BDF3--GSAV--TF with $\mathrm{Re}=\mathrm{Rm}=1000$, $\mathrm{Sc}=1$, $M=50$, $\Delta t=10^{-4}$, $T=7$, and $c_0=1$.
\end{samepage}

\begin{figure}[!htbp]
\centering
\setlength{\abovecaptionskip}{4pt}
\setlength{\belowcaptionskip}{0pt}
\noindent\makebox[\linewidth][c]{%
\begin{minipage}{\linewidth}
\centering
\begin{tabular}{@{}c@{\hspace{.012\linewidth}}c@{}}
\includegraphics[width=.494\linewidth]{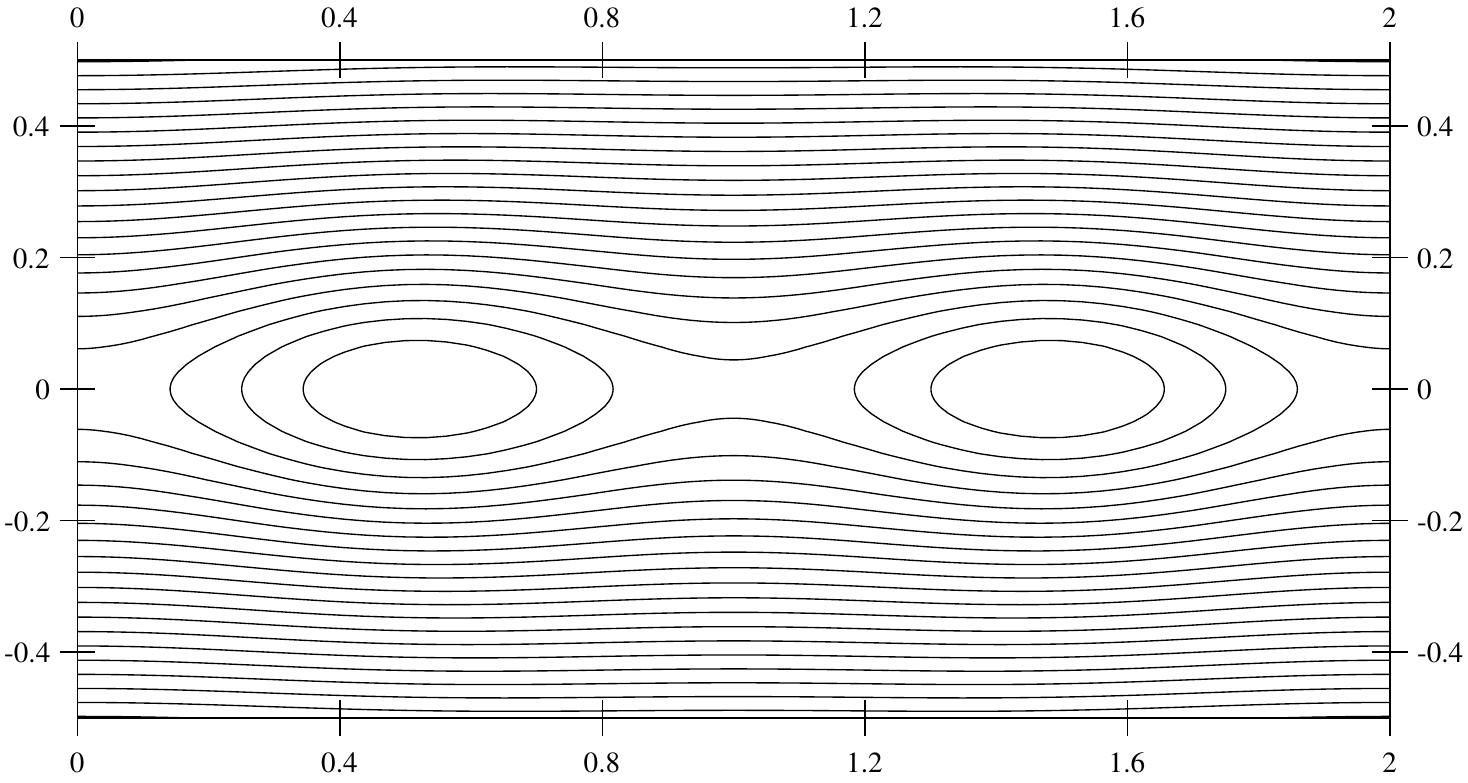} &
\includegraphics[width=.494\linewidth]{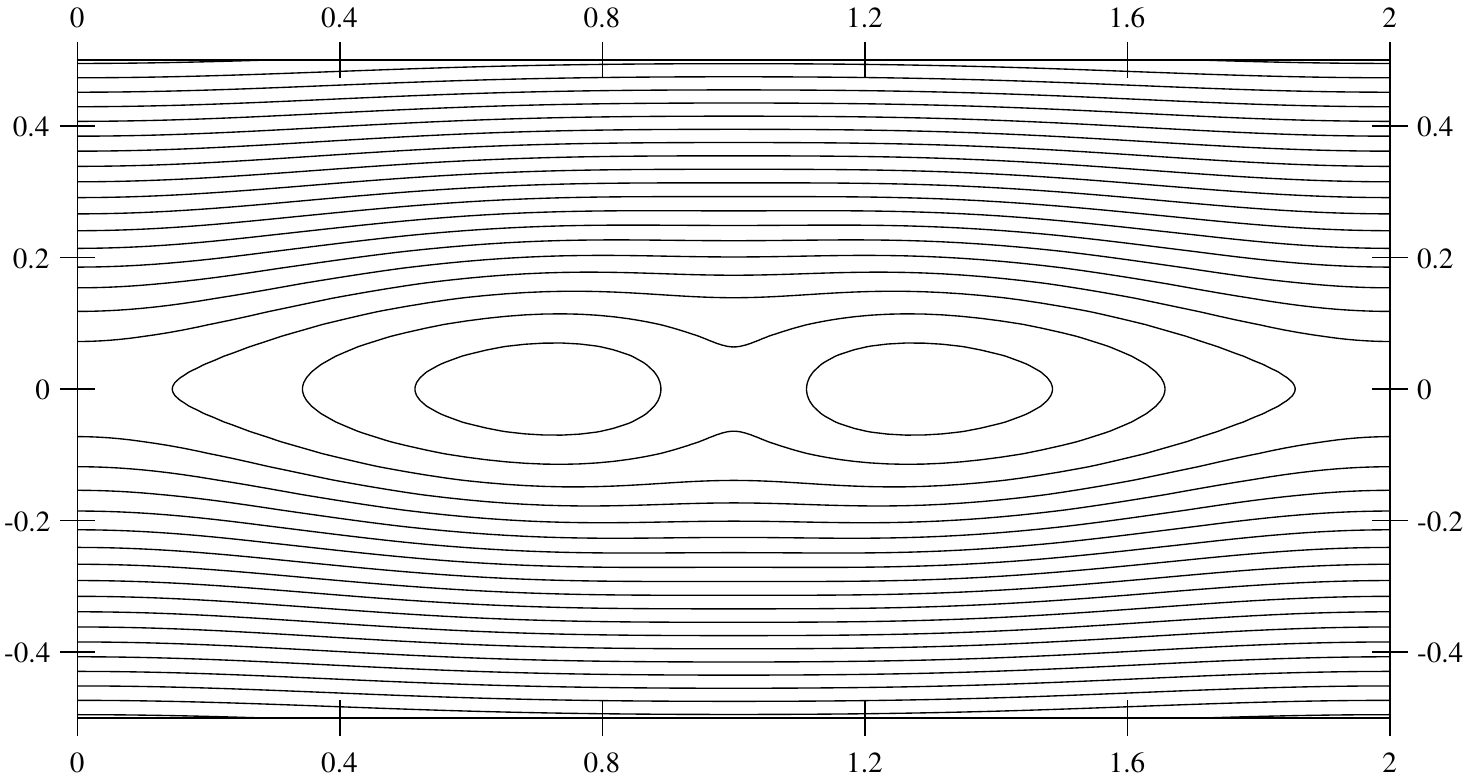}\\[-.9ex]
\paneltime{0.494\linewidth}{0.247013\linewidth}{a}{0.01} & \paneltime{0.494\linewidth}{0.247013\linewidth}{b}{3}\\[1pt]
\includegraphics[width=.494\linewidth]{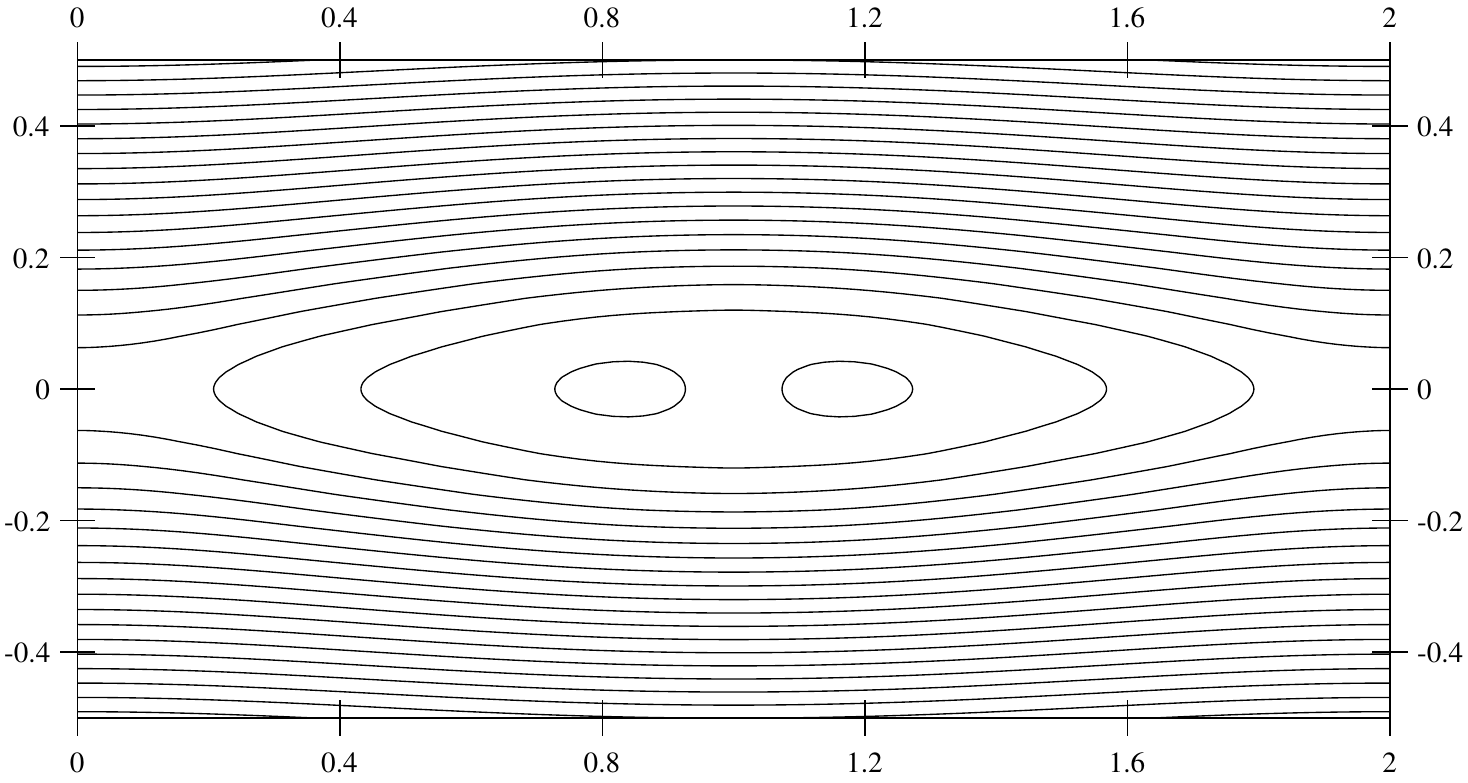} &
\includegraphics[width=.494\linewidth]{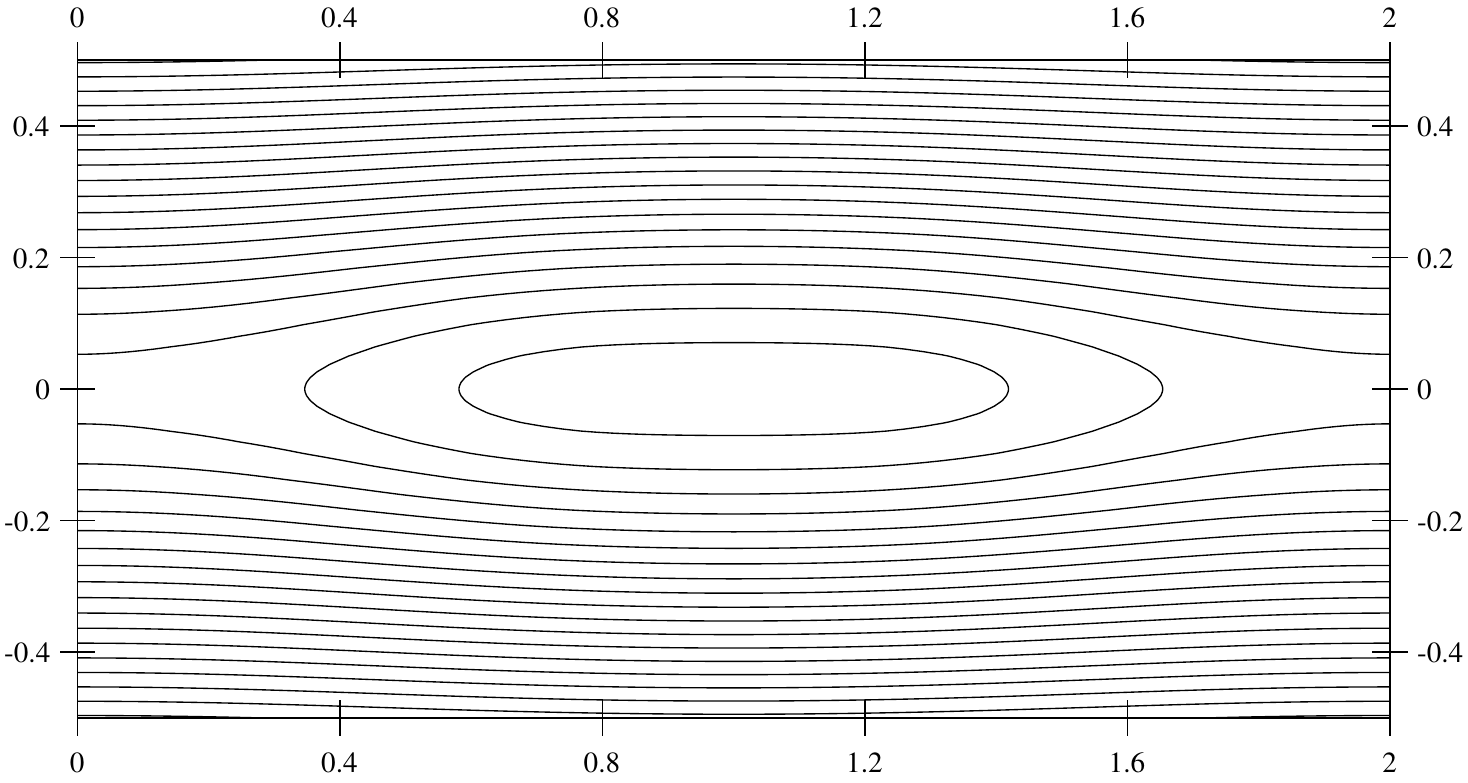}\\[-.9ex]
\paneltime{0.494\linewidth}{0.247013\linewidth}{c}{4} & \paneltime{0.494\linewidth}{0.247013\linewidth}{d}{7}
\end{tabular}
\end{minipage}}
\caption{Three-dimensional magnetic-island coalescence: contours of the magnetic vector potential component $A_z$ on the cross-section $z=0.5$ at $t=0.01,3,4,7$}\label{fig:physical-island-3d-az}
\end{figure}

\begin{figure}[!htbp]
\centering
\setlength{\abovecaptionskip}{4pt}
\setlength{\belowcaptionskip}{0pt}
\noindent\makebox[\linewidth][c]{%
\begin{minipage}{\linewidth}
\centering
\begin{tabular}{@{}c@{\hspace{.012\linewidth}}c@{}}
\includegraphics[width=.494\linewidth]{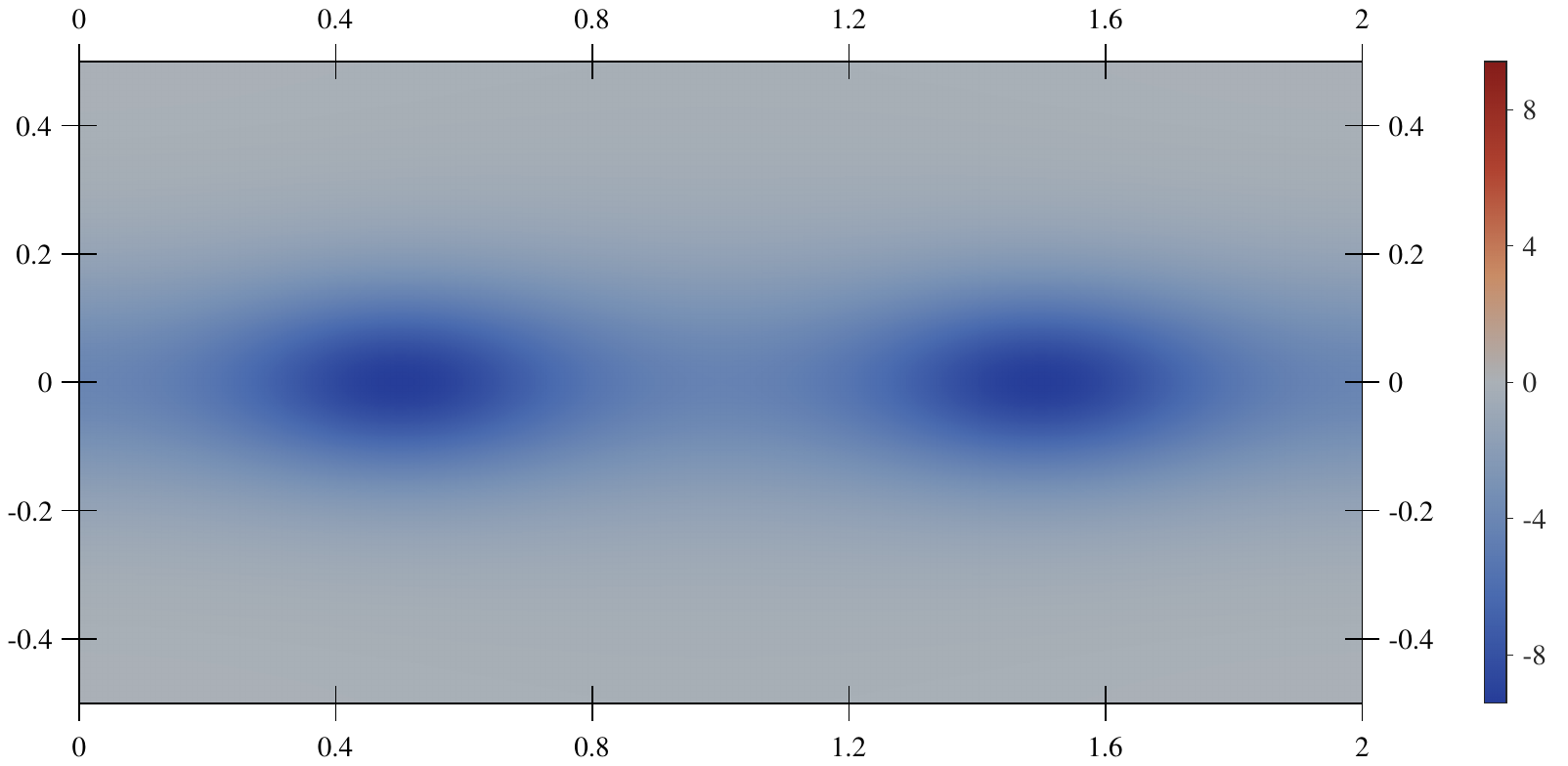} &
\includegraphics[width=.494\linewidth]{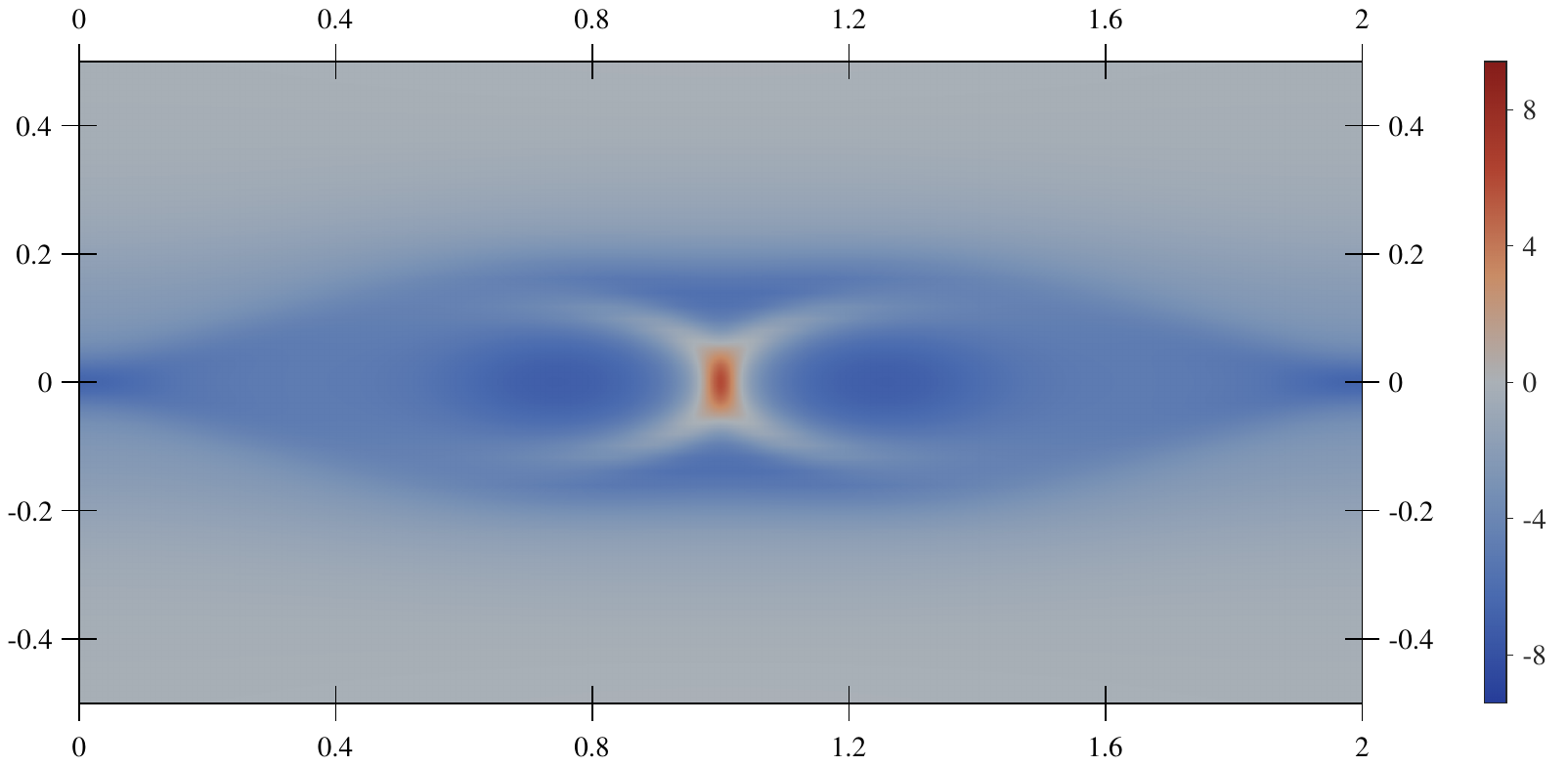}\\[-.9ex]
\paneltime{0.494\linewidth}{0.227197\linewidth}{a}{0.01} & \paneltime{0.494\linewidth}{0.227197\linewidth}{b}{3}\\[1pt]
\includegraphics[width=.494\linewidth]{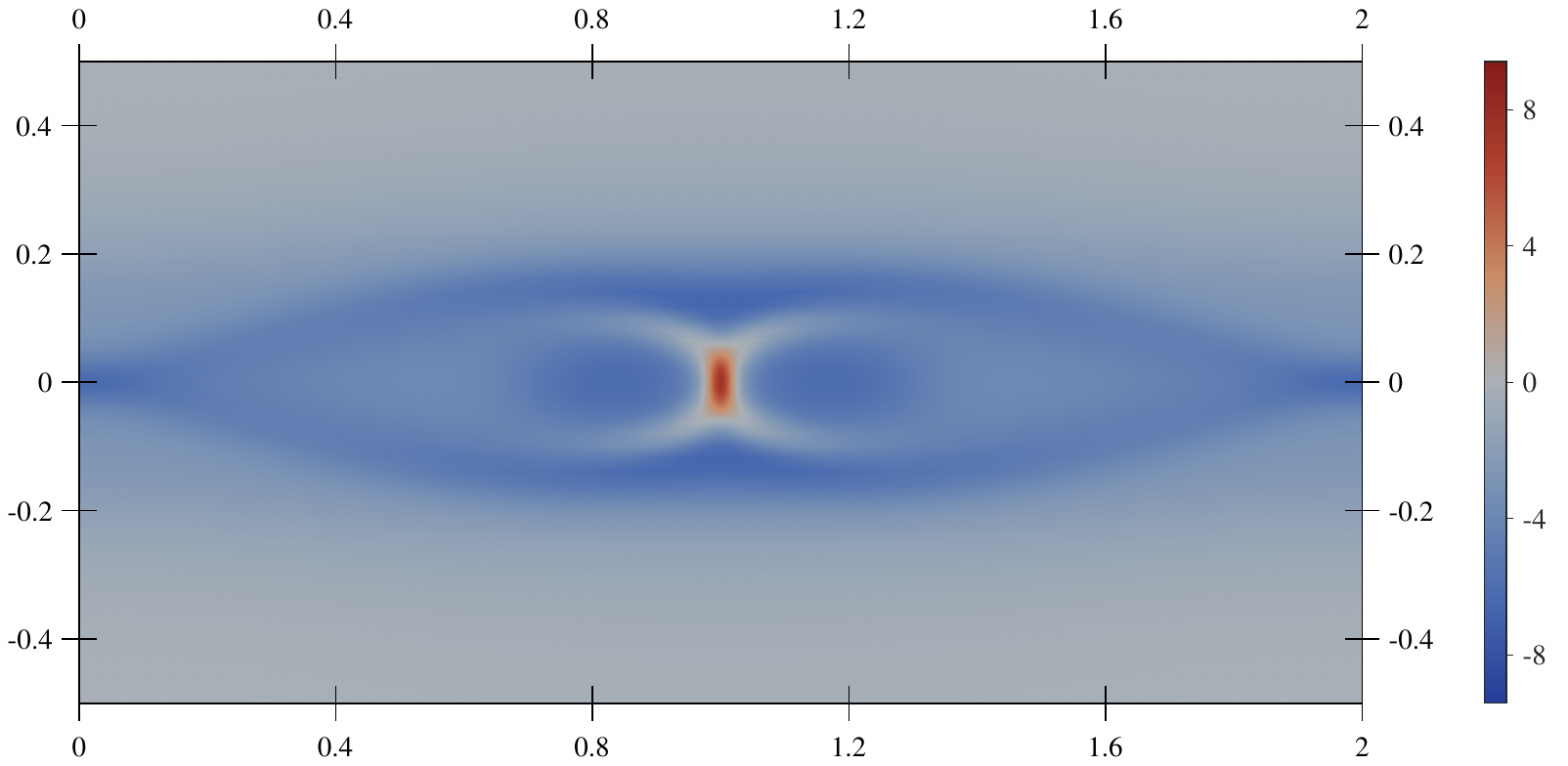} &
\includegraphics[width=.494\linewidth]{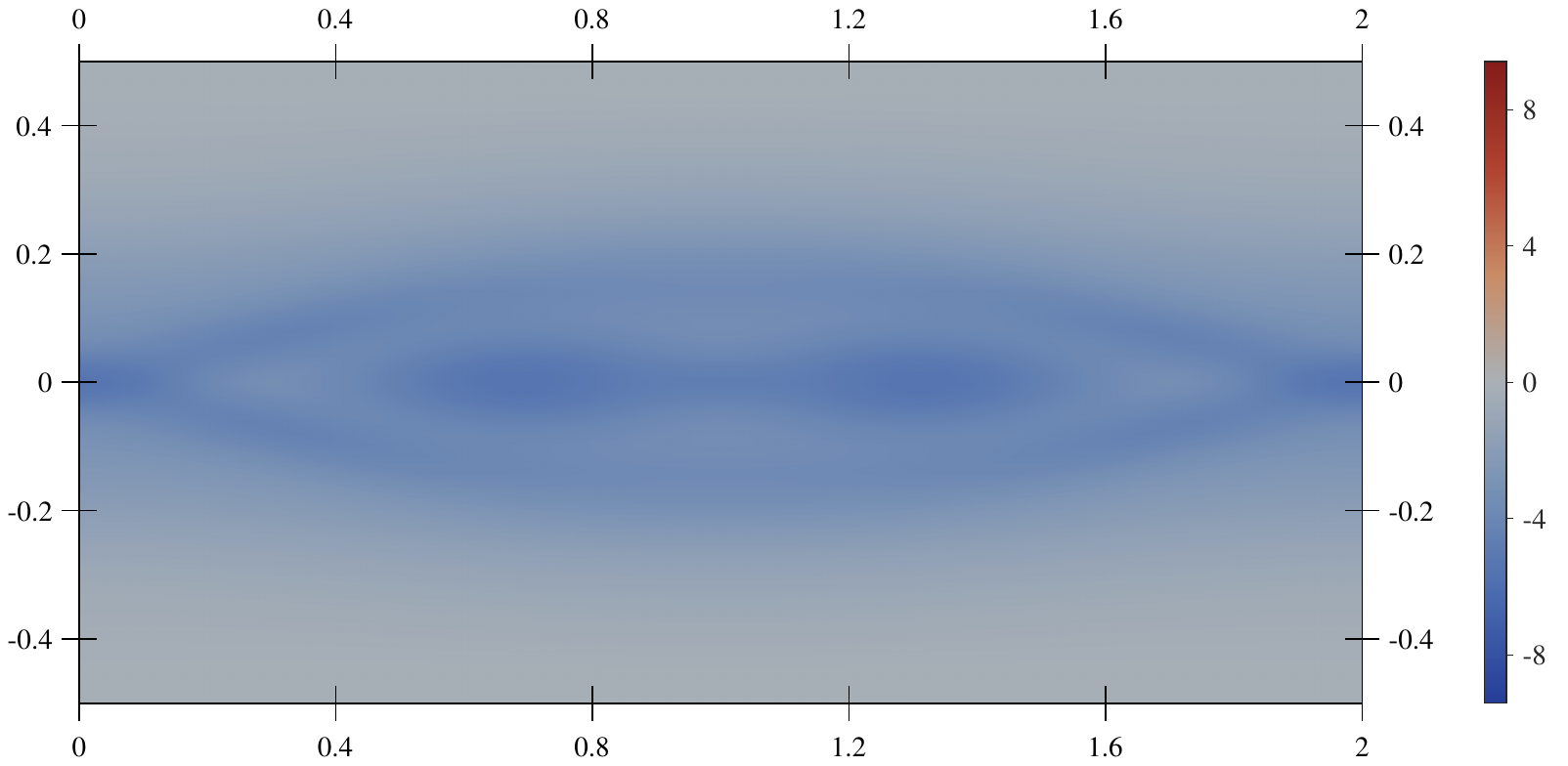}\\[-.9ex]
\paneltime{0.494\linewidth}{0.227197\linewidth}{c}{4} & \paneltime{0.494\linewidth}{0.227197\linewidth}{d}{7}
\end{tabular}
\end{minipage}}
\caption{Three-dimensional magnetic-island coalescence: snapshots of the current-density component $J_z$ on the cross-section $z=0.5$ at $t=0.01,3,4,7$}\label{fig:physical-island-3d-jz}
\end{figure}

\Needspace{6\baselineskip}
Figures~\ref{fig:physical-island-3d-az}--\ref{fig:physical-island-3d-pressure} show the $z$-component $A_z$ of the magnetic vector potential $\bm A$ ($\bfB=\curl\bm A$), the current-density component $J_z=(\curl\bfB)_z$, and pressure on $z=0.5$. At $t=3$ and $4$, the islands share outer contours and a thin current sheet with positive $J_z$ forms between the cores. By $t=7$, the islands have coalesced into one elongated structure, the central current concentration has weakened, and the pressure peaks have merged into a broad high-pressure region. These features are qualitatively consistent with those reported in \cite{DingMaoXi2024}.

\begin{figure}[!htbp]
\centering
\setlength{\abovecaptionskip}{4pt}
\setlength{\belowcaptionskip}{0pt}
\noindent\makebox[\linewidth][c]{%
\begin{minipage}{\linewidth}
\centering
\begin{tabular}{@{}c@{\hspace{.012\linewidth}}c@{}}
\includegraphics[width=.494\linewidth]{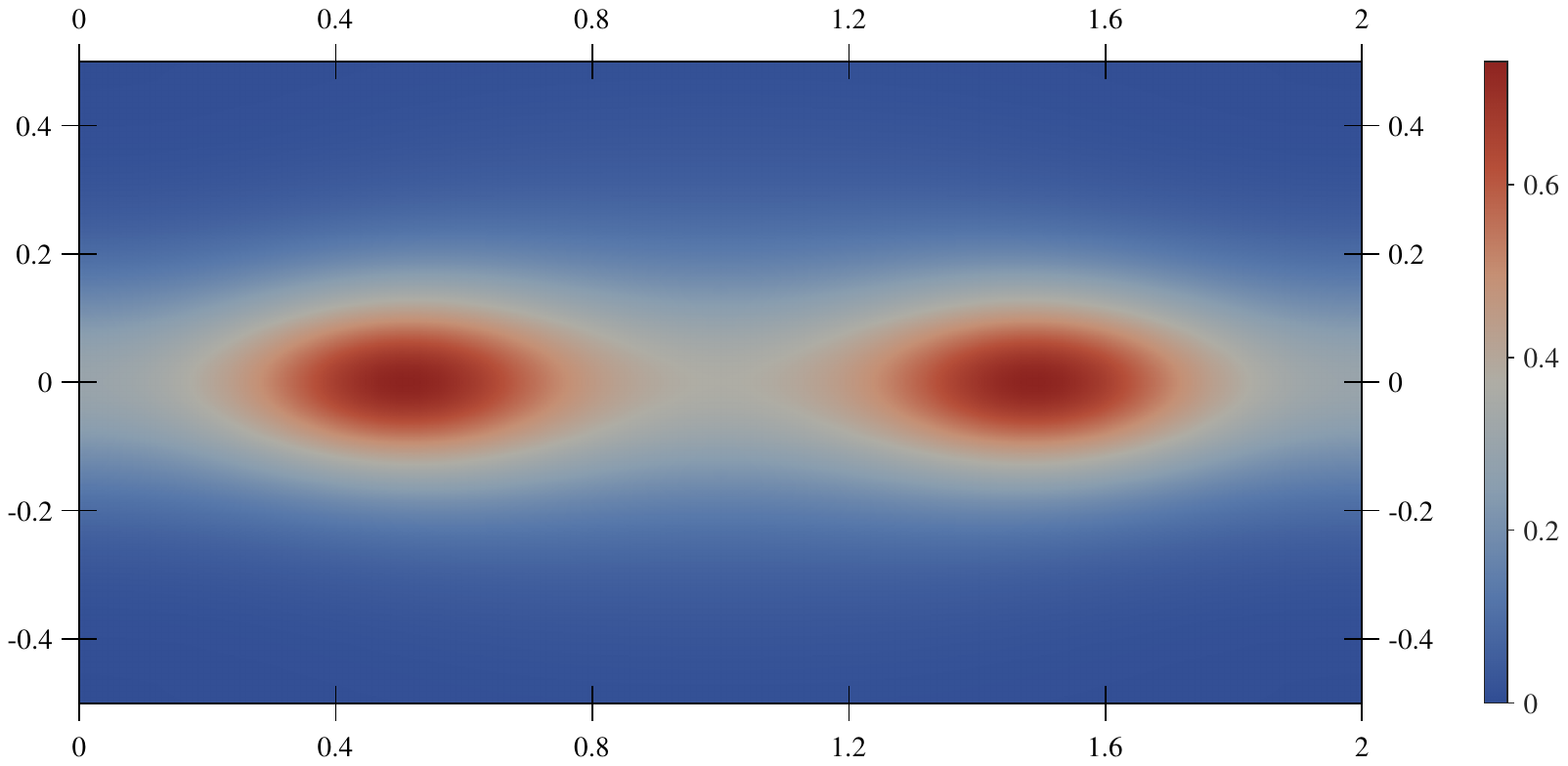} &
\includegraphics[width=.494\linewidth]{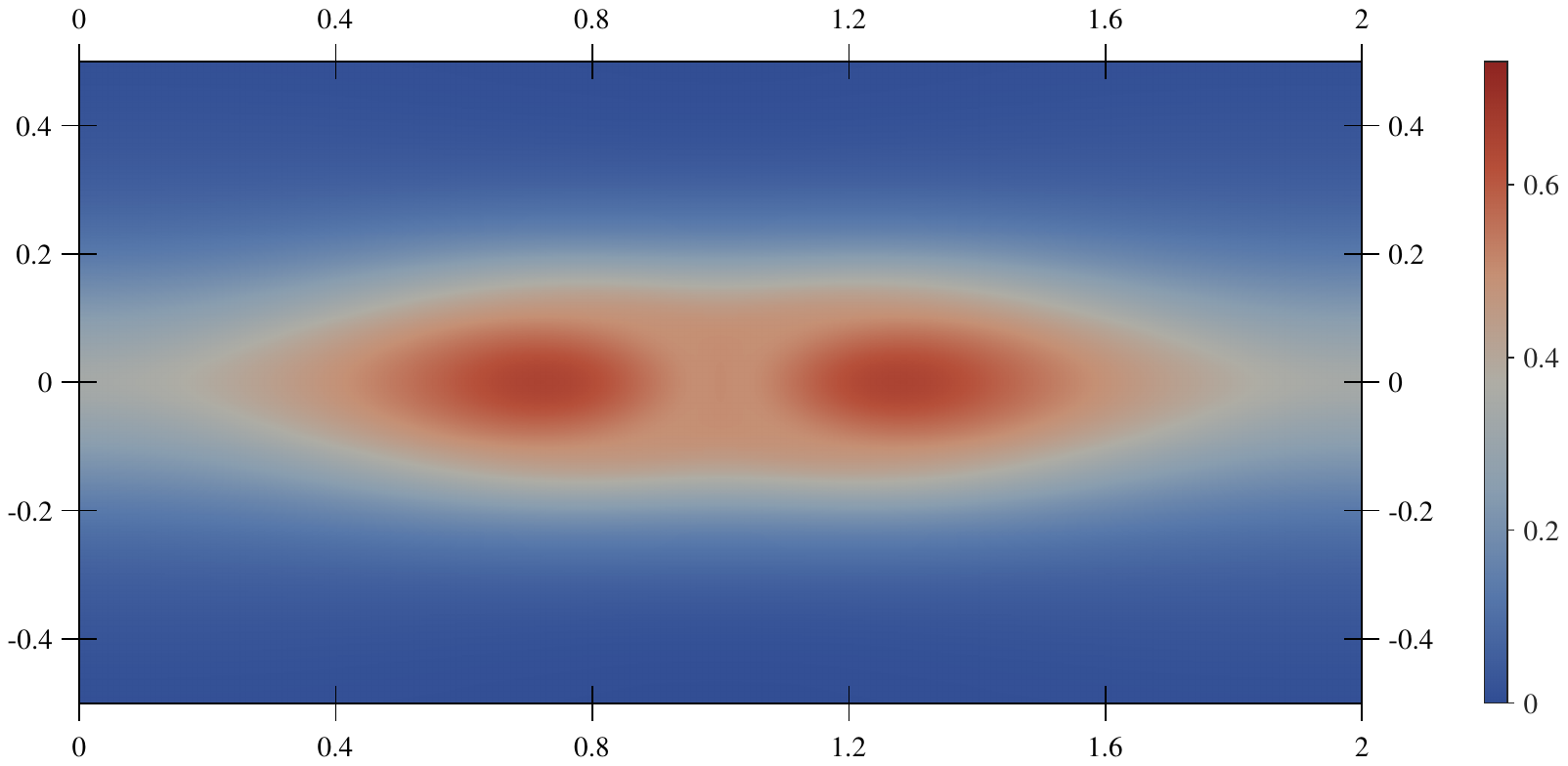}\\[-.9ex]
\paneltime{0.494\linewidth}{0.227161\linewidth}{a}{0.01} & \paneltime{0.494\linewidth}{0.227161\linewidth}{b}{3}\\[1pt]
\includegraphics[width=.494\linewidth]{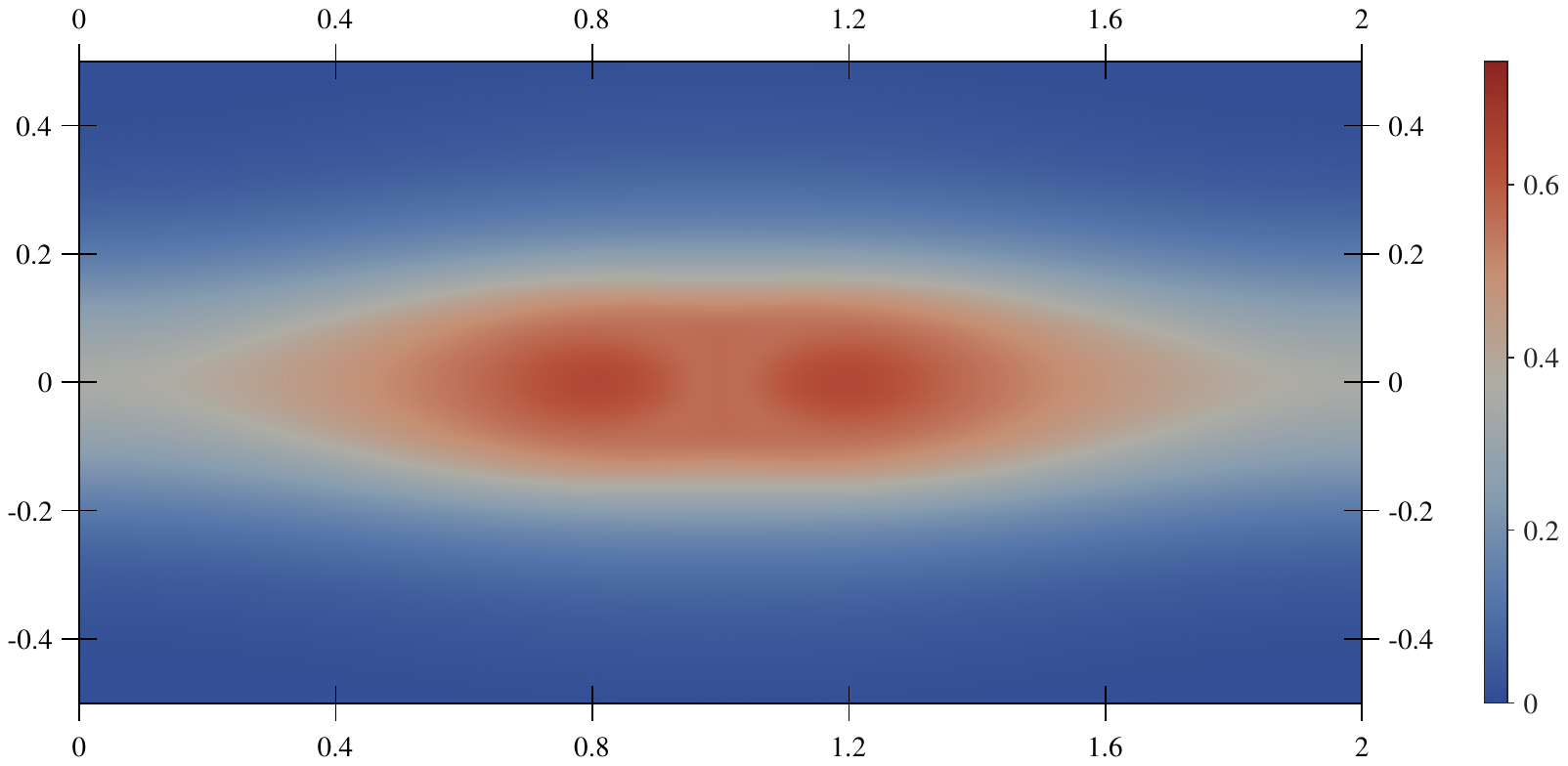} &
\includegraphics[width=.494\linewidth]{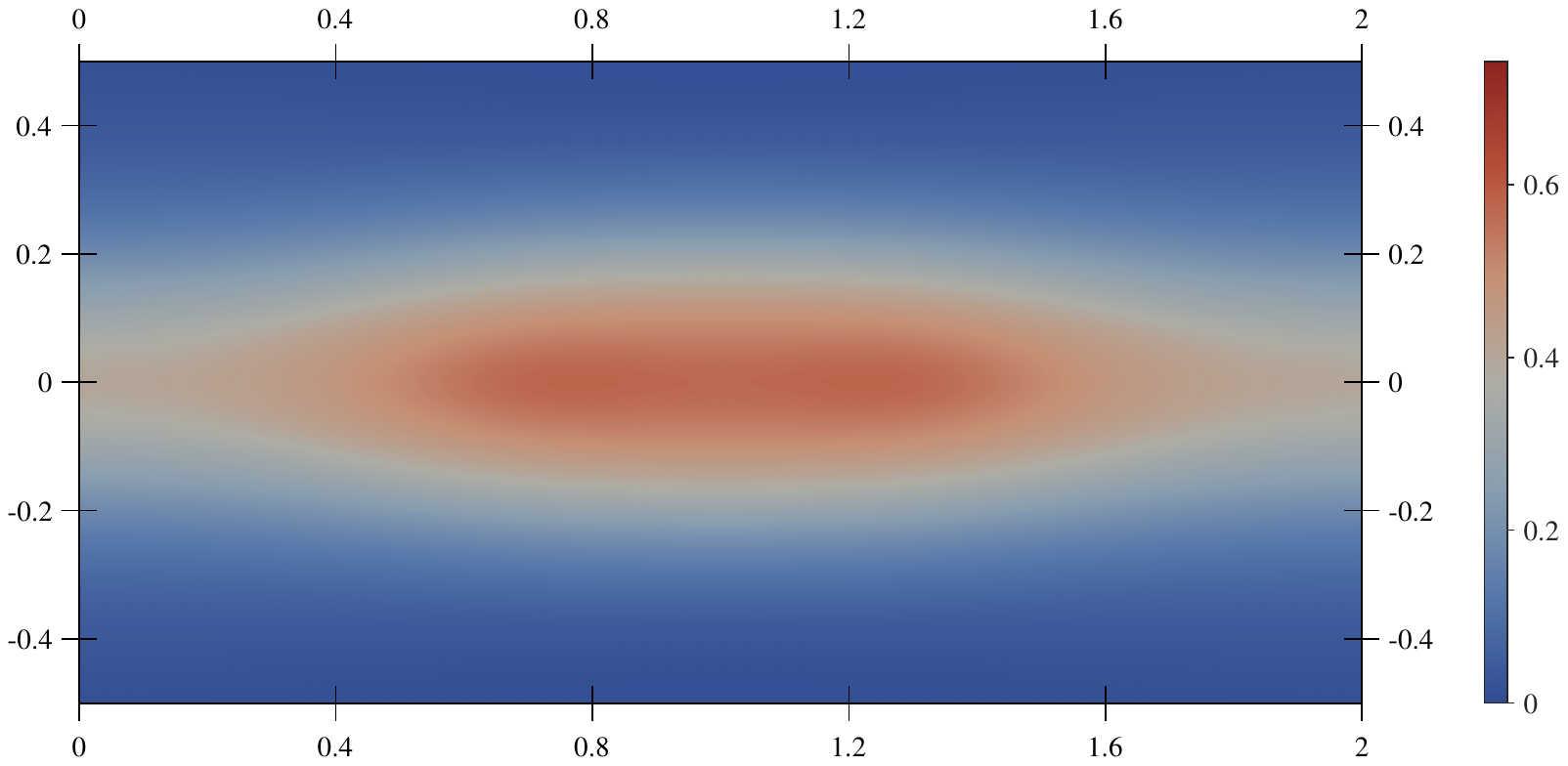}\\[-.9ex]
\paneltime{0.494\linewidth}{0.227161\linewidth}{c}{4} & \paneltime{0.494\linewidth}{0.227161\linewidth}{d}{7}
\end{tabular}
\end{minipage}}
\caption{Three-dimensional magnetic-island coalescence: snapshots of pressure relative to the section minimum on the cross-section $z=0.5$ at $t=0.01,3,4,7$}\label{fig:physical-island-3d-pressure}
\end{figure}

\endgroup

\FloatBarrier
\Needspace{8\baselineskip}
\begin{samepage}
\section{Conclusions}\label{sec:conclusions}
We have developed high-order BDF$k$--GSAV and BDF$k$--GSAV--TF schemes for incompressible MHD based on exactly divergence-free Legendre spectral discretization, and constructed the corresponding adaptive time-stepping schemes. For a fixed spatial discretization with homogeneous boundary conditions and zero forcing, we have proved unique solvability and unconditional stability of the constant-step schemes, together with uniform bounds on the numerical velocity and magnetic field. Numerical experiments confirm the expected temporal convergence orders.

Future work will extend the proposed schemes to two-phase MHD flows. Particular attention will be given to the coupling of interface evolution with the velocity and magnetic fields, with the aim of retaining high-order temporal accuracy and stability.

\end{samepage}
\section*{Declarations}
\declarationheading{Funding}
This work was supported by the National Natural Science Foundation of China (Young Scientists Fund, Type C, grant 12501569) and the Sichuan Science and Technology Program (grant 2026NSFSC0750).
\declarationheading{Author contributions}
\textbf{Haijin Li:} Software, Writing -- original draft. \textbf{Weilong Wang:} Conceptualization, Validation, Writing -- review \& editing, Project administration.
\declarationheading{Data Availability.}
Not applicable.
\declarationheading{Conflict of interest.}
The authors declare that they have no conflict of interest.
\Needspace{5\baselineskip}
\declarationheading{Declaration of generative AI and AI-assisted technologies in the manuscript preparation process}
OpenAI Codex was used to assist with English-language editing, manuscript organization, and preparation of verification and post-processing scripts. The mathematical arguments, computational results, and final manuscript remain the responsibility of the authors.
\Needspace{4\baselineskip}
\setlength{\bibsep}{0pt}
\renewcommand{\bibfont}{\small}

\end{document}